\pdfoutput=1
\documentclass[12pt,a4paper]{article}
\usepackage{authblk}
\usepackage[left=2.6cm,right=2.6cm,top=2.6cm,bottom=3cm,a4paper]{geometry}
\usepackage{amsmath,amsfonts,amssymb,amsthm}
\usepackage{pifont}
\usepackage{mathtools}
\usepackage{bm,bbm}
\usepackage[normalem]{ulem}
\usepackage{enumitem}
\usepackage{color,xcolor}
\usepackage{mathrsfs}
\usepackage{titlesec}
\usepackage{titletoc}
\usepackage{tocloft}
\usepackage{booktabs}
\usepackage{tabularx,makecell,multirow}
\usepackage{graphics,pstricks}
\usepackage{float}
\usepackage{subfig}
\usepackage{tikz}
\usetikzlibrary{positioning}
\usetikzlibrary{graphs}
\usetikzlibrary{graphs.standard}
\usetikzlibrary{calc}
\usetikzlibrary{intersections}
\usepackage{algorithm}
\usepackage{algpseudocode}
\usepackage[matrix,arrow]{xy}
\usepackage{makeidx}
\usepackage[hidelinks]{hyperref}
\numberwithin{equation}{section}
\numberwithin{figure}{section}
\numberwithin{table}{section}

\newcommand{\DrawFishGraph}[1]{%

  \begin{tikzpicture}[scale=1, every node/.style={circle, fill=black, inner sep=1.5pt}]
    \pgfmathtruncatemacro{\layers}{#1}

    \foreach \i in {1,...,\layers} {
      \pgfmathtruncatemacro{\nodesinlayer}{#1 - \i}
      \pgfmathtruncatemacro{\x}{\i}
      \foreach \j in {0,...,\nodesinlayer} {
        \pgfmathtruncatemacro{\y}{\j}
        \node (n\i-\j) at (\x,#1-\x-\y*2) {}; 
      }
    }

    \foreach \i [evaluate=\i as \next using int(\i+1)] in {1,...,\numexpr\layers-1} {
      \pgfmathtruncatemacro{\curr}{#1 - \i}
      \pgfmathtruncatemacro{\nxt}{#1 - \next}
      \foreach \j in {0,...,\curr} {
        \foreach \k in {0,...,\nxt} {
            \pgfmathparse{int(\j - \k)}
          \let\diff\pgfmathresult
          \ifnum\diff=0
          \draw (n\i-\j) -- (n\next-\k);
          \fi
          \ifnum\diff=1
          \draw (n\i-\j) -- (n\next-\k);
          \fi
        }
      }
    }
  \end{tikzpicture}
}

\newcommand{\inMultiFishGraph}[1]{%
    \pgfmathtruncatemacro{\layers}{#1}

    \foreach \i in {1,...,\layers} {
      \pgfmathtruncatemacro{\nodesinlayer}{#1 - \i+1}
      \pgfmathtruncatemacro{\x}{\i}
      \foreach \j in {0,...,\nodesinlayer} {
        \pgfmathtruncatemacro{\y}{\j}
        \node (n\i-\j) at (\x,#1+1-\x-\y*2) {}; 
      }
    }

    \foreach \i [evaluate=\i as \next using int(\i+1)] in {1,...,\numexpr\layers-1} {
      \pgfmathtruncatemacro{\curr}{#1 - \i+1}
      \pgfmathtruncatemacro{\nxt}{#1 - \next+1}
      \foreach \j in {0,...,\curr} {
        \foreach \k in {0,...,\nxt} {
            \pgfmathparse{int(\j - \k)}
          \let\diff\pgfmathresult
          \ifnum\diff=0
          \draw (n\i-\j) -- (n\next-\k);
          \fi
          \ifnum\diff=1
          \draw (n\i-\j) -- (n\next-\k);
          \fi
        }
      }
    }
}

\newcommand{\DrawExtendFishGraph}[1]{%

  \begin{tikzpicture}[scale=1, every node/.style={circle, fill=black, inner sep=1.5pt}]
    \pgfmathtruncatemacro{\layers}{#1}

    \foreach \i in {1,...,\layers} {
      \pgfmathtruncatemacro{\nodesinlayer}{#1 - \i}
      \pgfmathtruncatemacro{\x}{\i}
      \foreach \j in {0,...,\nodesinlayer} {
        \pgfmathtruncatemacro{\y}{\j}
        \node (n\i-\j) at (\x,#1-\x-\y*2) {}; 
      }
    }

    \pgfmathtruncatemacro{\extendnodes}{2*#1+1}
    \foreach \j in {0,...,\extendnodes} {
        \pgfmathsetmacro{\ycoord}{#1 + 0.5 - \j}
        \node[fill=red] (e\j) at (0.5,\ycoord) {};
        
    }

    \foreach \i [evaluate=\i as \next using int(\i+1)] in {1,...,\numexpr\layers-1} {
      \pgfmathtruncatemacro{\curr}{#1 - \i}
      \pgfmathtruncatemacro{\nxt}{#1 - \next}
      \foreach \j in {0,...,\curr} {
        \foreach \k in {0,...,\nxt} {
            \pgfmathparse{int(\j - \k)}
          \let\diff\pgfmathresult
          \ifnum\diff=0
          \draw (n\i-\j) -- (n\next-\k);
          \fi
          \ifnum\diff=1
          \draw (n\i-\j) -- (n\next-\k);
          \fi
        }
      }
    }

    \foreach \j in {0,...,\numexpr\layers-1} {
        \pgfmathtruncatemacro{\up}{2*\j+1}
        \pgfmathtruncatemacro{\down}{2*\j+2}
        \draw (n1-\j) -- (e\up);
        \draw (n1-\j) -- (e\down);
    }
  \end{tikzpicture}
}

\newcommand{\inFishGraph}[1]{%

    \pgfmathtruncatemacro{\layers}{#1}

    \foreach \i in {1,...,\layers} {
      \pgfmathtruncatemacro{\nodesinlayer}{#1 - \i}
      \pgfmathtruncatemacro{\x}{\i}
      \foreach \j in {0,...,\nodesinlayer} {
        \pgfmathtruncatemacro{\y}{\j}
        \node (n\i-\j) at (\x,#1-\x-\y*2) {}; 
      }
    }

    \foreach \i [evaluate=\i as \next using int(\i+1)] in {1,...,\numexpr\layers-1} {
      \pgfmathtruncatemacro{\curr}{#1 - \i}
      \pgfmathtruncatemacro{\nxt}{#1 - \next}
      \foreach \j in {0,...,\curr} {
        \foreach \k in {0,...,\nxt} {
            \pgfmathparse{int(\j - \k)}
          \let\diff\pgfmathresult
          \ifnum\diff=0
          \draw (n\i-\j) -- (n\next-\k);
          \fi
          \ifnum\diff=1
          \draw (n\i-\j) -- (n\next-\k);
          \fi
        }
      }
    }
}

\newcommand{\inExtendsFishGraph}[1]{%
    \pgfmathtruncatemacro{\layers}{#1}

    \foreach \i in {0,...,\layers} {
      \pgfmathtruncatemacro{\nodesinlayer}{#1 - \i}
      \pgfmathtruncatemacro{\x}{\i}
      \foreach \j in {0,...,\nodesinlayer} {
        \pgfmathtruncatemacro{\y}{\j}
        \node (n\i-\j) at (\x,#1-\x-\y*2) {}; 
      }
    }
    \node (gup) at (0,#1+1) {};
    \node (gd) at (0,-#1-1) {};    

    \foreach \i [evaluate=\i as \next using int(\i+1)] in {0,...,\numexpr\layers-1} {
      \pgfmathtruncatemacro{\curr}{#1 - \i}
      \pgfmathtruncatemacro{\nxt}{#1 - \next}
      \foreach \j in {0,...,\curr} {
        \foreach \k in {0,...,\nxt} {
            \pgfmathparse{int(\j - \k)}
          \let\diff\pgfmathresult
          \ifnum\diff=0
          \draw (n\i-\j) -- (n\next-\k);
          \fi
          \ifnum\diff=1
          \draw (n\i-\j) -- (n\next-\k);
          \fi
        }
      }
    }

    \pgfmathtruncatemacro{\extendnodes}{2*#1+1}
    \foreach \j in {0,...,\extendnodes} {
        \pgfmathsetmacro{\ycoord}{#1 + 0.5 - \j}
        \node[fill=red,inner sep=1.5pt] (e\j) at (0.5,\ycoord) {};
    }

    \draw (n0-0) -- (e0);
    \draw (n0-#1) -- (e\extendnodes);
    \draw (gup) -- (e0);
    \draw (gd) -- (e\extendnodes);

}

\newcommand{\inExtendFishGraph}[1]{%
    \pgfmathtruncatemacro{\layers}{#1}

    \foreach \i in {1,...,\layers} {
      \pgfmathtruncatemacro{\nodesinlayer}{#1 - \i}
      \pgfmathtruncatemacro{\x}{\i}
      \foreach \j in {0,...,\nodesinlayer} {
        \pgfmathtruncatemacro{\y}{\j}
        \node (n\i-\j) at (\x,#1-\x-\y*2) {}; 
      }
    }

    \pgfmathtruncatemacro{\extendnodes}{2*#1+1}
    \foreach \j in {0,...,\extendnodes} {
        \pgfmathsetmacro{\ycoord}{#1 + 0.5 - \j}
        \node[fill=red] (e\j) at (0.5,\ycoord) {};
        
    }

    \foreach \i [evaluate=\i as \next using int(\i+1)] in {1,...,\numexpr\layers-1} {
      \pgfmathtruncatemacro{\curr}{#1 - \i}
      \pgfmathtruncatemacro{\nxt}{#1 - \next}
      \foreach \j in {0,...,\curr} {
        \foreach \k in {0,...,\nxt} {
            \pgfmathparse{int(\j - \k)}
          \let\diff\pgfmathresult
          \ifnum\diff=0
          \draw (n\i-\j) -- (n\next-\k);
          \fi
          \ifnum\diff=1
          \draw (n\i-\j) -- (n\next-\k);
          \fi
        }
      }
    }

    \foreach \j in {0,...,\numexpr\layers-1} {
        \pgfmathtruncatemacro{\up}{2*\j+1}
        \pgfmathtruncatemacro{\down}{2*\j+2}
        \draw (n1-\j) -- (e\up);
        \draw (n1-\j) -- (e\down);
    }
}

\tikzset{
  dot/.style={circle, draw, inner sep=1.5pt, outer sep=1pt}
}
\newcommand{\ButterflyUnit}[6]{%

\node[dot] ({#1}0) at ($ (#1) + (#2:#3) $) {};
\node[dot] ({#1}1) at ($ (#1) + (-#2:#3) $) {};

\draw (#1) -- ({#1}0);
\draw (#1) -- ({#1}1);

\node[dot] (#5) at ($ ({#1}0) + (#4,0) $) {};
\node[dot] (#6) at ($ ({#1}1) + (#4,0) $) {};

\draw (#5) -- ({#1}0);
\draw (#5) -- ({#1}1);
\draw (#6) -- ({#1}0);
\draw (#6) -- ({#1}1);
}
\newcommand{\ApplyButterflyOperator}[6]{%

\foreach \i in {0,...,#2} {
  \pgfmathtruncatemacro{\j}{2*\i}
  \pgfmathtruncatemacro{\k}{2*\i+1}

  \ButterflyUnit
    {#1\i}
    {#3}{#4}{#5}
    {#6\j}{#6\k}
}

}

\newcommand{\BinaryTreeUnit}[5]{%
  \node[dot] (#4) at ($ (#1) + (#2:#3) $) {};
  \node[dot] (#5) at ($ (#1) + (-#2:#3) $) {};
  \draw (#1) -- (#4);
  \draw (#1) -- (#5);
}

\newcommand{\ApplyBinaryTreeOperator}[5]{%

\foreach \i in {0,...,#2} {%
  \pgfmathtruncatemacro{\j}{2*\i}
  \pgfmathtruncatemacro{\k}{2*\i+1}

  \BinaryTreeUnit
    {#1\i}
    {#3}{#4}
    {#5\j}{#5\k}
}
}

\usepackage{tikz}
\usepackage{graphicx}

\definecolor{pagridgrey}{HTML}{f1f5f9}
\definecolor{pawire}{HTML}{999999}

\newcommand{\paUnit}{0.01cm}

\newcommand{\paLabelFontSize}{}

\newcommand{\paSpacing}{30}
\newcommand{\paRadius}{15}
\newcommand{\paControl}{8.28427125}

\tikzset{
  paUnit/.code={%
    \renewcommand{\paUnit}{#1}%
    \pgfkeysalso{/tikz/x={#1},/tikz/y={-#1}}%
  },
  paLabelFontSize/.code={%
    \renewcommand{\paLabelFontSize}{#1}%
  },
  pa diagram/.style={
		scale = 1.5,
    x=\paUnit,
    y=-\paUnit,
    line width=0.3pt,
    baseline=(current bounding box.center)
  },
  pa wire/.style={
    draw=pawire
  },
  pa box/.style={
    fill=white,
    draw=black
  },
  pa border/.style={
    draw=pawire,
    dash pattern=on 1.2pt off 1.2pt
  },
  pa label/.style={
    anchor=center,
    inner sep=0pt,
    outer sep=0pt,
    font=\paLabelFontSize
  }
}

\newcommand{\paBackground}[7]{%
  \path[fill=white,draw=none]
    (0,0) rectangle (#1,#2);

  \pgfmathtruncatemacro{\paLastCell}{#7-1}

  \foreach \paIndex in {0,...,\paLastCell}{%
    \pgfmathtruncatemacro{\paParity}{mod(\paIndex+#6,2)}

    \ifnum\paParity=1\relax
      \path[fill=pagridgrey,draw=none]
        ({#5+\paIndex*\paSpacing},0)
        rectangle
        ({#5+(\paIndex+1)*\paSpacing},#2);
    \fi
  }

  \ifnum#4=1\relax
    \draw[pa wire]
      (#3,0) -- (#3,#2);
  \else
    \pgfmathtruncatemacro{\paLastWire}{#4-1}

    \foreach \paIndex in {0,...,\paLastWire}{%
      \draw[pa wire]
        ({#3+\paIndex*\paSpacing},0) --
        ({#3+\paIndex*\paSpacing},#2);
    }
  \fi
}

\newcommand{\paBox}[8]{%
  \begin{scope}[shift={(#1,#2)}]
    \path[pa box]
      (0,0) rectangle (#3,#4);

    \node[pa label]
      at ({#3/2},{#4/2}) {%
      \begingroup%
      \mathsurround=0pt%
      \scalebox{#7}[#8]{%
        \rotatebox[origin=c]{#6}{%
          \ensuremath{#5}%
        }%
      }%
      \endgroup%
    };
  \end{scope}
}

\newcommand{\paMask}[5]{%
  \begin{scope}[shift={(#1,#2)}]
    \path[fill=#5,draw=none]
      (0,0) rectangle (#3,#4);
  \end{scope}
}

\newcommand{\paCup}[3]{%
  \begin{scope}[shift={(#1,#2)}]
    \path[fill=#3,draw=none]
      (0,0)
      .. controls
        (0,\paControl) and
        ({\paRadius-\paControl},\paRadius)
      .. (\paRadius,\paRadius)
      .. controls
        ({\paRadius+\paControl},\paRadius) and
        (\paSpacing,\paControl)
      .. (\paSpacing,0)
      -- cycle;

    \draw[pa wire]
      (0,0)
      .. controls
        (0,\paControl) and
        ({\paRadius-\paControl},\paRadius)
      .. (\paRadius,\paRadius)
      .. controls
        ({\paRadius+\paControl},\paRadius) and
        (\paSpacing,\paControl)
      .. (\paSpacing,0);
  \end{scope}
}

\newcommand{\paCap}[3]{%
  \begin{scope}[shift={(#1,#2)}]
    \path[fill=#3,draw=none]
      (0,0)
      .. controls
        (0,{-\paControl}) and
        ({\paRadius-\paControl},{-\paRadius})
      .. (\paRadius,{-\paRadius})
      .. controls
        ({\paRadius+\paControl},{-\paRadius}) and
        (\paSpacing,{-\paControl})
      .. (\paSpacing,0)
      -- cycle;

    \draw[pa wire]
      (0,0)
      .. controls
        (0,{-\paControl}) and
        ({\paRadius-\paControl},{-\paRadius})
      .. (\paRadius,{-\paRadius})
      .. controls
        ({\paRadius+\paControl},{-\paRadius}) and
        (\paSpacing,{-\paControl})
      .. (\paSpacing,0);
  \end{scope}
}

\newcommand{\paBorder}[2]{%
  \draw[pa border]
    (0,0) rectangle (#1,#2);
}

\theoremstyle{plain}
\newtheorem{theorem}{Theorem}[section]
\newtheorem{lemma}[theorem]{Lemma}
\newtheorem{proposition}[theorem]{Proposition}
\newtheorem{corollary}[theorem]{Corollary}
\newtheorem{question}{Question}

\theoremstyle{definition}
\newtheorem{definition}[theorem]{Definition}
\newtheorem{example}[theorem]{Example}

\theoremstyle{remark}
\newtheorem*{remark}{Remark}

\allowdisplaybreaks

\title{New Subfactors from Sieving Forests}
\author[1,2,3]{Zhengwei Liu\thanks{Email: liuzhengwei@mail.tsinghua.edu.cn}}
\author[1,3]{Fan Lu\thanks{Email: lufan@bimsa.cn}}
\affil[1]{Yau Mathematical Sciences Center, Tsinghua University, Beijing, China}
\affil[2]{Department of Mathematics, Tsinghua University, Beijing, China}
\affil[3]{Beijing Institute of Mathematical Sciences and Applications, Beijing, China}
\date{}

\begin{document}

\maketitle

\begin{abstract}
	We develop a systematic classification theory for exchange relation planar algebras. At the critical rank six, we discover infinitely many new infinite depth subfactors.
	A central result is the equivalence between exchange relation and forest fusion graphs, which reduces the classification problem to the combinatorial study of finite forest data.
	Using this framework, we implement an automated procedure that enables the examination of approximately 34 billion graph configurations and the verification of the associated consistency equations.
	Finally, we establish reflection positivity for the resulting family of planar algebras, ensuring that they arise from subfactors.
\end{abstract}

\tableofcontents

\section{Introduction}

Subfactor theory originates from Jones' remarkable index theorem, which asserts that the index of a subfactor takes values in the set
\[
\{4\cos^2(\pi/n) : n=3,4,\dots\} \cup [4,\infty],
\]
and that every value in this set can be realized as the index of some subfactor \cite{Jones1983Index}.

A central objective in subfactor theory is the classification and construction of subfactors. 
The small index classification program aims to classify subfactors whose index lies below a prescribed bound. This program has undergone several major phases. 
Subfactors of index at most $4$ were classified in the 1980s and early 1990s, revealing deep connections with the representation theory of quantum groups, conformal field theory, and knot theory \cite{Ocneanu1988Quantized,Goodman1989Coxeter,BionNadal1991example,Izumi1991Application,Izumi1994flatness,Kawahigashi1995flatness,Izumi1993Classification,Hong1995Subfactors,Popa1994Classification}. 
Haagerup subsequently initiated the study of subfactors with index greater than $4$ and obtained a classification up to index $3+\sqrt{3}$ \cite{Haagerup1994Principal}, with several parts of the argument established in subsequent works \cite{Bisch1998Principal,Asaeda1999Exotic, Asaeda2009Haagerups, Bigelow2012Constructing}.
Further major progress culminated in the classification of subfactors up to index $5$, accompanied by the development of a variety of combinatorial and number-theoretic techniques \cite{Morrison2012Subfactors,Morrison2012Subfactorsa,Izumi2012Subfactors,Penneys2012Subfactors,Izumi2015Subfactors}.
More recently, the classification has been extended to index $5\frac{1}{4}$ \cite{Afzaly2023classification}, with sharper bounds known in special cases: for instance, $1$-supertransitive subfactors have been classified up to index $3+\sqrt{5}$ \cite{Morrison2014little}, and $1$-supertransitive subfactors without intermediates up to index $6\frac{1}{5}$ \cite{Liu20151}.

Popa's deep result shows that classifying amenable subfactors is equivalent to classifying their standard invariants, which admit three axiomatizations: Ocneanu's paragroups, Popa's $\lambda$-lattices, and Jones' subfactor planar algebras \cite{Popa1994Classification, Ocneanu1988Quantized,Popa1995axiomatization,Jones1999Planar,Jones2021Planar}.
When Jones first introduced planar algebras in \cite{Jones1999Planar}, he proposed a skein-theoretic approach to classification based on generators and relations, conceptually distinct from the small index classification program.
Building on this framework, Bisch and Jones initiated the classification of subfactor planar algebras of small dimension generated by a single nontrivial $2$-box.
They classified all such planar algebras whose $3$-box space has dimension at most $13$, a class that includes the Fuss--Catalan planar algebras \cite{Bisch2000Singly,Bisch2003Singly}.
Much later, Bisch, Jones, and Liu extended this classification to dimension $14$, thereby encompassing the BMW planar algebras \cite{Bisch2017Singly}.

During the small dimension classification, any planar algebra whose $3$-box space has dimension at most $13$ necessarily satisfies an \emph{exchange relation}. This concept was introduced by Landau in \cite{Landau2002Exchange}, motivated by the exchange relation of a biprojection in \cite{Bisch1994note}. 
The first author initiated the skein-theoretic classification of planar algebras with multiple generators in \cite{Liu2016Exchange}. In particular, he classified exchange relation planar algebras with two generators, as well as commute relation planar algebras with an arbitrary number of generators. He also classified singly generated planar algebras satisfying the Yang--Baxter relation in \cite{Liu2016Yang}, which generalizes the exchange relation. In the same work, he constructed a family of subfactor planar algebras interpolating certain quantum subgroups, related to conformal inclusions.

Despite the success of various classification programs, new subfactors arising from these classifications remain relatively scarce. 
Notable examples include the Haagerup subfactor \cite{Haagerup1994Principal}, the extended Haagerup subfactor \cite{Bigelow2012Constructing}, and the Asaeda--Haagerup subfactor \cite{Asaeda1999Exotic}. 
This scarcity reflects an intrinsic rigidity at small index or low rank (the dimension of the $2$-box space): 
most examples produced by existing classification methods arise from well-understood constructions \cite{Wenzl1988Hecke,Birman1989Braids,Murakami1987Kauffman,Wenzl1990Quantum,Xu1998New,Bisch1997Algebras}. 
To move beyond this plateau, new structural approaches are required that can systematically explore a broader landscape of planar algebras.

In this work, we focus on exchange relation planar algebras. To axiomatize the $2$-box space of a planar algebra, we introduce the notion of a \emph{fusion bialgebra}. We further define a combinatorial invariant, the \emph{fusion graph}, and establish the following central result.

\begin{theorem}
A fusion bialgebra satisfies the exchange relation if and only if every fusion graph associated to a minimal idempotent is a forest.
\end{theorem}

\begin{figure}[H]
	\centering
	\begin{tikzpicture}
			\node[dot] (AS) at (-1,0) {};
			\node[dot] (A0) at (0,0) {};
			\ApplyBinaryTreeOperator{A}{0}{60}{1.5}{B}
			\ApplyBinaryTreeOperator{B}{1}{35}{1}{C}
			\ApplyBinaryTreeOperator{C}{3}{20}{1}{D}
			\draw (A0) -- (AS);
			\foreach \i in {0,...,7} {
				\node at ($ (D\i) + (0.5,0) $) {$ \dots $};
			}
	\end{tikzpicture}
	\caption{The binary tree}
	\label{fig: introduction binary tree}
\end{figure}
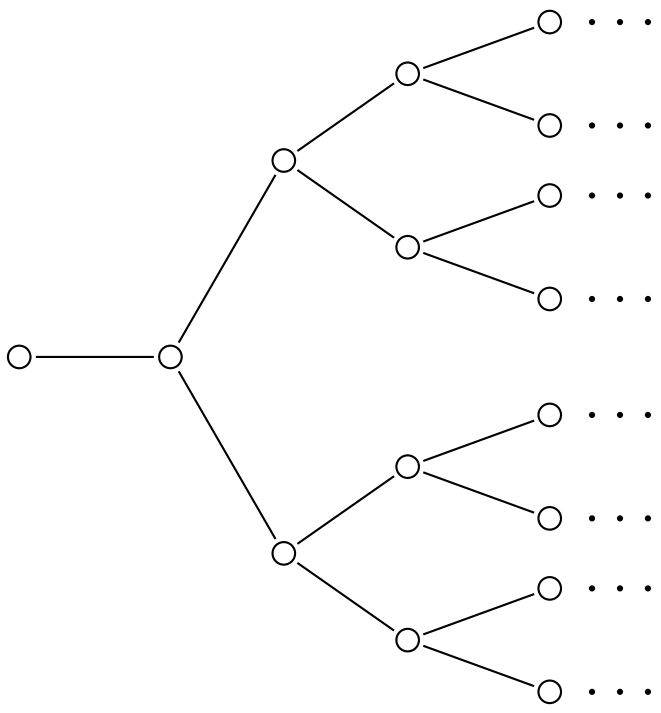

This structural characterization reduces the study of exchange relation planar algebras to a finite combinatorial problem. 
Using this framework, we classify exchange relation fusion bialgebras up to rank six and observe a clear change in behavior across ranks. 
At rank three, we obtain a new algebraic family of semisimple planar algebras, with Jones index $-1$ and principal graph given by an infinite binary tree (see Fig.~\ref{fig: introduction binary tree}). This example is closely related to the Delannoy category \cite{HarmanSnowdenSnyder2024}.
In contrast, the classification up to rank five yields only subfactors arising from previously known examples.
At the critical rank six, however, the situation changes: we construct a family of infinite depth subfactors, providing new subfactor examples arising from exchange relation planar algebras.

\begin{theorem}
There exists a fixed forest type whose associated fusion bialgebras give rise to an infinite family of infinite depth subfactors.
These subfactors have principal graphs shown in Fig.~\ref{fig: introduction butterfly binary tree}, and their Jones index values form the set
\[
\{16\cos^2(\pi/n) : n=5,6,\dots\}\cup[16,+\infty].
\]
	\begin{figure}[H]
		\centering
		\begin{tikzpicture}
				\node[dot] (A-1) at (-1,-1) {};
				\node[dot] (A-2) at (-1,-2) {};
				\node[dot] (A-3) at (-1,1) {};
				\node[dot] (AS) at (-1,0) {};
				\node[dot] (A0) at (0,0) {};
				\draw (A0) -- (AS);
				\draw (A0) -- (A-1);
				\draw (A0) -- (A-2);
				\draw (A0) -- (A-3);
		\ApplyButterflyOperator{A}{0}{60}{1.5}{1}{B}
		\ApplyButterflyOperator{B}{1}{35}{1}{1}{C}
		\ApplyButterflyOperator{C}{3}{20}{1}{1}{D}
		\foreach \i in {0,...,7} {
			\node at ($ (D\i) + (0.5,0) $) {$ \dots $};
		}
		\end{tikzpicture}
		\caption{The butterfly binary tree}
		\label{fig: introduction butterfly binary tree}
	\end{figure}
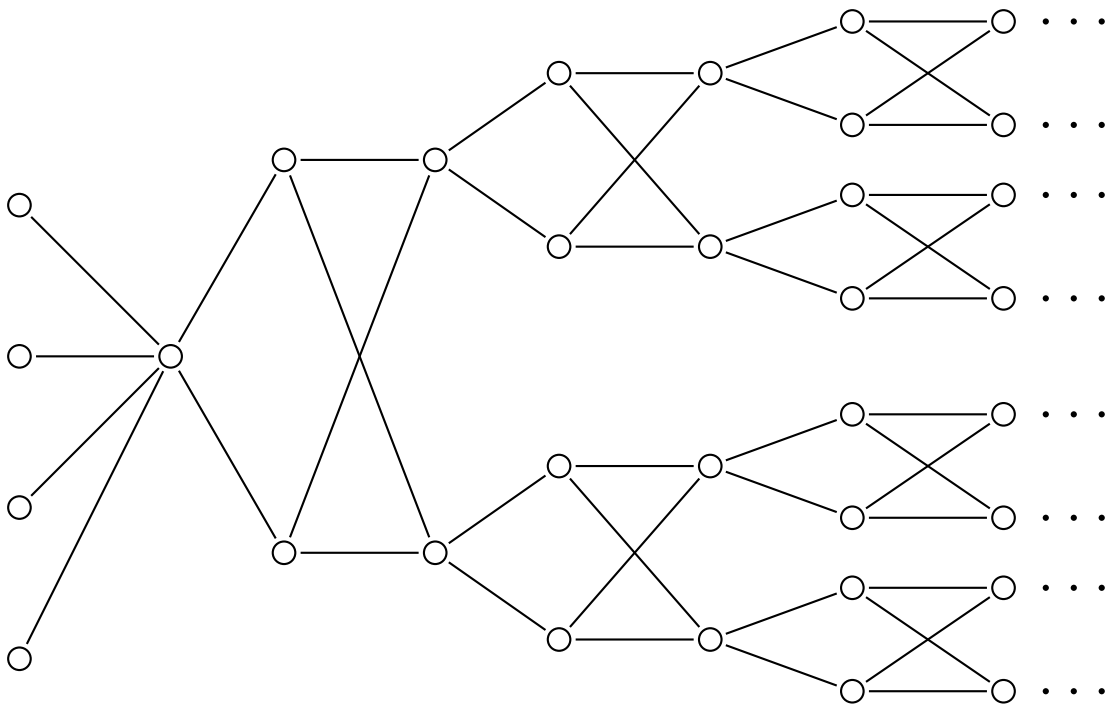
\end{theorem}

To obtain these results, we develop a systematic framework for analyzing exchange relation planar algebras.
As in many skein-theoretic settings, three fundamental issues arise: evaluation, consistency, and unitarity.
Our approach begins by establishing an explicit evaluation algorithm and deriving the associated consistency equations for exchange relation planar algebras. These equations play a role analogous to the pentagon equations in fusion categories, and can be expressed as polynomial systems of degree at most three.

Working within the fusion bialgebra formalism, we then use the equivalence between the exchange relation and forest fusion graphs to simplify the consistency equations. For a fixed forest type, the consistency equations reduce dramatically to an overdetermined system consisting of linear equations together with quadratic associativity constraints. In this reduction, the number of variables collapses from $O(n^4)$ to $n$, where $n$ denotes the rank, and the resulting systems can, in principle, be solved by hand in each individual case.

The main difficulty lies in the sheer number of forest types. To address this purely combinatorial explosion, we use computer assistance as a scalable tool to enumerate forest types and to check the resulting consistency systems.
After obtaining the full list of algebraic solutions, we observe that the forest structure alone determines whether a fusion bialgebra arises from a free product or a tensor product. This yields an efficient sieve that removes all cases corresponding to such constructions.
Owing to its combinatorial nature, this sieve is well suited to direct verification, and automation makes it feasible to apply uniformly across a large search space, for example, about 34 billion graph configurations at rank six.

After this sieving process, the remaining forest types form a small collection of candidates for new examples. To determine which of these give rise to subfactors, we address the final obstacle of unitarity by establishing reflection positivity. This is achieved by constructing all minimal idempotents and deriving explicit trace formulas, as developed in \S~\ref{section:new_subfactors_from_rank6}. We then determine the parameter values for which reflection positivity holds and subfactors are obtained. For the forest type appearing in our main theorem, this analysis leads to the construction of an infinite family of infinite depth subfactors.

The sieving process is summarized in Table~\ref{table: introduction sieving process}, which illustrates the dramatic reduction from combinatorial possibilities to genuine subfactor examples as the rank increases.
\begin{table}[htbp]
	\centering
	\caption{Summary of the sieving process for fusion graphs}
	\begin{tabular}{cccc}
		\toprule
		Rank $n$ & Forest types & Algebraic solutions & Subfactors \\
		\midrule
		3 & 16 & 7 & 6 \\
		4 & 1{,}024 & 24 & 20 \\
		5 & 1{,}048{,}576 & 88 & 61 \\
		6 & 34{,}359{,}738{,}368 & 275 & 203 \\
		\bottomrule
		\end{tabular}
	\label{table: introduction sieving process}
\end{table}

This paper builds upon our earlier arXiv preprint \cite{lu2024classificationexchangerelationplanar}, where the general framework was introduced. While \cite{lu2024classificationexchangerelationplanar} will not be submitted for publication, the present work extends the classification from rank 5 to rank 6, and construct two explicit examples.

\section{Preliminaries}

\subsection{Subfactor planar algebra and exchange relation}\label{expadef}
We refer the reader to \cite{Jones1999Planar,Jones2012Quadratic} for an introduction to planar algebras and to \cite{Landau2002Exchange,Liu2016Exchange} for details of exchange relation planar algebras.

In our framework, we consider non-degenerate, spherical, irreducible planar algebras generated by 2-boxes over a field $ \mathbb{K} $ that is not necessarily algebraically closed. These planar algebras must be semisimple. For subfactor planar algebras, we take $ \mathbb{K} = \mathbb{C} $. We use the left side of an asymmetric letter instead of $ \star $ to indicate a distinguished interval that is always unshaded. The alternative shading on a planar tangle is determined by the distinguished interval. From the perspective of skein theory, a labelled planar tangle can be interpreted as a labelled 4-valent planar graph by shrinking a 2-box to a crossing and labeling the letter on the left side as follows.
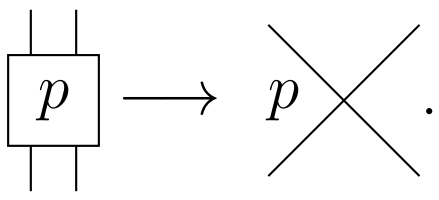
\begin{align}
	\begin{tikzpicture}[inner sep=0pt,minimum size=6mm,baseline={([yshift=-0.5ex]current bounding box.center)}]
		\node (i) at (0,0) [rectangle, draw]{$ p $};
		\draw (-0.15,0.3) -- (-0.15,0.6);
		\draw (0.15,0.3) -- (0.15,0.6);
		\draw (0.15,-0.3) -- (0.15,-0.6);
		\draw (-0.15,-0.3) -- (-0.15,-0.6);
	\end{tikzpicture}
	\longrightarrow
	\begin{tikzpicture}[inner sep=0pt,minimum size=6mm,baseline={([yshift=-0.5ex]current bounding box.center)}]
		\draw (0,0) -- (1,1);
		\draw (0,1) -- (1,0);
		\node at (0.1,0.5) {$ p $};
	\end{tikzpicture}.
\end{align}
We adopt both notations in the paper.

\subsubsection{The structure of 2-box space}\label{structure of 2 boxes}

The algebraic structure of 2-boxes consists of trace, adjoint, dual/contragredient, multiplication, and convolution. We sketch the structure of 2-boxes of a planar algebra $ \mathcal{P} $ in this subsection.

We assume the 2-box space $ \mathcal{P}_{2,+} $ is abelian and semisimple in the paper. More specifically, $ \mathcal{P}_{2,+} \cong \bigoplus\limits_{i=0}^{n-1} \mathbb{K} $. Let $ L_2 = \{p_i\}_{0\le i \le n-1} $ be pairwise orthogonal minimal idempotents that generate $ \mathcal{P}_{2,+} $.

The adjoint structure of 2-boxes is the $ * $ structure. Pictorially, it is a reflection across a horizontal line, for example,
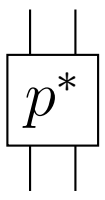
\begin{align}\label{adjoint}
	\begin{tikzpicture}[inner sep=0pt,minimum size=6mm,baseline={([yshift=-0.5ex]current bounding box.center)}]
		\node (i) at (0,0) [rectangle, draw]{$ p^* $};
		\draw (-0.15,0.3) -- (-0.15,0.6);
		\draw (0.15,0.3) -- (0.15,0.6);
		\draw (0.15,-0.3) -- (0.15,-0.6);
		\draw (-0.15,-0.3) -- (-0.15,-0.6);
	\end{tikzpicture} :=
	
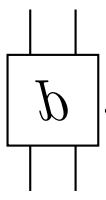
\begin{tikzpicture}[inner sep=0pt,minimum size=6mm,baseline={([yshift=-0.5ex]current bounding box.center)}]
		\node (i) at (0,0) [rectangle, draw, yscale=-1]{$ p $};
		\draw (-0.15,0.3) -- (-0.15,0.6);
		\draw (0.15,0.3) -- (0.15,0.6);
		\draw (0.15,-0.3) -- (0.15,-0.6);
		\draw (-0.15,-0.3) -- (-0.15,-0.6);
	\end{tikzpicture}.
\end{align}
We require that $ p_i^* = p_i $, i.e., each $ p_i $ is a minimal projection.
Let $ p_0 = \frac{1}{\delta} 

\begin{tikzpicture}[inner sep=0pt,minimum size=6mm,baseline={([yshift=-0.5ex]current bounding box.center)},scale=0.3]
		\draw (0,1) .. controls (0,0) and (1,0) .. (1,1);
		\draw (0,-1) .. controls (0,0) and (1,0) .. (1,-1);
	\end{tikzpicture} $ be the Jones projection, and $ \delta (\ne 0) $ be the value of a circle.

\begin{align}\label{circle}
	\begin{tikzpicture}[inner sep=0pt,minimum size=6mm,baseline={([yshift=-0.5ex]current bounding box.center)}]
		\draw (0,0) circle [radius=0.3];
	\end{tikzpicture} = \delta.
\end{align}
The resolution of identity is
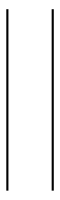
\begin{align}\label{ROI}
	\begin{tikzpicture}[inner sep=0pt,minimum size=6mm,baseline={([yshift=-0.5ex]current bounding box.center)}]
		\draw (-0.15,-0.6) -- (-0.15,0.6);
		\draw (0.15,-0.6) -- (0.15,0.6);
	\end{tikzpicture}
	= \sum\limits_{i=0}^{n-1}
	
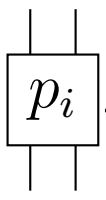
\begin{tikzpicture}[inner sep=0pt,minimum size=6mm,baseline={([yshift=-0.5ex]current bounding box.center)}]
		\node (i) at (0,0) [rectangle, draw]{$ p_{i} $};
		\draw (-0.15,0.3) -- (-0.15,0.6);
		\draw (0.15,0.3) -- (0.15,0.6);
		\draw (0.15,-0.3) -- (0.15,-0.6);
		\draw (-0.15,-0.3) -- (-0.15,-0.6);
	\end{tikzpicture}.
\end{align}

We define the dual of a 2-box $ p $ to be the $ 180^{\circ} $ rotation of itself, and denote it by $ \overline{p} $.
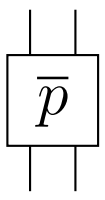
\begin{align}\label{dual}
	\begin{tikzpicture}[inner sep=0pt,minimum size=6mm,baseline={([yshift=-0.5ex]current bounding box.center)}]
		\node (i) at (0,0) [rectangle, draw]{$ \overline{p} $};
		\draw (-0.15,0.3) -- (-0.15,0.6);
		\draw (0.15,0.3) -- (0.15,0.6);
		\draw (0.15,-0.3) -- (0.15,-0.6);
		\draw (-0.15,-0.3) -- (-0.15,-0.6);
	\end{tikzpicture} :=
	
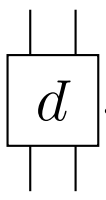
\begin{tikzpicture}[inner sep=0pt,minimum size=6mm,baseline={([yshift=-0.5ex]current bounding box.center)}]
		\node (i) at (0,0) [rectangle, draw, rotate = 180]{$ p $};
		\draw (-0.15,0.3) -- (-0.15,0.6);
		\draw (0.15,0.3) -- (0.15,0.6);
		\draw (0.15,-0.3) -- (0.15,-0.6);
		\draw (-0.15,-0.3) -- (-0.15,-0.6);
	\end{tikzpicture}.
\end{align}
Note that $ \overline{\overline{p}} = p $ and the dual of a minimal projection is also a minimal projection. The generators $ \{p_i\}_{0\le i \le n-1} $ are divided into two parts, elements that are dual of each other and self-dual elements. The dual operation extends naturally to subscript such that $ \overline{p_i} = p_{\overline{i}} $.

The irreducible condition, $ \dim \mathcal{P}_{1,\pm} = 1 $, means that adding a cap to a 2-box gives the scalar multiple of a strand.
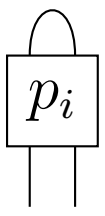
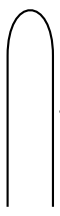
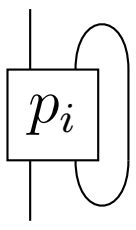
\begin{align}
	\begin{tikzpicture}[inner sep=0pt,minimum size=6mm,baseline={([yshift=-0.5ex]current bounding box.center)}]
		\node (i) at (0,0) [rectangle, draw] {$ p_i $};
		\draw (-0.15,-0.3) -- (-0.15,-0.7);
		\draw (0.15,-0.3) -- (0.15,-0.7);
		\draw (-0.15,0.3) .. controls (-0.15,0.7) and (0.15,0.7) .. (0.15,0.3);
	\end{tikzpicture}  =c_i \
	\begin{tikzpicture}[inner sep=0pt,minimum size=6mm,baseline={([yshift=-0.5ex]current bounding box.center)}]
		\draw (-0.15,-0.7) -- (-0.15,0.3) .. controls (-0.15,0.7) and (0.15,0.7) .. (0.15,0.3) -- (0.15,-0.7);
	\end{tikzpicture},\quad
	\begin{tikzpicture}[inner sep=0pt,minimum size=6mm,baseline={([yshift=-0.5ex]current bounding box.center)}]
		\node (i) at (0,0) [rectangle, draw] {$ p_i $};
		\draw (-0.15,-0.3) -- (-0.15,-0.7);
		\draw (-0.15,0.3) -- (-0.15,0.7);
		\draw (0.15,0.3) .. controls (0.15,0.7) and (0.5,0.7) .. (0.5,0.3) -- (0.5,-0.3);
		\draw (0.15,-0.3) .. controls (0.15,-0.7) and (0.5,-0.7) .. (0.5,-0.3);
	\end{tikzpicture} = \frac{d_i}{\delta} \
	\begin{tikzpicture}[inner sep=0pt,minimum size=6mm,baseline={([yshift=-0.5ex]current bounding box.center)}]
		\draw (0,-0.7) --  (0,0.7);
	\end{tikzpicture}.
\end{align}
By semisimplicity, each $ d_i $ must be nonzero. In the subfactor planar algebra, all $ d_i $ are required to be positive numbers.

We define multiplication in $ \mathcal{P}_{2,+} $ as vertical composition
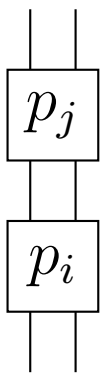
\begin{align}\label{multiplication}
	p_i p_j :=
	\begin{tikzpicture}[inner sep=0pt,minimum size=6mm,baseline={([yshift=-0.5ex]current bounding box.center)}]
		\node (i) at (0,0) [rectangle, draw]{$ p_i $};
		\node (j) at (0,1) [rectangle, draw] {$ p_j $};
		\draw (0.15,0.3) -- (0.15,0.7);
		\draw (0.15,-0.3) -- (0.15,-0.7);
		\draw (-0.15,0.3) -- (-0.15,0.7);
		\draw (-0.15,-0.3) -- (-0.15,-0.7);
		\draw (-0.15,1.3) -- (-0.15,1.7);
		\draw (0.15,1.3) -- (0.15,1.7);
	\end{tikzpicture}
	=\delta_{ij}
	
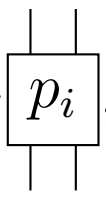
\begin{tikzpicture}[inner sep=0pt,minimum size=6mm,baseline={([yshift=-0.5ex]current bounding box.center)}]
		\node (i) at (0,0) [rectangle, draw]{$ p_{i} $};
		\draw (-0.15,0.3) -- (-0.15,0.6);
		\draw (0.15,0.3) -- (0.15,0.6);
		\draw (0.15,-0.3) -- (0.15,-0.6);
		\draw (-0.15,-0.3) -- (-0.15,-0.6);
	\end{tikzpicture},
\end{align}
and convolution as horizontal composition
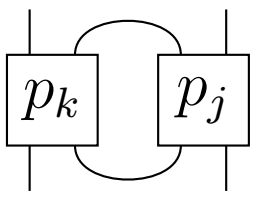
\begin{align}\label{convolution}
	p_k*p_j := \delta \
	\begin{tikzpicture}[inner sep=0pt,minimum size=6mm,baseline={([yshift=-0.5ex]current bounding box.center)}]
		\node (k) at (0,0) [rectangle, draw]{$ p_k $};
		\node (j) at (1,0) [rectangle, draw] {$ p_j $};
		\draw (0.15,0.3) .. controls (0.15,0.6) and (0.85,0.6) .. (0.85,0.3);
		\draw (0.15,-0.3) .. controls (0.15,-0.6) and (0.85,-0.6) .. (0.85,-0.3);
		\draw (-0.15,0.3) -- (-0.15,0.6);
		\draw (-0.15,-0.3) -- (-0.15,-0.6);
		\draw (1.15,0.3) -- (1.15,0.6);
		\draw (1.15,-0.3) -- (1.15,-0.6);
	\end{tikzpicture}
	= \sum_{i=0}^{n-1} {N}_{kj}^{i}
	
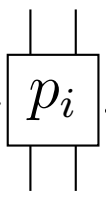
\begin{tikzpicture}[inner sep=0pt,minimum size=6mm,baseline={([yshift=-0.5ex]current bounding box.center)}]
		\node (i) at (0,0) [rectangle, draw]{$ p_{i} $};
		\draw (-0.15,0.3) -- (-0.15,0.6);
		\draw (0.15,0.3) -- (0.15,0.6);
		\draw (0.15,-0.3) -- (0.15,-0.6);
		\draw (-0.15,-0.3) -- (-0.15,-0.6);
	\end{tikzpicture}.
\end{align}
Thus $ c_0 = 1$ and $c_i = 0 $ for $ 1 \le i \le n-1 $. Eq.~\eqref{convolution} is called the fusion rule of $ \mathcal{P}_{2,+} $. The $ \{{N}_{kj}^{i}\}_{0\le k, j, i \le n-1} $ are called fusion coefficients. They are non-negative real numbers in the subfactor planar algebra by Schur product theorem in \cite{Liu2016Exchange}. If we fix a subscript $ k $, $ {N}_{k\cdot}^{\cdot} $ is called the fusion matrix of $ p_k $.

The inner product on $ \mathcal{P}_{m,\pm} $ is defined to be $ \langle a,b \rangle := \text{tr}_{m}(b^*a) $ where $ \text{tr}_{m}(p) = 
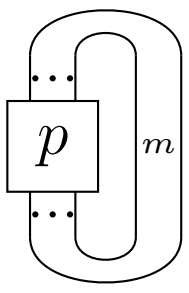
\begin{tikzpicture}[inner sep=0pt,minimum size=6mm,baseline={([yshift=-0.5ex]current bounding box.center)}]
		\node (i) at (0,0) [rectangle, draw]{$ p $};
		\draw (-0.15,0.3) -- (-0.15,0.6);
		\draw (0.15,0.3) -- (0.15,0.6);
		\draw (0.15,-0.3) -- (0.15,-0.6);
		\draw (-0.15,-0.3) -- (-0.15,-0.6);
		\draw (0.15,0.6) .. controls (0.15,0.8) and (0.55,0.8) .. (0.55,0.6);
		\draw (0.15,-0.6) .. controls (0.15,-0.8) and (0.55,-0.8) .. (0.55,-0.6);
		\draw (0.55,0.6) -- (0.55,-0.6);
		\draw (-0.15,0.6) .. controls (-0.15,1) and (0.85,1) .. (0.85,0.6);
		\draw (-0.15,-0.6) .. controls (-0.15,-1) and (0.85,-1) .. (0.85,-0.6);
		\draw (0.85,0.6) -- (0.85,-0.6);
		\node (u) at (0,0.45) {$ ... $};
		\node (d) at (0,-0.45) {$ ... $};
		\node (n) at (0.7,0) {\tiny$ m $};
	\end{tikzpicture} $ is the unnormalized Markov trace. The spherical and non-degenerate properties of planar algebras require that the Markov trace is isotopy invariant on a sphere and is a non-degenerate bilinear form on each $ m $-box space $ \mathcal{P}_{m} $. In the subfactor planar algebra, the Markov trace should be positive definite.

The consistency condition of planar algebras requires that different operations on $ 2 $-boxes should be compatible with each other, which gives restrictions on fusion coefficients.

\begin{proposition}\label{basic_cons}
	The fusion coefficients satisfy Frobenius reciprocity
	\begin{align}\label{frobenius}
		N_{kj}^{i}d_i = N_{j\overline{i}}^{\overline{k}}d_{\overline{k}} = N_{\overline{i}k}^{\overline{j}}d_{\overline{j}} = N_{\overline{j}\overline{k}}^{\overline{i}}d_{\overline{i}} = N_{\overline{k} i}^{j}d_j = N_{i\overline{j}}^{k}d_k.
	\end{align}
	Moreover,
	\begin{align}
		N_{kj}^0   & = \delta_{k\overline{j}}d_k,                   \\
		N_{kj}^{i} & = N_{\overline{j}\overline{k}}^{\overline{i}}, \\
		d_i        & = d_{\overline{i}},                            \\
		\delta^{2} & = \sum_{i=0}^{n-1} d_i.
	\end{align}
\end{proposition}
\begin{proof}
	Isotopy and spherical property of a planar algebra gives
	\begin{equation}
		\begin{aligned}
			\delta \
			\begin{tikzpicture}[inner sep=0pt,minimum size=6mm,baseline={([yshift=-0.5ex]current bounding box.center)}]
				\node (i) at (0,1) [rectangle, draw]{$ p_i $};
				\node (j) at (1,0) [rectangle, draw, rotate=90] {$ p_j $};
				\node (k) at (0,-1) [rectangle, draw]{$ p_k $};
				\draw (0.15,0.7) .. controls +(down:5mm) and+(left:5mm) .. (0.7,0.15);
				\draw (0.15,-0.7) .. controls +(up:5mm) and+(left:5mm) .. (0.7,-0.15);
				\draw (1.3,0.15) .. controls +(right:5mm) and +(down:5mm) .. (1.8,0.7) -- (1.8,1.3) ;
				\draw (1.3,-0.15) .. controls +(right:5mm) and +(up:5mm) .. (1.8,-0.7) -- (1.8,-1.3) ;
				\draw (-0.15,0.7) -- (-0.15,-0.7);
				\draw (0.15,1.3) .. controls (0.15,1.8) and (1.8, 1.8) ..  (1.8,1.3);
				\draw (-0.15,1.3) ..controls (-0.15,1.8) and (-0.6, 1.8) .. (-0.6,1.3);
				\draw (0.15,-1.3) .. controls (0.15,-1.8) and (1.8,-1.8) .. (1.8,-1.3);
				\draw (-0.15,-1.3) ..controls (-0.15,-1.8) and (-0.6,-1.8) .. (-0.6,-1.3);
				\draw (-0.6,-1.3) -- (-0.6,1.3);
			\end{tikzpicture} & = \text{tr}_2((p_k*p_j)p_i) = \text{tr}_2((p_j*p_{\overline{i}})p_{\overline{k}}) = \text{tr}_2((p_{\overline{i}}*p_k)p_{\overline{j}})                                                                                    \\
			                                                                                       & = \text{tr}_2((p_{\overline{j}}*p_{\overline{k}})p_{\overline{i}}) = \text{tr}_2((p_{\overline{k}}*p_i)p_j) = \text{tr}_2((p_i*p_{\overline{j}})p_k). \\
		\end{aligned}
	\end{equation}
	By definition, $ \text{tr}_2((p_k*p_j)p_i) = N_{kj}^{i}d_i $, we obtain Frobenius reciprocity.

	It follows from above that $ \text{tr}_2((p_k*p_j)p_0) = N_{kj}^{0} $. The pictorial representation of $ p_0 $ provides another way to compute it.
	\begin{align}
		\text{tr}_2((p_k*p_j)p_0) =
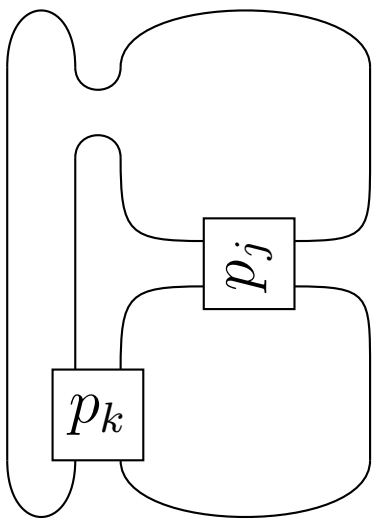
		\begin{tikzpicture}[inner sep=0pt,minimum size=6mm,baseline={([yshift=-0.5ex]current bounding box.center)}]
			\node (j) at (1,0) [rectangle, draw, rotate=90] {$ p_j $};
			\node (k) at (0,-1) [rectangle, draw]{$ p_k $};
			\draw (0.15,0.7) .. controls +(down:5mm) and+(left:5mm) .. (0.7,0.15);
			\draw (0.15,0.7) .. controls (0.15,0.9) and (-0.15,0.9) .. (-0.15,0.7);
			\draw[] (0.15,1.3) .. controls (0.15,1.1) and (-0.15,1.1) .. (-0.15,1.3);
			\draw (0.15,-0.7) .. controls +(up:5mm) and+(left:5mm) .. (0.7,-0.15);
			\draw (1.3,0.15) .. controls +(right:5mm) and +(down:5mm) .. (1.8,0.7) -- (1.8,1.3) ;
			\draw (1.3,-0.15) .. controls +(right:5mm) and +(up:5mm) .. (1.8,-0.7) -- (1.8,-1.3) ;
			\draw (-0.15,0.7) -- (-0.15,-0.7);
			\draw (0.15,1.3) .. controls (0.15,1.8) and (1.8, 1.8) ..  (1.8,1.3);
			\draw (-0.15,1.3) ..controls (-0.15,1.8) and (-0.6, 1.8) .. (-0.6,1.3);
			\draw (0.15,-1.3) .. controls (0.15,-1.8) and (1.8,-1.8) .. (1.8,-1.3);
			\draw (-0.15,-1.3) ..controls (-0.15,-1.8) and (-0.6,-1.8) .. (-0.6,-1.3);
			\draw (-0.6,-1.3) -- (-0.6,1.3);
		\end{tikzpicture} = \delta_{k\overline{j}}d_k.
	\end{align}
	Thus $ N_{kj}^{0} = \delta_{k\overline{j}}d_k $.

	Taking duals on both sides of Eq.~\eqref{convolution} and comparing coefficients of $ p_{\overline{i}} $, we obtain $ N_{kj}^{i} = N_{\overline{j}\overline{k}}^{\overline{i}} $.

	$ d_i = d_{\overline{i}} $ follows from two different ways to compute $ \text{tr}_2(p_i) $.
	\begin{align}
		\text{tr}_2(p_i) =
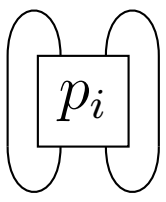
		\begin{tikzpicture}[inner sep=0pt,minimum size=6mm,baseline={([yshift=-0.5ex]current bounding box.center)}]
			\node (i) at (0,0) [rectangle, draw] {$ p_i $};
			\draw (0.15,0.3) .. controls (0.15,0.7) and (0.5,0.7) .. (0.5,0.3) -- (0.5,-0.3);
			\draw (0.15,-0.3) .. controls (0.15,-0.7) and (0.5,-0.7) .. (0.5,-0.3);
			\draw (-0.15,0.3) .. controls (-0.15,0.7) and (-0.5,0.7) .. (-0.5,0.3) -- (-0.5,-0.3);
			\draw (-0.15,-0.3) .. controls (-0.15,-0.7) and (-0.5,-0.7) .. (-0.5,-0.3);
		\end{tikzpicture} = d_i = d_{\overline{i}}.
	\end{align}
	Take trace on both sides of Eq.~\eqref{ROI}, and we obtain $ \delta^{2} = \sum\limits_{i=0}^{n-1} d_i $.
\end{proof}
\begin{remark}
	These equations are called \textbf{basic consistency equations} on planar algebras.
\end{remark}

\subsubsection{Exchange relation}
The exchange relation is, in some sense, the simplest skein relation to construct planar algebras,
because it is determined by the algebraic structure of 2-boxes. For example, group planar algebras are exchange relation planar algebras.

\begin{definition}\label{Def: Exchange Relation}
	Suppose $ \mathcal{P} $ is a planar algebra over $ \mathbb{K} $. If $ \mathcal{P} $ is generated by 2-boxes with the exchange relations
	
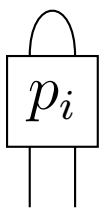
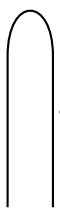
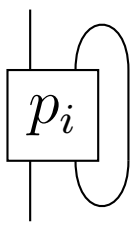
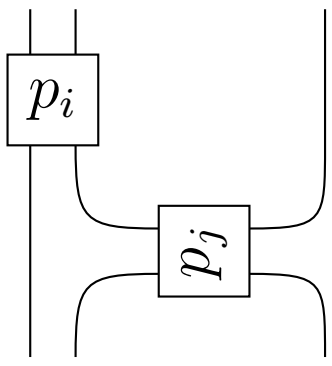
\begin{align}\label{exr1}
		\begin{tikzpicture}[inner sep=0pt,minimum size=6mm,baseline={([yshift=-0.5ex]current bounding box.center)}]
			\node (i) at (0,0) [rectangle, draw] {$ p_i $};
			\draw (-0.15,-0.3) -- (-0.15,-0.7);
			\draw (0.15,-0.3) -- (0.15,-0.7);
			\draw (-0.15,0.3) .. controls (-0.15,0.7) and (0.15,0.7) .. (0.15,0.3);
		\end{tikzpicture}  =c_i \
		\begin{tikzpicture}[inner sep=0pt,minimum size=6mm,baseline={([yshift=-0.5ex]current bounding box.center)}]
			\draw (-0.15,-0.7) -- (-0.15,0.3) .. controls (-0.15,0.7) and (0.15,0.7) .. (0.15,0.3) -- (0.15,-0.7);
		\end{tikzpicture},\quad
		\begin{tikzpicture}[inner sep=0pt,minimum size=6mm,baseline={([yshift=-0.5ex]current bounding box.center)}]
			\node (i) at (0,0) [rectangle, draw] {$ p_i $};
			\draw (-0.15,-0.3) -- (-0.15,-0.7);
			\draw (-0.15,0.3) -- (-0.15,0.7);
			\draw (0.15,0.3) .. controls (0.15,0.7) and (0.5,0.7) .. (0.5,0.3) -- (0.5,-0.3);
			\draw (0.15,-0.3) .. controls (0.15,-0.7) and (0.5,-0.7) .. (0.5,-0.3);
		\end{tikzpicture}  = \frac{d_i}{\delta} \
		\begin{tikzpicture}[inner sep=0pt,minimum size=6mm,baseline={([yshift=-0.5ex]current bounding box.center)}]
			\draw (0,-0.7) --  (0,0.7);
		\end{tikzpicture},
	\end{align}
	\begin{align}\label{exr2}
		\begin{tikzpicture}[inner sep=0pt,minimum size=6mm,baseline={([yshift=-0.5ex]current bounding box.center)}]
			\node (i) at (0,1) [rectangle, draw]{$ p_i $};
			\node (j) at (1,0) [rectangle, draw, rotate=90] {$ p_j $};
			\draw (0.15,0.7) .. controls +(down:5mm) and+(left:5mm) .. (0.7,0.15);
			\draw (0.15,-0.7) .. controls +(up:5mm) and+(left:5mm) .. (0.7,-0.15);
			\draw (1.3,0.15) .. controls +(right:5mm) and +(down:5mm) .. (1.8,0.7) -- (1.8,1.6) ;
			\draw (1.3,-0.15) .. controls +(right:5mm) and +(up:5mm) .. (1.8,-0.7) ;
			\draw (-0.15,0.7) -- (-0.15,-0.7);
			\draw (0.15,1.3) -- (0.15,1.6);
			\draw (-0.15,1.3) -- (-0.15,1.6);
		\end{tikzpicture}
		=\sum\limits_{s,t=0}^{n-1} a_{st}^{ij} \
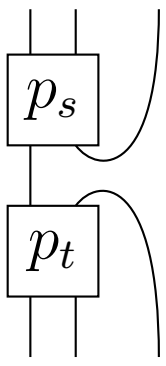
		\begin{tikzpicture}[inner sep=0pt,minimum size=6mm,baseline={([yshift=-0.5ex]current bounding box.center)}]
			\node (s) at (0,1) [rectangle, draw]{$ p_s $};
			\node (t) at (0,0) [rectangle, draw] {$ p_t $};
			\draw (-0.15,0.7) -- (-0.15,0.3);
			\draw (0.15,1.3) -- (0.15,1.6);
			\draw (-0.15,1.3) -- (-0.15,1.6);
			\draw (0.15,-0.3) -- (0.15,-0.7);
			\draw (-0.15,-0.3) -- (-0.15,-0.7);
			\draw (0.15,0.7) .. controls (0.3,0.5) and(0.7,0.5) .. (0.7,1.6);
			\draw (0.15,0.3) .. controls (0.3,0.5) and(0.7,0.5) .. (0.7,-0.7);
		\end{tikzpicture}
		+\sum\limits_{\ell,m=0}^{n-1} b_{\ell m}^{ij} \
		
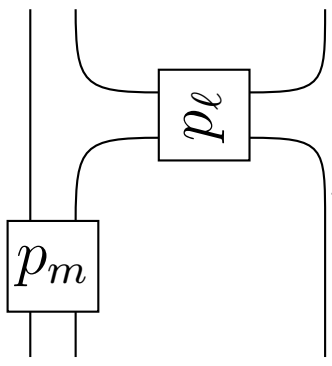
\begin{tikzpicture}[inner sep=0pt,minimum size=6mm,baseline={([yshift=-0.5ex]current bounding box.center)}]
			\node (t) at (0,-1) [rectangle, draw]{$ p_m $};
			\node (s) at (1,0) [rectangle, draw, rotate=90] {$ p_{\ell} $};
			\draw (0.15,0.7) .. controls +(down:5mm) and+(left:5mm) .. (0.7,0.15);
			\draw (0.15,-0.7) .. controls +(up:5mm) and+(left:5mm) .. (0.7,-0.15);
			\draw (1.3,0.15) .. controls +(right:5mm) and +(down:5mm) .. (1.8,0.7)  ;
			\draw (1.3,-0.15) .. controls +(right:5mm) and +(up:5mm) .. (1.8,-0.7) -- (1.8,-1.6) ;
			\draw (-0.15,0.7) -- (-0.15,-0.7);
			\draw (0.15,-1.3) -- (0.15,-1.6);
			\draw (-0.15,-1.3) -- (-0.15,-1.6);
		\end{tikzpicture},
	\end{align}
	where $ \{p_i\}_{0\le i \le n-1} $ is a generator set of $ \mathcal{P}_{2,+} $ and $ c_i, d_i, a_{st}^{ij}, b_{\ell m}^{ij} \in \mathbb{K} $, then $ \mathcal{P} $ is called an exchange relation planar algebra.
\end{definition}

We choose the generators to be pairwise orthogonal minimal idempotents and make the conventions for simplicity.

\begin{align}
	T(i,j,k) := \begin{tikzpicture}[inner sep=0pt,minimum size=6mm,baseline={([yshift=-0.5ex]current bounding box.center)}]
		            \node (i) at (0,1) [rectangle, draw]{$ p_i $};
		            \node (j) at (1,0) [rectangle, draw, rotate=90] {$ p_j $};
		            \node (k) at (0,-1) [rectangle, draw]{$ p_k $};
		            \draw (0.15,0.7) .. controls +(down:5mm) and+(left:5mm) .. (0.7,0.15);
		            \draw (0.15,-0.7) .. controls +(up:5mm) and+(left:5mm) .. (0.7,-0.15);
		            \draw (1.3,0.15) .. controls +(right:5mm) and +(down:5mm) .. (1.8,0.7) -- (1.8,1.6) ;
		            \draw (1.3,-0.15) .. controls +(right:5mm) and +(up:5mm) .. (1.8,-0.7) -- (1.8,-1.6) ;
		            \draw (-0.15,0.7) -- (-0.15,-0.7);
		            \draw (0.15,1.3) -- (0.15,1.6);
		            \draw (-0.15,1.3) -- (-0.15,1.6);
		            \draw (0.15,-1.3) -- (0.15,-1.6);
		            \draw (-0.15,-1.3) -- (-0.15,-1.6);
	            \end{tikzpicture},\  & \
	W(i,j,k) := \begin{tikzpicture}[inner sep=0pt,minimum size=6mm,baseline={([yshift=-0.5ex]current bounding box.center)}]
		            \node (i) at (0,1) [rectangle, draw, rotate=90]{$ p_i $};
		            \node (j) at (-1,0) [rectangle, draw] {$ p_j $};
		            \node (k) at (0,-1) [rectangle, draw, rotate=90]{$ p_k $};
		            \draw (-0.15,0.7) .. controls +(down:5mm) and+(right:5mm) .. (-0.7,0.15);
		            \draw (-0.15,-0.7) .. controls +(up:5mm) and+(right:5mm) .. (-0.7,-0.15);
		            \draw (0.15,0.7) -- (0.15,-0.7);
		            \draw (0.15,1.3) -- (0.15,1.6);
		            \draw (-0.15,1.3) -- (-0.15,1.6);
		            \draw (0.15,-1.3) -- (0.15,-1.6);
		            \draw (-0.15,-1.3) -- (-0.15,-1.6);
		            \draw (-1.15,-1.6) -- (-1.15,-0.3);
		            \draw (-1.15,1.6) -- (-1.15,0.3);
	            \end{tikzpicture},                                                                                       \\
	E_1(i,j) := \begin{tikzpicture}[inner sep=0pt,minimum size=6mm,baseline={([yshift=-0.5ex]current bounding box.center)}]
		            \node (i) at (0,1) [rectangle, draw]{$ p_i $};
		            \node (j) at (1,0) [rectangle, draw, rotate=90] {$ p_j $};
		            \draw (0.15,0.7) .. controls +(down:5mm) and+(left:5mm) .. (0.7,0.15);
		            \draw (0.15,-0.7) .. controls +(up:5mm) and+(left:5mm) .. (0.7,-0.15);
		            \draw (1.3,0.15) .. controls +(right:5mm) and +(down:5mm) .. (1.8,0.7) -- (1.8,1.6) ;
		            \draw (1.3,-0.15) .. controls +(right:5mm) and +(up:5mm) .. (1.8,-0.7) ;
		            \draw (-0.15,0.7) -- (-0.15,-0.7);
		            \draw (0.15,1.3) -- (0.15,1.6);
		            \draw (-0.15,1.3) -- (-0.15,1.6);
	            \end{tikzpicture}, \quad
	E_2(i,j) :=                                                                                     & \begin{tikzpicture}[inner sep=0pt,minimum size=6mm,baseline={([yshift=-0.5ex]current bounding box.center)}]
		                                                                                                  \node (s) at (0,1) [rectangle, draw]{$ p_i $};
		                                                                                                  \node (t) at (0,0) [rectangle, draw] {$ p_j $};
		                                                                                                  \draw (-0.15,0.7) -- (-0.15,0.3);
		                                                                                                  \draw (0.15,1.3) -- (0.15,1.6);
		                                                                                                  \draw (-0.15,1.3) -- (-0.15,1.6);
		                                                                                                  \draw (0.15,-0.3) -- (0.15,-0.7);
		                                                                                                  \draw (-0.15,-0.3) -- (-0.15,-0.7);
		                                                                                                  \draw (0.15,0.7) .. controls (0.3,0.5) and(0.7,0.5) .. (0.7,1.6);
		                                                                                                  \draw (0.15,0.3) .. controls (0.3,0.5) and(0.7,0.5) .. (0.7,-0.7);
	                                                                                                  \end{tikzpicture}, \quad
	E_3(i,j) := \begin{tikzpicture}[inner sep=0pt,minimum size=6mm,baseline={([yshift=-0.5ex]current bounding box.center)}]
		            \node (t) at (0,-1) [rectangle, draw]{$ p_j $};
		            \node (s) at (1,0) [rectangle, draw, rotate=90] {$ p_i $};
		            \draw (0.15,0.7) .. controls +(down:5mm) and+(left:5mm) .. (0.7,0.15);
		            \draw (0.15,-0.7) .. controls +(up:5mm) and+(left:5mm) .. (0.7,-0.15);
		            \draw (1.3,0.15) .. controls +(right:5mm) and +(down:5mm) .. (1.8,0.7)  ;
		            \draw (1.3,-0.15) .. controls +(right:5mm) and +(up:5mm) .. (1.8,-0.7) -- (1.8,-1.6) ;
		            \draw (-0.15,0.7) -- (-0.15,-0.7);
		            \draw (0.15,-1.3) -- (0.15,-1.6);
		            \draw (-0.15,-1.3) -- (-0.15,-1.6);
	            \end{tikzpicture}.
\end{align}

\begin{proposition}
	A biprojection $ Q $ in the subfactor planar algebra satisfies exchange relation. Specifically, $ E_1(Q,Q) = E_3(Q,Q) $.
\end{proposition}
\begin{proof}
	Let $ x = E_1(Q,Q) - E_3(Q,Q) $, then it is easy to check $ \text{tr}_3(x^*x) = 0 $. By positivity of trace, we have $ x = 0 $.
\end{proof}

\begin{proposition}\label{OBP3}
	$ COB = \{T(i,j,k): N_{kj}^{i} \ne 0, 0 \le i, j, k \le n-1 \} $ is an orthogonal basis of the 3-box space $ \mathcal{P}_{3,+} $ if $ \mathcal{P} $ has exchange relations.
\end{proposition}
\begin{proof}
	$ \mathcal{P}_{3,+} $ is linearly spanned by elements with no internal faces according to Theorem 1 in \cite{Landau2002Exchange}, i.e., $ E_1, E_2, E_3 $-vectors. Because of the resolution of identity, $ E_1, E_2, E_3 $-vectors are a sum of $ T $-vectors in $ \mathcal{P}_{3,+} $. Hence, all $ T $-vectors linearly span $ \mathcal{P}_{3,+} $.

	We have
	\begin{equation}
		\begin{aligned}
			\langle T(i,j,k), T(i',j',k') \rangle & = \text{tr}_3(T(i',j',k')^*T(i,j,k))                                                    \\
			                                      & = 
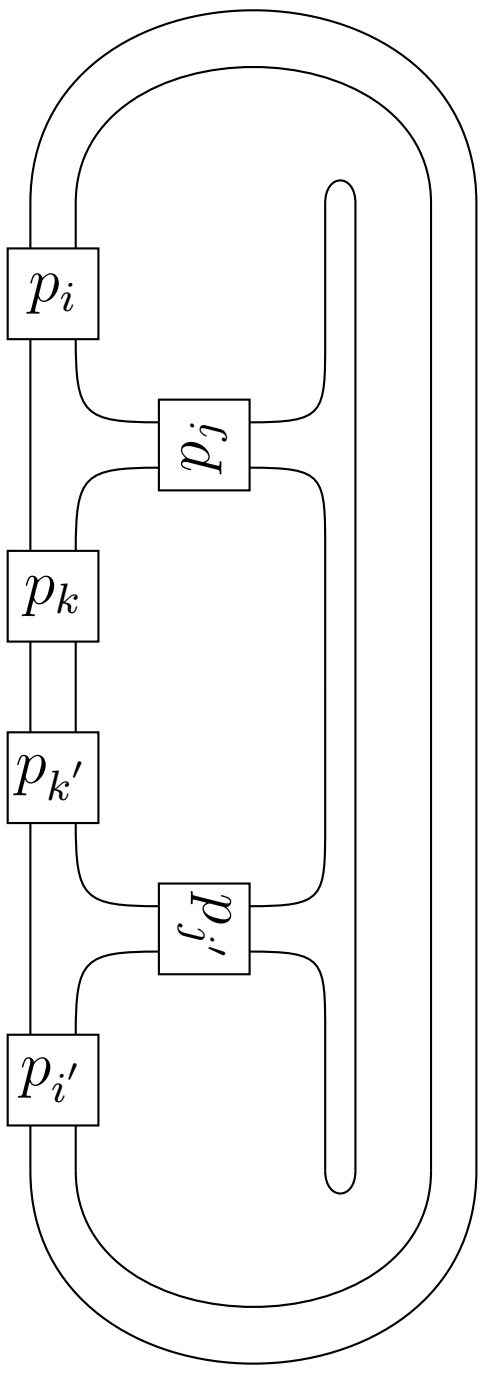
\begin{tikzpicture}[inner sep=0pt,minimum size=6mm,baseline={([yshift=-0.5ex]current bounding box.center)}]
				                                          \node (i) at (0,1) [rectangle, draw]{$ p_{k^{'}} $};
				                                          \node (j) at (1,0) [rectangle, draw, rotate=-90] {$ p_{j^{'}} $};
				                                          \node (k) at (0,-1) [rectangle, draw]{$ p_{i^{'}} $};
				                                          \draw (0.15,0.7) .. controls +(down:5mm) and+(left:5mm) .. (0.7,0.15);
				                                          \draw (0.15,-0.7) .. controls +(up:5mm) and+(left:5mm) .. (0.7,-0.15);
				                                          \draw (1.3,0.15) .. controls +(right:5mm) and +(down:5mm) .. (1.8,0.7) -- (1.8,1.6) ;
				                                          \draw (1.3,-0.15) .. controls +(right:5mm) and +(up:5mm) .. (1.8,-0.7) -- (1.8,-1.6) ;
				                                          \draw (-0.15,0.7) -- (-0.15,-0.7);
				                                          \draw (0.15,1.3) -- (0.15,1.6);
				                                          \draw (-0.15,1.3) -- (-0.15,1.6);
				                                          \draw (0.15,-1.3) -- (0.15,-1.6);
				                                          \draw (-0.15,-1.3) -- (-0.15,-1.6);
				                                          \node (i) at (0,4.2) [rectangle, draw]{$ p_i $};
				                                          \node (j) at (1,3.2) [rectangle, draw, rotate=90] {$ p_j $};
				                                          \node (k) at (0,2.2) [rectangle, draw]{$ p_k $};
				                                          \draw (0.15,3.9) .. controls +(down:5mm) and+(left:5mm) .. (0.7,3.35);
				                                          \draw (0.15,2.5) .. controls +(up:5mm) and+(left:5mm) .. (0.7,3.05);
				                                          \draw (1.3,3.35) .. controls +(right:5mm) and +(down:5mm) .. (1.8,3.9) -- (1.8,4.8) ;
				                                          \draw (1.3,3.05) .. controls +(right:5mm) and +(up:5mm) .. (1.8,2.5) -- (1.8,1.6) ;
				                                          \draw (-0.15,3.9) -- (-0.15,2.5);
				                                          \draw (0.15,4.5) -- (0.15,4.8);
				                                          \draw (-0.15,4.5) -- (-0.15,4.8);
				                                          \draw (0.15,1.9) -- (0.15,1.6);
				                                          \draw (-0.15,1.9) -- (-0.15,1.6);
				                                          \draw (1.8,4.8) .. controls (1.8,5) and (2,5) .. (2,4.8) -- (2,-1.6);
				                                          \draw (1.8,-1.6) .. controls (1.8,-1.8) and (2,-1.8) .. (2,-1.6);
				                                          \draw (0.15,4.8) .. controls (0.15,6) and (2.5,6) .. (2.5,4.8) -- (2.5,-1.6);
				                                          \draw (0.15,-1.6) .. controls (0.15,-2.8) and (2.5,-2.8) .. (2.5,-1.6);
				                                          \draw (-0.15,4.8) .. controls (-0.15,6.5) and (2.8,6.5) .. (2.8,4.8) -- (2.8,-1.6);
				                                          \draw (-0.15,-1.6) .. controls (-0.15,-3.3) and (2.8,-3.3) .. (2.8,-1.6);
			                                          \end{tikzpicture}
			=\delta_{ii^{'}}\delta_{jj^{'}}\delta_{kk^{'}}{N}_{kj}^{i}\frac{d_i}{\delta}.
		\end{aligned}
	\end{equation}
	It follows that different $ T $-vectors are orthogonal.
	Note that $ \delta \ne 0  $ and $ d_i \ne 0 $, so $ N_{kj}^{i} = 0 $ implies $ \text{tr}_3(VT(i,j,k)) = 0 $ for any $ V \in \mathcal{P}_{3,+} $. The non-degeneracy of trace implies $ T(i,j,k) = 0 $. Therefore, $ T(i,j,k) = 0 \Longleftrightarrow N_{kj}^{i} = 0 $, and the conclusion follows.
\end{proof}

\begin{remark}
	More generally, $ COB $ is an orthogonal basis of $ \mathcal{P}_{3,+} $ if $ \mathcal{P} $ has Yang-Baxter relations.
\end{remark}

\begin{proposition}
	Based on our choice of the generator set $ L_2 $, The parameters $ \{a_{st}^{ij}\} $, $ \{b_{\ell m}^{ij}\} $ in Exchange Relation \ref{exr2} satisfy
	\begin{align}
		a_{ik}^{ij} + b_{jk}^{ij} & = 1,                                                     \\
		a_{sk}^{ij} + b_{lk}^{ij} & = 0 \quad (s\ne i\  \text{or}\  \ell\ne j),\label{labeq}
	\end{align}
	for nonzero basis vectors $ T(i,j,k) $ and $ T(s,l,k) $.
\end{proposition}

\begin{proof}
	Write $ E_1, E_2, E_3 $-vectors as a sum of basis vectors in Exchange Relation \ref{exr2} and compare the coefficients of basis vectors in $ \mathcal{P}_{3,+} $.
\end{proof}

\section{Fusion bialgebra}

In this section, we generalize the notion of a fusion bialgebra introduced in \cite{Liu2021Fusion} to provide a purely algebraic formalization of the $2$-box space of planar algebras over arbitrary fields.
We also introduce tensor product and free product constructions for fusion bialgebras, motivated by their planar algebra analogues.

\begin{definition}\label{def:fusion bialgebra}
Let $\mathbb K$ be a field and let $\mathcal B$ be a finite-dimensional
$\mathbb K$-vector space.
A \emph{fusion bialgebra} is a septuple
\[
(\mathcal B,\cdot,*,\overline{\phantom{x}},B,p_0,d)
\]
consisting of
\begin{itemize}
\item two associative bilinear operations on $\mathcal B$, 
called the multiplication $\cdot$ and the convolution $*$;
\item a $\mathbb K$-linear involution $\overline{\phantom{x}}:\mathcal B\to\mathcal B$;
\item a distinguished basis $B=\{p_0,p_1,\dots,p_{n-1}\}$ of $\mathcal B$ with a distinguished element $p_0$;
\item a linear functional $d:\mathcal B\to\mathbb K$;
\end{itemize}
satisfying the following axioms:
\begin{enumerate}[label={\rm(\arabic*)}]
\item The basis $B$ consists of mutually orthogonal idempotents with respect to $\cdot$, namely
\[
p_j\cdot p_k=\delta_{jk}\,p_j .
\]

\item The involution preserves the basis and fixes $p_0$, i.e.
\[
\overline{p_k}=p_{\overline{k}}, \qquad \overline{p_0}=p_0,
\]
where $k\mapsto\overline{k}$ is an involution on $\{0,1,\dots,n-1\}$.

\item The functional $d$ is nonzero on $B$ and satisfies
\begin{itemize}
\item $d(x*y)=d(x)d(y)$ for all $x,y\in\mathcal B$;
\item $d(\overline{x})=d(x)$ for all $x\in\mathcal B$;
\item $d(p_0)=1$ and $\sum_{k=0}^{n-1} d(p_k)\neq 0$.
\end{itemize}

\item Writing
\[
p_j*p_k=\sum_{s=0}^{n-1} N_{jk}^s\,p_s
\]
for the expansion of the convolution product with respect to the basis $B$,
the coefficient of $p_0$ is prescribed by
\[
N_{jk}^0=\delta_{j\overline{k}}\,d(p_j).
\]
\end{enumerate}
\end{definition}

\begin{remark}
The scalar $d(p_i)$ is called the \emph{quantum dimension} of the minimal idempotent $p_i$, and we write $d_i=d(p_i)$.
The structure constants $N_{jk}^s$ are referred to as the \emph{fusion coefficients}.
\end{remark}

\begin{remark}
The above definition generalizes the convolution algebra of a group.
Indeed, if $G$ is a group and $\mathcal B=\mathbb K^G$ is the algebra of functions on $G$ with pointwise multiplication, convolution product, involution given by group inverse, and $d\equiv 1$ on basis elements, then $\mathcal B$ is a fusion bialgebra in the above sense.
\end{remark}

\begin{remark}
For subfactor planar algebras, where $\mathbb K=\mathbb C$, composing the involution with complex conjugation endows $\mathcal B$ with a $*$-structure.
In this setting, both $(\mathcal B,\cdot)$ and $(\mathcal B,*)$ admit $C^*$-algebra completions via the Gelfand--Naimark--Segal construction.
Moreover, positivity of the fusion coefficients $N_{jk}^s$ follows from the Schur product theorem in \cite{Liu2016Exchange}.
\end{remark}

\begin{definition}
Let $\mathcal B_1=(\mathcal B_1,\cdot_1,*_1,\overline{\phantom{x}}_1,B_1,p_0^{(1)},d_1)$
and
$\mathcal B_2=(\mathcal B_2,\cdot_2,*_2,\overline{\phantom{x}}_2,B_2,p_0^{(2)},d_2)$
be fusion bialgebras.
A \emph{fusion bialgebra isomorphism} is a $\mathbb K$-linear bijection
$\Phi:\mathcal B_1\to\mathcal B_2$ such that
\begin{itemize}
\item $\Phi(x\cdot_1 y)=\Phi(x)\cdot_2\Phi(y)$ for all $x,y\in\mathcal B_1$;
\item $\Phi(x*_1 y)=\Phi(x)*_2\Phi(y)$ for all $x,y\in\mathcal B_1$;
\item $\Phi(\overline{x}_1)=\overline{\Phi(x)}_2$ for all $x\in\mathcal B_1$;
\item $\Phi(p_0^{(1)})=p_0^{(2)}$;
\item $d_2\circ\Phi=d_1$.
\end{itemize}
In this case we write $\mathcal B_1\cong\mathcal B_2$.
\end{definition}

\begin{definition}
	An idempotent-generated fusion sub-bialgebra $ \mathcal{A} $ of a fusion bialgebra $ \mathcal{B} $ is the linear span of a subset $ A \subset B $ of the distinguished basis such that
	\begin{enumerate}[label=(\arabic*)]
		\item $ \mathcal{A} $ is closed under convolution and involution;
		\item $ p_0\in A $;
		\item $ \sum\limits_{p\in A}^{} d(p) \ne 0 $.
	\end{enumerate}
\end{definition}

\begin{definition}
Let $\mathcal B_1$ and $\mathcal B_2$ be fusion bialgebras over a field
$\mathbb K$ with bases $B_1=\{x_i\}$ and $B_2=\{y_j\}$ and distinguished
vectors $x_0$ and $y_0$, respectively.
The \emph{tensor product} fusion bialgebra
$\mathcal B_1\otimes_{\mathbb K}\mathcal B_2$ is defined as follows.
As a vector space,
\[
\mathcal B_1\otimes_{\mathbb K}\mathcal B_2
:= \mathrm{span}_{\mathbb K}\{x_i\otimes y_j \mid x_i\in B_1,\ y_j\in B_2\},
\]
with distinguished vector $x_0\otimes y_0$.
The multiplication, convolution, and involution are defined componentwise by
\[
(x_i\otimes y_j)\cdot(x_{i'}\otimes y_{j'})
:= (x_i\cdot x_{i'})\otimes(y_j\cdot y_{j'}),\qquad
\overline{(x_i\otimes y_j)}
:= \overline{x_i}\otimes \overline{y_j},
\]
and
\[
(x_i\otimes y_j)*(x_{i'}\otimes y_{j'})
:= (x_i*x_{i'})\otimes(y_j*y_{j'}).
\]
The linear functional $d$ is defined by
\[
d(x_i\otimes y_j)
:= d_{\mathcal B_1}(x_i)\, d_{\mathcal B_2}(y_j),
\]
and extended linearly.
Then $\mathcal B_1\otimes_{\mathbb K}\mathcal B_2$ is a fusion bialgebra.
\end{definition}

\begin{proposition}[Frobenius reciprocity]
	Let $\mathcal B$ be a fusion bialgebra.  
	The fusion constants $N_{ij}^k$ satisfy the Frobenius reciprocity relations
	\begin{gather}
		N_{ij}^{k}d_k = N_{j\overline{k}}^{\overline{i}}d_{\overline{i}} = N_{\overline{k}i}^{\overline{j}}d_{\overline{j}}, \label{fb_fr1} \\
		N_{ij}^{k} = N_{\overline{j}\overline{i}}^{\overline{k}}. \label{fb_fr2}
	\end{gather}
\end{proposition}
\begin{proof}
By the associativity of the convolution product,
\[
(p_i * p_j) * p_k = p_i * (p_j * p_k).
\]
Expanding both sides in the basis $\{p_\ell\}$ gives
\[
\sum_{\ell=0}^{n-1}\sum_{s=0}^{n-1}
N_{ij}^{s} N_{s k}^{\ell} \, p_\ell
=
\sum_{\ell=0}^{n-1}\sum_{s=0}^{n-1}
N_{j k}^{s} N_{i s}^{\ell} \, p_\ell .
\]
Equating the coefficients of $p_0$ and using
$N_{ab}^0=\delta_{a\overline{b}}\,d(p_a)$,
we obtain
\[
N_{ij}^{\overline{k}}\, d_{\overline{k}}
=
N_{jk}^{\overline{i}}\, d_{\overline{i}},
\]
which yields the first identity in Eq.~\eqref{fb_fr1}.
The remaining equality follows by cyclic permutation of the indices.

Applying the involution to the convolution product $p_i * p_j$, we have
\[
\overline{p_i * p_j}
= \overline{p_j} * \overline{p_i}.
\]
Expanding both sides in the basis gives
\[
\sum_{k=0}^{n-1} N_{ij}^{k} \, p_{\overline{k}}
=
\sum_{k=0}^{n-1} N_{\overline{j}\,\overline{i}}^{\overline{k}} \, p_{\overline{k}},
\]
and equating coefficients of $p_{\overline{k}}$ establishes
Eq.~\eqref{fb_fr2}.
\end{proof}
\begin{corollary}
The distinguished vector $p_0$ is the identity element for the convolution product.
\end{corollary}

\begin{proposition}
Let $\mathcal B$ be a fusion bialgebra with basis $B=\{p_0,\dots,p_{n-1}\}$.
Then for all $j,k$,
\begin{align}
\sum_{s=0}^{n-1} N_{js}^{k} =& \sum_{s=0}^{n-1} N_{sj}^{k} = d_j, \label{eq:dn1}\\
p_j*\sum_{s=0}^{n-1} p_s
=& \sum_{s=0}^{n-1} p_s*p_j
= d_j \sum_{s=0}^{n-1} p_s. \label{eq:dn2}
\end{align}
\end{proposition}
\begin{proof}
By the multiplicativity of the functional $d$ with respect to convolution,
we have
\[
d(p_j*p_k)=d(p_j)d(p_k)=d_j d_k.
\]
On the other hand, expanding $p_j*p_k$ in the basis $B$ gives
\[
d(p_j*p_k)=\sum_{s=0}^{n-1} N_{jk}^s d_s.
\]
Hence,
\begin{equation*}
d_j d_k = \sum_{s=0}^{n-1} N_{jk}^s d_s.
\end{equation*}
Applying Frobenius reciprocity to the right-hand side,
we obtain
\begin{align}
	d_jd_k = \sum_{s=0}^{n-1} N_{\overline{s}j}^{\overline{k}}d_{\overline{k}}.\label{eq:dn-proof1}
\end{align}
Since $d_k=d_{\overline{k}}\neq 0$, dividing both sides of
Eq.~\eqref{eq:dn-proof1} by $d_k$ yields
\[
\sum_{s=0}^{n-1} N_{sj}^{k} = d_j.
\]
The identity $\sum_{s=0}^{n-1} N_{js}^{k}=d_j$ follows similarly by symmetry.
This proves Eq.~\eqref{eq:dn1}.

Finally, using Eq.~\eqref{eq:dn1}, we compute
\[
p_j*\sum_{s=0}^{n-1} p_s
= \sum_{k=0}^{n-1} \sum_{s=0}^{n-1} N_{js}^k p_k
= \sum_{k=0}^{n-1} d_j\, p_k
= d_j \sum_{k=0}^{n-1} p_k.
\]
The right convolution identity is proved in the same way.
Thus Eq.~\eqref{eq:dn2} holds.
\end{proof}

\begin{definition}[Structure equations of a fusion bialgebra]
Suppose $\mathcal{B}$ is a fusion bialgebra with fusion coefficients 
$\{N_{kj}^{i}\}$ and quantum dimensions $\{d_i\}$, 
for $0 \le i,j,k \le n-1$. 
We define the \emph{structure equations} for $\mathcal{B}$ as the following system of polynomial relations:
\begin{align}
d_i &= d_{\overline{i}}, \\
N_{kj}^{0} &= \delta_{k\overline{j}}\, d_k, \\
N_{kj}^{i} &= N_{\overline{j}\,\overline{k}}^{\overline{i}}, \\
d_i d_j &= \sum_{s=0}^{n-1} N_{ij}^{s}\, d_s, \\
\sum_{s=0}^{n-1} N_{ij}^{s} N_{sk}^{\ell} &= \sum_{s=0}^{n-1} N_{is}^{\ell} N_{jk}^{s}.
\end{align}
\end{definition}

The following theorem follows directly from \S~\ref{structure of 2 boxes}.
\begin{theorem}
	Suppose $ \mathcal{P} $ is a subfactor planar algebra. If the 2-box space $ \mathcal{P}_{2,+} $ is abelian, then $ \mathcal{P}_{2,+} $ is a fusion bialgebra.
\end{theorem}

\begin{definition}
	Let $\mathcal{B}$ be a fusion bialgebra. An element $q \in \mathcal{B}$ is called a \emph{bi-idempotent} if it satisfies the following properties:
	\begin{enumerate}[label=(\arabic*)]
		\item $ q\cdot q = q $ and $ \overline{q} = q $;
		\item $ q*q = cq $ where $ c $ is a scalar, and $ d(q)\ne 0 $;
		\item For any $ x,y \in \mathcal{B} $ such that $ qx = x, qy = y $, the equality $ q(x*y) = x*y $ holds.
	\end{enumerate}
\end{definition}

\begin{theorem}\label{thm:fusub_biidem}
	Let $ \mathcal{B} $ be a fusion bialgebra. There is a one-to-one correspondence between idempotent-generated fusion sub-bialgebras of $\mathcal{B}$ and bi-idempotents in $\mathcal{B}$:
	\begin{align*}
		\{\text{Idempotent-generated Fusion sub-bialgebras of } \mathcal{B}\} \longleftrightarrow \{\text{Bi-idempotents in } \mathcal{B} \}
	\end{align*}
\end{theorem}
\begin{proof}
	Suppose $ \mathcal{A} $ is an idempotent-generated fusion sub-bialgebra with basis $ A $. Let
	\begin{align*}
		q := \sum\limits_{p\in A} p,
	\end{align*}
	then $ \overline{q} = q $ by the closure of $\mathcal{A}$ under the involution. By Eq.~\eqref{eq:dn2}, for any $ p \in A $, we have
	\begin{align*}
		p*q = d(p)q.
	\end{align*}
	Summing over $p \in A$, it follows that
	\begin{align*}
		q*q = \left(\sum\limits_{p\in A}^{} d(p)\right) q,
	\end{align*}
	where $ \sum\limits_{p\in A}^{} d(p) \ne 0 $.
	Since $ \mathcal{A} $ is closed under convolution, condition (3) for a bi-idempotent is satisfied. Thus, $ q $ is a bi-idempotent.

	Conversely, let $q$ be a bi-idempotent in $\mathcal{B}$, and let $\mathcal{A}$ be the linear span of the minimal idempotents appearing in the decomposition of $q$.  Since $ \overline{q} = q $ and condition (3) for a bi-idempotent holds, $ \mathcal{A} $ is closed under convolution and involution. Moreover,
	\begin{align*}
		\sum\limits_{p\in A}^{} d(p) = d(q) \ne 0.
	\end{align*}
	Since $ d(q)q = q*\overline{q} $ contains the summand $ d(q)p_0 $, we conclude that $ p_0 \in A $.  Thus, $\mathcal{A}$ is an idempotent-generated fusion sub-bialgebra.
\end{proof}
\begin{remark}
	A bi-idempotent $ q $ is called nontrivial if $ q\ne p_0 $ and $ q\ne \sum\limits_{p\in B}^{} p $.
\end{remark}

\begin{definition}
	We define the free product $ \mathcal{B}_1*_{\mathbb{K}} \mathcal{B}_2 $ of two fusion bialgebras $ \mathcal{B}_1 $ and $ \mathcal{B}_2 $ over a field $ \mathbb{K} $. Let $ B_1 $, $ x_0 $, $ q_1 $ ($ B_2 $, $ y_0 $, $ q_2 $) be the basis, the distinguished vector and the maximal bi-idempotent of $ \mathcal{B}_1 $ ($ \mathcal{B}_2 $). The base vector space of $ \mathcal{B}_1*_{\mathbb{K}} \mathcal{B}_2 $ is a subspace of $ \mathcal{B}_1\otimes_{\mathbb{K}} \mathcal{B}_2 $ linearly spanned by the basis
	\begin{align*}
		F = \{x_i\otimes y_0 | \ x_i\in B_1\} \cup \{q_1\otimes y_j | \ y_j\in B_2 \text{ and } y_j\ne y_0\}.
	\end{align*}
	The multiplication, convolution, involution, and the linear functional $ d $ are inherited from the tensor product space. The distinguished vector is $ x_0\otimes y_0 $. Elements in $ F $ are idempotents and pairwise orthogonal. Moreover, the subspace is closed under convolution and involution. Note that
	\begin{align*}
		d( ( (q_1\otimes y_j)*(q_1\otimes y_k) ) (x_0\otimes y_0) ) = d_{\mathcal{B}_1}(q_1)\delta_{j\overline{k}}d_{\mathcal{B}_2}(y_j) = \delta_{q_1\otimes y_j, \overline{q_1\otimes y_j}} d(q_1\otimes y_j),
	\end{align*}
	and
	\begin{align*}
		\sum_{z\in F}^{} d(z) =  d_{\mathcal{B}_1}(q_1)d_{\mathcal{B}_2}(q_2) \ne 0.
	\end{align*}
	Thus, the free product $ \mathcal{B}_1*_{\mathbb{K}} \mathcal{B}_2 $ is a fusion bialgebra.
\end{definition}

\begin{theorem}\label{thm:free_product_fb}
	Let $ \mathcal{B} $ be a fusion bialgebra with basis $ B $ and distinguished vector $ p_0 $. If there exist a bi-idempotent $ q $ corresponding to an idempotent-generated fusion sub-bialgebra $ \mathcal{A} $ with basis $ A $ such that $ q*x*q = d(q)^{2}x $ for $ x\in B\setminus A $, then $ \mathcal{B} $ is isomorphic to a free product of $ \mathcal{A} $ and another fusion bialgebra.
\end{theorem}
\begin{proof}
	Let us construct a fusion bialgebra $ \mathcal{C} $ linearly spanned by the basis
	\begin{align*}
		C = \{q\} \cup (B\setminus A)
	\end{align*}
	The multiplication, involution are inherited from $ \mathcal{B} $. Obviously, $ C $ is closed under involution. The convolution $ \hat{*} $ is defined by
	\begin{align*}
		x \hat{*} y = \frac{1}{d(q)} x*y
	\end{align*}
	for $ x,y\in C $, and the linear functional $ \hat{d} = \frac{1}{d(q)}d $.
	The distinguished vector is $ q $.
	For any $ p\in A $, since $ p * q = {d}(p) q $, we have
	\begin{align*}
		p * x = \frac{1}{d(q)^{2}} p * q * x * q = {d}(p) x,
	\end{align*}
	for $ x\in B\setminus A $. By Frobenius reciprocity, $ N_{x\overline{x}}^{p} = d(x) $. Then $ N_{x\overline{x}}^{q} = d(x) $. For $ y\in B\setminus A $, if $ y\ne \overline{x} $, then $ q(x*y) = 0 $. Therefore, $ \mathcal{C} $ is closed under the convolution $ \hat{*} $. Moreover,
	\begin{align*}
		\sum_{z\in C}^{} \hat{d}(z) = \frac{1}{d(q)}\left(\sum_{p\in B}^{} d(p)\right) \ne 0.
	\end{align*}
	Thus, $ \mathcal{C} $ is a fusion bialgebra. The linear map $ \Phi $ sending $ p\in A $ to $ p\otimes q $ and $ x\in B\setminus A $ to $ q\otimes x $ is a fusion bialgebra isomorphism between $ \mathcal{B} $ and $ \mathcal{A}*\mathcal{C} $.
\end{proof}

\begin{definition}
	A fusion bialgebra $ \mathcal{B} $ over $ \mathbb{K} $ has exchange relations if it can be realized as the 2-box space $ \mathcal{P}_{2,+} $ of an exchange relation planar algebra $ \mathcal{P} $ over $ \mathbb{K} $. In this case, $ \mathcal{B} $ is called an \textbf{exchange relation fusion bialgebra}.
\end{definition}

\begin{theorem}
	If $ \mathcal{B} $ is an exchange relation fusion bialgebra, then a bi-idempotent $ q $ satisfies the exchange relation $ E_1(q,q) = E_3(q,q) $.
\end{theorem}
\begin{proof}
	It suffices to prove
	\begin{align*}
		\text{tr}_3(T(x,\overline{y},z)E_1(q,q)) = \text{tr}_3(T(x,\overline{y},z)E_3(q,q))
	\end{align*}
	for every $ T $-vectors. Since $ \overline{q} = q $, we have $ q(\overline{qy}) = \overline{qy} $. Thus,
	\begin{align*}
		\text{tr}_3(T(x,\overline{y},z)E_1(q,q)) = \text{tr}_3( qx( (qz)*(\overline{qy}) ) ).
	\end{align*}
	On the other hand,

	\begin{align*}
		\text{tr}_3(T(x,\overline{y},z)E_3(q,q)) = \text{tr}_3( qz( (qx)*(qy) ) ).
	\end{align*}
	The isotopy of the planar algebra implies that
	\begin{align*}
		\text{tr}_3( qx( (qz)*(\overline{qy}) ) ) = \text{tr}_3( qz( (qx)*(qy) ) ).
	\end{align*}
\end{proof}
\begin{remark}
	This result generalizes the exchange relation of a biprojection originally discovered by Bisch in \cite{Bisch1994note}.
\end{remark}

\begin{definition}
	A fusion bialgebra $ \mathcal{B} $ is called subfactorizable if it can be realized as the 2-box space $ \mathcal{P}_{2,+} $ of an irreducible subfactor planar algebra $ \mathcal{P} $.
\end{definition}

\begin{remark}
	If a fusion ring is the Grothendieck ring of a unitary fusion category, it can be realized as the 2-box space of a subfactor planar algebra using the quantum double construction, such that the ring multiplication is implemented by the convolution of 2-boxes. Thus categorification implies subfactorization. It is meaningful to find subfactorizable fusion ring that cannot be categorified. A potential candidate is $ \mathfrak{F}_{210} $ (see p. 55 in \cite{Liu2021Fusion}). Although it is not categorifiable, whether it is subfactorizable remains an open question.
\end{remark}

\section{Evaluation and Consistency}

In this section, we design an evaluation algorithm and investigate the complete consistency conditions for exchange relation planar algebras using skein theory. When $ \mathcal{P}_{2,+} $ is a fusion bialgebra, we obtain algebraic constraints on parameters of exchange relations, the so-called consistency equations.

Let $ L_2 $ be a 2-box generator set and $ \mathcal{P}(L_2) $ be the universal planar algebra. Its vector space $ \mathcal{P}(L_2)_{n,\pm} $ is the linear span of labelled $ 2n $-planar tangles, i.e., planar tangles with $ 2n $ boundary points whose input discs are labelled by elements in $ L_2 $. The main task to construct a planar algebra from a universal planar algebra is to define a partition function $ Z $ for the universal planar algebra. Skein theory is a systematic approach to derive a partition function from suitable skein relations. In this process, three fundamental problems are
\begin{enumerate}[label={$(\arabic*)$}]
	\item Evaluation: Every 0-box can be evaluated to a scalar. Moreover, each $ n $-box space is supposed to be finite dimensional.
	\item Consistency: Different evaluation paths give the same scalar. Then the partition function of the 0-box is defined to be this scalar.
	\item Unitarity: The partition function derived from the evaluation is positive semi-definite with respect to the involution. Then the quotient of the universal planar algebra by the null space of the partition function is a subfactor planar algebra.
\end{enumerate}

We consider the case that $ \mathcal{P}(L_2) $ has exchange relations.
Landau proved that each $ n $-box space is finite dimensional by Theorem 1 in \cite{Landau2002Exchange}. The first author gave an estimate on the upper bound of the dimensions that $ \dim \mathcal{P}_{n+1} \le (\dim \mathcal{P}_n)^{2} + (\dim \mathcal{P}_{2}-1)^{n} $ by Proposition 2.24 in \cite{Liu2016Exchange}.

In the notation of skein diagram, an $ n $-box is a planar graph having $ 2n $ 1-valent vertices as boundary points and some 4-valent vertices as internal crossings labelled by $ L_2 $. A $ k $-face is a face having $ k $-vertices. It should be pointed out that faces could be shaded or unshaded.

\begin{lemma}\label{lem1}
	Suppose $ D $ is a non-empty connected 0-box in $ \mathcal{P}(L_2) $ and $ D $ has no $ 0,1,2 $-faces, then $ D $ has at least eight $ 3 $-faces.
\end{lemma}
\begin{proof}
	$ D $ can be viewed as a connected $ 4 $-regular planar graph. Let $ v $ be the number of vertices, $ e $ the number of edges, $ f $ the number of faces, and $ k $ the number of $ 3 $-faces. Since each vertex has degree 4, we have $ e = 2v $. Euler's formula $ v-e+f=2 $ gives $ f=v+2 $. Since $ D $ has no $ 0,1,2 $-faces, then $ e - \frac{3k}{2}  \ge 2(f - k) $. It follows that $ k \ge 8 $.
\end{proof}

\begin{lemma}\label{lem2}
	If there exists an internal face in a connected $ n $-box $ D $ for $ n = 1, 2, 3 $, then there must be an internal $ k $-face in $ D $ for $ k = 1, 2, 3 $.
\end{lemma}
\begin{proof}
	An $ n $-box has $ 2n $ 1-valent vertices, so counting degrees of vertices twice gives $ 2e = 4(v-2n) + 2n $. Hence, $ e = 2v-3n $. Euler's formula $ v-e+f=2 $ gives $ f = v-3n+2 $. Note that the external face contributes $ 2n $ to the number of edges via 1-valent vertices. Since there exists internal faces, $ f \ge 2 $. Thus the number of 4-valent vertices is at least $ n $, so the external face also contributes $ \frac{n}{2} $ to common edges shared with internal faces due to the connectedness of $ D $. If $ D $ has no internal 1-faces or 2-faces, each internal face contributes at least 2 to the number of edges except 3-faces. Let $ k $ be the number of $ 3 $-faces. Counting the number of edges gives $ e - 2n - \frac{3k}{2}  \ge 2(f - 1 - k) + \frac{n}{2} $, which results in $ k \ge 4 - n \ge 1 $ for $ n = 1, 2, 3 $. Hence, there must be an internal 3-face in $ D $.
\end{proof}

\begin{definition}
	Let $ D $ be a non-empty connected 0-box in $ \mathcal{P}(L_2) $. We define 6 moves to evaluate $ D $.
	\begin{enumerate}[label={\textbf{Move} $\mathbf{\arabic*}$:},leftmargin=12ex]
		\setcounter{enumi}{-1}
		\item Evaluate a $ 0 $-face using Relation \ref{circle}.
		\item Evaluate a $ 1 $-faces using Relation \ref{exr1}.
		\item Evaluate a $ 2 $-faces using Multiplication Relation \refeq{multiplication} or Convolution Relation \refeq{convolution}.
		\item Evaluate a $ 3 $-face by using Exchange Relation \refeq{exr2} to reduce it to a $ 2 $-face and evaluate the remaining $ 2 $-face immediately.
		\item Apply Exchange Relation \ref{exr2} on an $ E_1 $-vector to transform a tangle to another.
		\item Apply the resolution of identity to transform 

\begin{tikzpicture}[inner sep=0pt,minimum size=6mm,baseline={([yshift=-0.5ex]current bounding box.center)}]
			      \draw[] (0,0) -- (0,0.5);
			      \draw[] (0.3,0) -- (0.3,0.5);
		      \end{tikzpicture}
		      to
		      

\begin{tikzpicture}[inner sep=0pt,minimum size=6mm,baseline={([yshift=-0.5ex]current bounding box.center)}]
			      \draw[] (0,0) -- (0.3,0.5);
			      \draw[] (0.3,0) -- (0,0.5);
		      \end{tikzpicture}.
	\end{enumerate}
	An evaluation path is a concatenation of finitely many moves. A canonical evaluation path is an evaluation path that does not contain Move--4 or Move--5.
\end{definition}

There are 3 ways to reduce a 3-face using Move-3. We denote them by Move-$3.a$, Move-$3.b$, and Move-$3.c$ respectively.

\begin{theorem}\label{thm:caeva}
	A connected 0-box $ D $ can be evaluated to a scalar $ Z(D) $ by a canonical evaluation path.
\end{theorem}
\begin{proof}
	If $ D $ is the empty tangle, then $ Z(D) $ is 1.
	If $ D $ has a $ k $-face for $ k\le 2 $, then we can reduce the $ k $-face using Move--$ k $. If this is not the case, then $ D $ has a $ 3 $-face by Lemma \ref{lem1} which can be reduced by certain Move--3. This process reduces a face of $ D $ in each move. Thus $ D $ will be evaluated to a scalar multiple of the empty tangle after finite number of moves. Take $ Z(D) $ to be this scalar and the concatenation of these moves forms a canonical evaluation path.
\end{proof}

We list the sets $ S_n $ of $ n $-boxes ($ 1 \le n \le 3 $) that do not have internal faces.

\[S_1 =  \left\{\vcenter
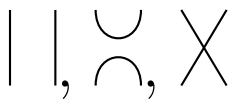
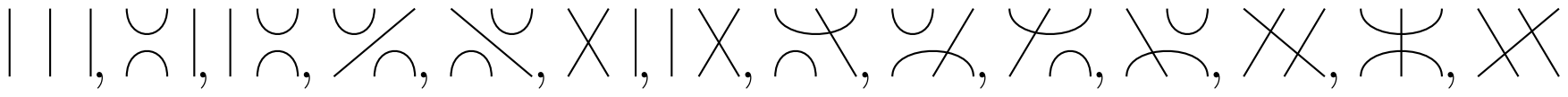
{\hbox{
			\begin{tikzpicture}
				\draw[] (0,0) -- (0,0.5);
			\end{tikzpicture}
		}}
	\right\}.\]
\[S_2 = \left\{\vcenter{\hbox{
			\begin{tikzpicture}
				\draw[] (0,0) -- (0,0.5);
				\draw[] (0.3,0) -- (0.3,0.5);
			\end{tikzpicture},
			\begin{tikzpicture}
				\draw (0,0.5) .. controls (0,0.25) and (0.3,0.25) .. (0.3,0.5);
				\draw (0,0) .. controls (0,0.25) and (0.3,0.25) .. (0.3,0);
			\end{tikzpicture}, \begin{tikzpicture}
				\draw[] (0,0) -- (0.3,0.5);
				\draw[] (0.3,0) -- (0,0.5);
			\end{tikzpicture}
		}}
	\right\}.\]
\[S_3 = \left\{\vcenter{\hbox{
			\begin{tikzpicture}
				\draw[] (0,0) -- (0,0.5);
				\draw[] (0.3,0) -- (0.3,0.5);
				\draw[] (0.6,0) -- (0.6,0.5);
			\end{tikzpicture},
			\begin{tikzpicture}
				\draw (0,0.5) .. controls (0,0.25) and (0.3,0.25) .. (0.3,0.5);
				\draw (0,0) .. controls (0,0.25) and (0.3,0.25) .. (0.3,0);
				\draw[] (0.5,0) -- (0.5,0.5);
			\end{tikzpicture},
			\begin{tikzpicture}
				\draw (0,0.5) .. controls (0,0.25) and (0.3,0.25) .. (0.3,0.5);
				\draw (0,0) .. controls (0,0.25) and (0.3,0.25) .. (0.3,0);
				\draw[] (-0.2,0) -- (-0.2,0.5);
			\end{tikzpicture},
			\begin{tikzpicture}
				\draw (0,0.5) .. controls (0,0.25) and (0.3,0.25) .. (0.3,0.5);
				\draw (0.3,0) .. controls (0.3,0.25) and (0.6,0.25) .. (0.6,0);
				\draw[] (0,0) -- (0.6,0.5);
			\end{tikzpicture},
			\begin{tikzpicture}
				\draw (0.3,0.5) .. controls (0.3,0.25) and (0.6,0.25) .. (0.6,0.5);
				\draw (0,0) .. controls (0,0.25) and (0.3,0.25) .. (0.3,0);
				\draw[] (0,0.5) -- (0.6,0);
			\end{tikzpicture},
			\begin{tikzpicture}
				\draw[] (0,0) -- (0.3,0.5);
				\draw[] (0.3,0) -- (0,0.5);
				\draw[] (0.5,0) -- (0.5,0.5);
			\end{tikzpicture},
			\begin{tikzpicture}
				\draw[] (0,0) -- (0.3,0.5);
				\draw[] (0.3,0) -- (0,0.5);
				\draw[] (-0.2,0) -- (-0.2,0.5);
			\end{tikzpicture},
			\begin{tikzpicture}
				\draw (0,0.5) .. controls (0,0.25) and (0.6,0.25) .. (0.6,0.5);
				\draw (0,0) .. controls (0,0.25) and (0.3,0.25) .. (0.3,0);
				\draw[] (0.3,0.5) -- (0.6,0);
			\end{tikzpicture},
			\begin{tikzpicture}
				\draw (0,0.5) .. controls (0,0.25) and (0.3,0.25) .. (0.3,0.5);
				\draw (0,0) .. controls (0,0.25) and (0.6,0.25) .. (0.6,0);
				\draw[] (0.3,0) -- (0.6,0.5);
			\end{tikzpicture},
			\begin{tikzpicture}
				\draw (0,0.5) .. controls (0,0.25) and (0.6,0.25) .. (0.6,0.5);
				\draw (0.3,0) .. controls (0.3,0.25) and (0.6,0.25) .. (0.6,0);
				\draw[] (0.3,0.5) -- (0,0);
			\end{tikzpicture},
			\begin{tikzpicture}
				\draw (0.3,0.5) .. controls (0.3,0.25) and (0.6,0.25) .. (0.6,0.5);
				\draw (0,0) .. controls (0,0.25) and (0.6,0.25) .. (0.6,0);
				\draw[] (0.3,0) -- (0,0.5);
			\end{tikzpicture},
			\begin{tikzpicture}
				\draw[] (0,0) -- (0.3,0.5);
				\draw[] (0.3,0) -- (0.6,0.5);
				\draw[] (0,0.5) -- (0.6,0);
			\end{tikzpicture},
			\begin{tikzpicture}
				\draw (0,0.5) .. controls (0,0.25) and (0.6,0.25) .. (0.6,0.5);
				\draw (0,0) .. controls (0,0.25) and (0.6,0.25) .. (0.6,0);
				\draw[] (0.3,0) -- (0.3,0.5);
			\end{tikzpicture},
			\begin{tikzpicture}
				\draw[] (0,0.5) -- (0.3,0);
				\draw[] (0.3,0.5) -- (0.6,0);
				\draw[] (0,0) -- (0.6,0.5);
			\end{tikzpicture}
		}}
	\right\}.\]

\begin{theorem}\label{thm:evathm}
	Different canonical evaluation paths on any connected 0-box give the same scalar if different canonical evaluation paths on the tangles which are the inner product of the following $ n $-boxes and elements of $ S_n $ for $ n = 1, 2, 3 $ give the same scalar.
	\begin{figure}[ht]
		\centering
		\subfloat[][]{
			\begin{tikzpicture}
				\draw (0,0)  .. controls (1,1) and (1,-1) ..  (0,0);
				\draw (0,0)  .. controls (-1,-1) and (-1,1) ..  (0,0);
			\end{tikzpicture}
			\label{eva_a}
		}
		\quad
		\subfloat[][]{
			\begin{tikzpicture}
				\draw (0,0)  .. controls (1,1) and (1,-1) ..  (0,0);
				\draw (0,0) to[bend left=45] (-1,0)--(-1.2,0.2) ;
				\draw (0,0) to[bend right=45] (-1,0)--(-1.2,-0.2);
				\draw (0,0) to[out=45, in=-45, looseness=4] (0,0);
			\end{tikzpicture}
			\label{eva_b}
		}
		\quad
		\subfloat[][]{
			\begin{tikzpicture}
				\draw (-1,0) -- (1,0);
				\draw (0,0) circle (0.5);
			\end{tikzpicture}
			\label{eva_c}
		}
		\quad
		\subfloat[][]{
			\begin{tikzpicture}
				\draw (0,0) to[bend left=45] (-1,0)--(-1.2,0.2) ;
				\draw (0,0) to[bend right=45] (-1,0)--(-1.2,-0.2);
				\draw (0,0) to[bend left=45] (1,0)--(1.2,0.2) ;
				\draw (0,0) to[bend right=45] (1,0)--(1.2,-0.2);
			\end{tikzpicture}
			\label{eva_d}
		}
		\quad
		\subfloat[][]{
			\begin{tikzpicture}
				\draw (0,1) -- (1.2,0);
				\draw (0.3,1) -- (0.3,0);
				\draw (1.2,1) -- (0,0);
			\end{tikzpicture}
			\label{eva_e}
		}
		\quad
		\subfloat[][]{
			\begin{tikzpicture}
				\draw (0,1) -- (1.5,0);
				\draw (0.5,0) -- (0.5,0.9) ..controls (0.5,1.1) and (1.2,0.8)..(1,0.666) -- (0,0);
			\end{tikzpicture}
			\label{eva_f}
		}

		\caption{Evaluation tangles.}
		\label{fig:cont}
	\end{figure}
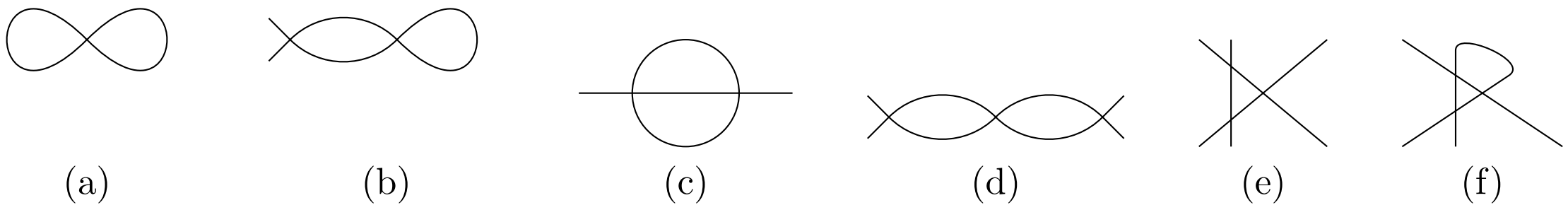
\end{theorem}
\begin{proof}
	Let $ D $ be a connected 0-box.
	We aim to prove that the scalar $ Z(D) $ is independent of the canonical evaluation path, specifically, the starting move on starting face, by induction on the number of faces of $ D $.

	For the base case, both the empty tangle and the 0-face tangle have a unique canonical evaluation path. We now consider tangles with at least 2 faces. It is important to note that any two moves on non-adjacent parts of a tangle are commutative. Thus the order in which these moves are applied does not affect the resulting tangle.

	Suppose $ D_n $ and $ D_k $ ($ 0\le n, k\le 3 $) are obtained by reducing an $ n $-face $ F_n $ and a $ k $-face $ F_k $ in $ D $ respectively, and that $ F_n $ and $ F_k $ are not adjacent. By the induction hypothesis, $ Z(D_n) $ is independent of the starting face, so we can evaluate $ F_k $ in $ D_n $ as the starting move to obtain a tangle $ D_{n,k} $. Similarly, we can evaluate $ F_n $ in $ D_k $ as the first move and obtain $ D_{n,k} $ as well. By concatenating a canonical evaluation path of $ D_{n,k} $ with above two evaluation paths respectively, we conclude that choosing either Move--$ n $ or Move--$ k $ as the starting move will give the same scalar for $ D $.

	Next, we prove that 3 distinct Move--3 are the same transform under our assumption.
	The complement of $ F_3 $ in $ D $ is also a 3-box $ B_3 $. If $ B_3 $ has no internal faces, then this case reduces to our assumption. If $ B_3 $ has internal faces, then there must be an internal $ k $-face $ F_k $ for $ k \le 3 $ by Lemma \ref{lem2}.  Note that Move-$3.a$ or Move-$ 3.b $ ($ a,b = 1, 2, 3 $) on $ F_3 $ and Move-$ k $ on $ F_k $ are commutative since they are not adjacent, so Move-$3.a$ or Move-$ 3.b $ on $ F_3 $ are commutative as starting move of $ D $, which means choosing whichever one as the starting move to evaluate $ F_3 $ will give the same scalar for $ D $.

	Now we consider the case that $ F_n $ and $ F_k $ are adjacent and $ n \ge k $. Then $ k $ cannot be 0 since a $ 0 $-face is closed. If $ n\le 2 $, then possible pairs $ (n,k) $ can only be $ (1,1), (2,1)$, and $ (2,2) $. The adjacency of $ F_n $ and $ F_k $ is illustrated in Figure \ref{eva_a}, \ref{eva_b},\ref{eva_c}, \ref{eva_d}. Figure \ref{eva_a} reduces to our assumption. For Figure \ref{eva_b}, \ref{eva_c}, \ref{eva_d}, $ D $ can be viewed as the inner product of the adjacency part $ A $ and the complement part $ B $. If $ B $ has no internal faces, then this case also reduces to our assumption, too. If $ B $ has internal faces, then by Lemma \ref{lem2}, there must be a 1-face, or 2-face, or 3-face, which we denote as $ F_c $. According to above argument, Choosing $ F_n $ or $ F_c $ as the starting face gives the same scalar. A similar result holds for $ F_k $ and $ F_c $. Therefore, choosing either $ F_n $ or $ F_k $ as the starting face will give the same scalar.

	For $ n = 3 $, the possible pairs $ (n,k) $ can be $ (3,1), (3,2), (3,3) $. Different adjacency configurations are shown in Figure \ref{eva_f} and Figure \ref{eva_g}, \ref{eva2_a}, \ref{eva2_b}, \ref{eva2_c}. The same argument applies to Figure \ref{eva_f}.

	\begin{figure}[ht]
		\centering

		\subfloat[][]{
			\begin{tikzpicture}
				\draw (0,1) -- (1.2,0);
				\draw (0.3,1) -- (0.3,0);
				\draw (1.2,1) -- (0,0);
				\draw[] (0,1) to[out=140, in=90, looseness = 4] (0.3,1);
			\end{tikzpicture}
			\label{eva_g}
		}
		\quad
		\subfloat[][]{
			\begin{tikzpicture}
				\draw (1.5,1) -- (0,0);
				\draw (0.5,0) -- (0.5,0.8) .. controls (0.5,1.2).. (0,1.3);
				\draw (1.5,0) -- (0.3,0.8) .. controls (0.2,0.866) .. (0.15,1.4);
			\end{tikzpicture}
			\label{eva2_a}
		}
		\quad
		\subfloat[][]{
			\begin{tikzpicture}
				\draw (0,1) -- (1.5,0);
				\draw (0.5,1) -- (0.5,0);
				\draw (1,1) -- (1,0);
				\draw (1.5,1) -- (0,0);
			\end{tikzpicture}
			\label{eva2_b}
		}
		\quad
		\subfloat[][]{
			\begin{tikzpicture}
				\draw (0,0) .. controls (0,1) and (2,1) .. (2,0);
				\draw (0,1) .. controls (0,0) and (2,0) .. (2,1);
				\draw (1,0) -- (1,1);
			\end{tikzpicture}
			\label{eva2_c}
		}
		\caption{}
		\label{<label>}
	\end{figure}

	We proceed to prove that the commutativity of moves on Figure \ref{eva_g}, \ref{eva2_a}, \ref{eva2_b}, \ref{eva2_c} can be deduced. Now we may use Move--3 arbitrarily. Note that Move--3 is the concatenation of Move--4 and Move--2. In Figure \ref{eva2_a}, we choose two crossings in $ F_3 $ that are not in $ F_2 $ to apply Move--4, resulting in the configuration 
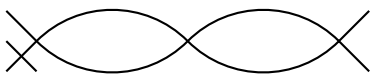
\begin{tikzpicture}[inner sep=0pt,minimum size=6mm,baseline={([yshift=-0.5ex]current bounding box.center)}]
		\draw (0,0) to[bend left=45] (-1,0)--(-1.2,0.2) ;
		\draw (0,0) to[bend right=45] (-1,0)--(-1.2,-0.2);
		\draw (0,0) to[bend left=45] (1,0)--(1.2,0.2) ;
		\draw (0,0) to[bend right=45] (1,0)--(1.2,-0.2);
		\draw (-1,-0.2) -- (-1.2,0);
	\end{tikzpicture} and 
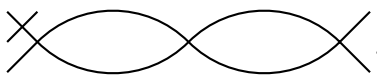
\begin{tikzpicture}[inner sep=0pt,minimum size=6mm,baseline={([yshift=-0.5ex]current bounding box.center)}]
		\draw (0,0) to[bend left=45] (-1,0)--(-1.2,0.2) ;
		\draw (0,0) to[bend right=45] (-1,0)--(-1.2,-0.2);
		\draw (0,0) to[bend left=45] (1,0)--(1.2,0.2) ;
		\draw (0,0) to[bend right=45] (1,0)--(1.2,-0.2);
		\draw (-1,0.2) -- (-1.2,0);
	\end{tikzpicture}. We then apply Move--2 immediately to reduce $ F_2^{'} $ to complete Move--3, and we apply Move--2 to reduce $ F_2 $ by induction. By what we have proved on Figure \ref{eva_d}, we can reduce $ F_2 $ first and then $ F_2^{'} $. Furthermore, since Move--2 on $ F_2 $ and Move--4 on $ F_3 $ act on non-adjacent parts, they are commutative. Thus evaluating either $ F_3 $ or $ F_2 $ as the starting move gives the same scalar.  In Figure \ref{eva2_b}, we choose two pairs of non-adjacent crossings to apply exchange relations and obtain 
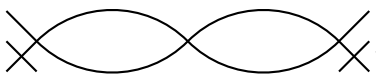
\begin{tikzpicture}[inner sep=0pt,minimum size=6mm,baseline={([yshift=-0.5ex]current bounding box.center)}]
		\draw (0,0) to[bend left=45] (-1,0)--(-1.2,0.2) ;
		\draw (0,0) to[bend right=45] (-1,0)--(-1.2,-0.2);
		\draw (0,0) to[bend left=45] (1,0)--(1.2,0.2) ;
		\draw (0,0) to[bend right=45] (1,0)--(1.2,-0.2);
		\draw (1,-0.2) -- (1.2,0);
		\draw (-1,-0.2) -- (-1.2,0);
	\end{tikzpicture}, 
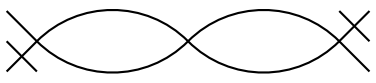
\begin{tikzpicture}[inner sep=0pt,minimum size=6mm,baseline={([yshift=-0.5ex]current bounding box.center)}]
		\draw (0,0) to[bend left=45] (-1,0)--(-1.2,0.2) ;
		\draw (0,0) to[bend right=45] (-1,0)--(-1.2,-0.2);
		\draw (0,0) to[bend left=45] (1,0)--(1.2,0.2) ;
		\draw (0,0) to[bend right=45] (1,0)--(1.2,-0.2);
		\draw (1,0.2) -- (1.2,0);
		\draw (-1,-0.2) -- (-1.2,0);
	\end{tikzpicture}, 
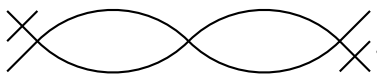
\begin{tikzpicture}[inner sep=0pt,minimum size=6mm,baseline={([yshift=-0.5ex]current bounding box.center)}]
		\draw (0,0) to[bend left=45] (-1,0)--(-1.2,0.2) ;
		\draw (0,0) to[bend right=45] (-1,0)--(-1.2,-0.2);
		\draw (0,0) to[bend left=45] (1,0)--(1.2,0.2) ;
		\draw (0,0) to[bend right=45] (1,0)--(1.2,-0.2);
		\draw (1,-0.2) -- (1.2,0);
		\draw (-1,0.2) -- (-1.2,0);
	\end{tikzpicture}, and 
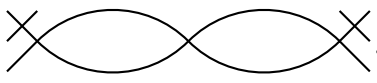
\begin{tikzpicture}[inner sep=0pt,minimum size=6mm,baseline={([yshift=-0.5ex]current bounding box.center)}]
		\draw (0,0) to[bend left=45] (-1,0)--(-1.2,0.2) ;
		\draw (0,0) to[bend right=45] (-1,0)--(-1.2,-0.2);
		\draw (0,0) to[bend left=45] (1,0)--(1.2,0.2) ;
		\draw (0,0) to[bend right=45] (1,0)--(1.2,-0.2);
		\draw (1,0.2) -- (1.2,0);
		\draw (-1,0.2) -- (-1.2,0);
	\end{tikzpicture}. Thus the consistency of evaluating $ F_3 $ or $ F_3^{'} $ first follows from the conclusion on Figure \ref{eva_d}. In Figure \ref{eva2_c}, we choose two common crossings of two $ 3 $-faces $ F_3 $ and $ F_3^{'} $ to apply exchange relation and obtain 
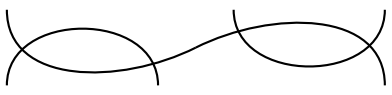
\begin{tikzpicture}[scale=0.5]
		\draw (0,0) .. controls (0,1) and (2,1) .. (2,0);
		\draw (3,1) .. controls (3,0) and (5,0) .. (5,1);
		\draw (0,1) .. controls (0,0) and (1.5,0) .. (2.5,0.5) ;
		\draw (5,0) .. controls (5,1) and (3.5,1) .. (2.5,0.5);
	\end{tikzpicture} and 
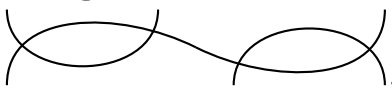
\begin{tikzpicture}[scale=0.5]
		\draw (0,1) .. controls (0,0) and (2,0) .. (2,1);
		\draw (3,0) .. controls (3,1) and (5,1) .. (5,0);
		\draw (0,0) .. controls (0,1) and (1.5,1) .. (2.5,0.5) ;
		\draw (5,1) .. controls (5,0) and (3.5,0) .. (2.5,0.5);
	\end{tikzpicture}. Evaluating $ F_3 $ first or $ F_3^{'} $ first ultimately depends on which $ 2 $-face to evaluate first. Since the two $ 2 $-faces are not adjacent, evaluating them in different orders gives the same scalar.
\end{proof}

\begin{definition}
	The partition function $ Z $ on a 0-box $ D $ is defined as the product of the values obtained from canonical evaluation paths for connected components of $ D $.
\end{definition}

$ Z $ is invariant under Move--$ k $ for $ k = 0,1,2,3 $ since each move can be regarded as a starting move of a canonical evaluation path. This is a direct extension from a connected 0-box to a 0-box having multiple connected components. However, the resolution of identity may join two connected components.

\begin{theorem}\label{thm:conthm}
	$ Z $ is invariant on any 0-box under Move--4 and Move--5 if $ Z $ is invariant on the inner product of
	\begin{enumerate}[label=(\arabic*)]
		\item 

\begin{tikzpicture}[baseline=0.65ex]
			      \draw[] (0,0) -- (0.3,0.5);
			      \draw[] (0.3,0) -- (0.6,0.5);
			      \draw[] (0,0.5) -- (0.6,0);
		      \end{tikzpicture} and elements of $ S_3 $,
		\item \begin{tikzpicture}[baseline=0.65ex]
			      \draw[] (0,0) -- (0,0.5);
			      \draw[] (0.3,0) -- (0.3,0.5);
		      \end{tikzpicture} and elements of $ S_2 $,
	\end{enumerate}
	under Move--4 and Move--5.
\end{theorem}
\begin{proof}
	Let $ D $ be a 0-box. Let $ \widetilde{D} $ be obtained by applying Move--4 or Move--5 in $ D $. It suffices to show $ Z(D) = Z(\widetilde{D}) $. We prove by induction on the number of faces of $ D $.

	Move--4 transforms an $ E_1 $-vector to a linear sum of $ E_2,E_3 $-vectors. The complement of the $ E_1 $-vector is a 3-box $ B_3 $. If $ B_3 $ has no internal faces, then this case reduces to assumption (1).
	If there exists an internal $ k $-face $ F_k $ ($ k = 1, 2, 3 $) in $ B_3 $, then we can evaluate $ D $ starting from $ F_k $ to obtain a tangle $ D_k $. Hence, $ Z(D) = Z(D_k) $ according to Theorem \ref{thm:evathm}. Similarly, we can select $ F_k $ as the starting face to evaluate  $ \widetilde{D} $, obtaining a tangle $ \widetilde{D}_k $, and $ Z(\widetilde{D}) = Z(\widetilde{D}_k) $. By induction, we can apply Move--4 on the $ E_1 $-vector in $ D_k $ to obtain another tangle without changing the value of the partition function. Note that this tangle is exactly $ \widetilde{D}_k $. Therefore, $ Z(D) = Z(D_k) = Z(\widetilde{D}_k) = Z(\widetilde{D}) $.

	The complement of \begin{tikzpicture}[baseline=0.65ex]
		\draw[] (0,0) -- (0,0.5);
		\draw[] (0.3,0) -- (0.3,0.5);
	\end{tikzpicture} is a 2-box $ B_2 $. If they form a connected tangle, then the argument is similar to above by induction hypothesis. If they form two connected tangles, then $ B_2 $ must be disconnected. We prove by induction on the pair of the number of faces of two connected components of $ B_2 $. If $ B_2 = \vcenter{\hbox{\begin{tikzpicture}
					\draw[] (0,0) -- (0,0.5);
					\draw[] (0.3,0) -- (0.3,0.5);
				\end{tikzpicture}}} $, then this case reduces to assumption (2). Otherwise, there exists an internal $ k $-face $ F_k $ $ (k = 1, 2, 3) $ in one connected component of $ B_2 $. The similar argument applies.
\end{proof}

\begin{remark}
	Theorem \ref{thm:caeva}, \ref{thm:evathm}, \ref{thm:conthm} establishes that the consistency conditions of exchange relations can be reduced to the consistency of finitely many evaluation paths on finitely many 0-boxes. Hence, the consistency conditions are equivalent to finitely many algebraic equations on the parameters. However, it is not practical to solve these equations directly in the generic case.
\end{remark}

When $ \mathcal{P}_{2,+} $ is a fusion bialgebra, we have a canonical basis of $ \mathcal{P}_{2,+} $ and $ \mathcal{P}_{3,+} $, which simplifies the equations. We can compare coefficients on the basis instead of computing inner products.

\begin{theorem}\label{thm:polyeq}
	Suppose $ \mathcal{B} $ is exchange relation fusion bialgebra.
	Let $ \{N_{ij}^{k}\} $, $ \{d_i\} $, $ \{a_{st}^{ij}\}$ , $ \{b_{st}^{ij}\} $ $ (0 \le i, j, k, s, t \le n-1) $ be the fusion coefficients, quantum dimensions, and exchange relation parameters. Then consistency conditions of exchange relations are equivalent to the following system of polynomial equations.
	\begin{gather}
		d_i = d_{\overline{i}}, \label{trace} \\
		N_{kj}^0 = \delta_{k\overline{j}}d_k, \label{eq:unital} \\
		N_{kj}^{i} = N_{\overline{j}\overline{k}}^{\overline{i}}, \label{eq:reciprocity} \\
		d_id_j = \sum_{s=0}^{n-1} N_{ij}^{s} d_s, \label{coptrace} \\
		\sum_{s=0}^{n-1} N_{ij}^{s}N_{sk}^{\ell} = \sum_{s=0}^{n-1} N_{is}^{\ell}N_{jk}^{s},\label{associativity} \\
		N_{kl}^{s}  (a_{sk}^{ij} + b_{lk}^{ij} - \delta_{si}\delta_{\ell j}) = 0, \label{3face_1} \\
		N_{zy}^{x}\sum_{s=0}^{n-1} (a_{sz}^{jk}N_{si}^{x} + b_{sz}^{jk}N_{si}^{y} - a_{s\overline{x}}^{\overline{i}j}N_{s\overline{k}}^{\overline{y}} - b_{s\overline{x}}^{\overline{i}j}N_{s\overline{k}}^{z}) = 0, \label{3face_2} \\
		N_{zy}^{x}\sum_{s=0}^{n-1} (a_{sz}^{jk}N_{si}^{x} + b_{sz}^{jk}N_{si}^{y} - a_{sy}^{k\overline{i}}N_{s\overline{j}}^{\overline{z}} - b_{sy}^{k\overline{i}}N_{s\overline{j}}^{\overline{x}}) = 0, \label{3face_3} \\
		N_{i\overline{j}}^{k} = \sum_{s=0}^{n-1} (a_{sk}^{ij}+b_{sk}^{ij})d_s. \label{E_2face_1} \\
		\delta^{2} = \sum_{s=0}^{n-1} d_s. \label{eq:delta_circle}
	\end{gather}
\end{theorem}
\begin{proof}
	We consider all tangles in the consistency conditions from Theorem \ref{thm:evathm}, \ref{thm:conthm}. They have two kinds of shadings.

	Figure \ref{eva_a} shows two different ways to compute trace, and this has been proven in Proposition \ref{basic_cons} to be equivalent to Eq.~\eqref{trace}.

	There is only one nontrivial shading on Figure \ref{eva_b}. On one hand, we can evaluate convolution and then evaluate 1-face. On the other hand, we can evaluate 1-faces twice. Hence, we obtain Eq.~\eqref{coptrace}.

	Figure \ref{eva_c} shows evaluation of two 2-faces using the same crossings. This gives $ N_{kj}^0 = \delta_{k\overline{j}}d_k $, as presented in Eq.~\eqref{eq:unital}.

	Figure \ref{eva_d} shows the associativity of multiplication and convolution. Hence, we obtain Eq.~\eqref{associativity}. Take $ \ell = 0 $ in Eq.~\eqref{associativity}, we obtain Frobenius reciprocity.

	Figure \ref{eva_e} is a $ 3 $-face $ T(i,j,k) $ or $ W(i,j,k) $ depending on the shading. We first evaluate $ T(i,j,k) $ in 3 ways.
	Using exchange relation \ref{exr2} on $ p_i $ and $ p_j $ gives
	\begin{equation}
		\begin{aligned}
			T(i,j,k) & = \sum_{s=0}^{n-1} a_{sk}^{ij}E_2(s,k) + \sum_{\ell = 0}^{n-1} b_{\ell k}^{ij} E_3(\ell,k) \\
			         & = \sum_{s,\ell = 0}^{n-1} (a_{sk}^{ij}+b_{\ell k}^{ij})T(s,l,k).
		\end{aligned}
	\end{equation}

	Note that $ T(s,\ell,k) = 0 \Longleftrightarrow N_{k\ell}^{s} = 0 $. If $ N_{kj}^{i} \ne 0 $, we have $ a_{ik}^{ij}+b_{jk}^{ij} = 1 $. If $ N_{k\ell}^{s} \ne 0 $ and $ s \ne i $ or $ \ell \ne j $, we have $ a_{sk}^{ij}+b_{\ell k}^{ij} = 0 $. We combine the two situations into Eq.~\eqref{3face_1}. Similarly, using Exchange Relation \ref{exr2} on $ p_j $ and $ p_k $, $ p_k $ and $ p_i $ gives
	\begin{align}
		N_{\ell \overline{s}}^{i}(a_{s\overline{i}}^{\overline{j}k}+b_{\ell \overline{i}}^{\overline{j}k} - \delta_{s\overline{j}}\delta_{\ell k}) = 0, \\
		N_{\overline{s}j}^{\overline{\ell}}(a_{sj}^{\overline{k}\overline{i}}+b_{\ell j}^{\overline{k}\overline{i}} - \delta_{s\overline{k}}\delta_{\ell \overline{i}}) = 0.
	\end{align}
	Frobenius reciprocity requires $ N_{\ell \overline{s}}^{i} \ne 0 \Leftrightarrow N_{\overline{i} \ell}^{s} \ne 0 $, so the above two equations are equivalent to Eq.~\eqref{3face_1}.

	We now evaluate $ W(i,j,k) $ in 3 different ways. Choosing any two of $ p_i, p_j $ and $ p_k $ to use exchange relation \ref{exr2} gives
	\begin{align*}
		\delta W(i,j,k) & = \sum_{s,z = 0}^{n-1} a_{sz}^{jk}\sum_{x=0}^{n-1} N_{si}^{x}E_2(x,z) + \sum_{s,z = 0}^{n-1} b_{sz}^{jk}\sum_{y=0}^{n-1} N_{si}^{y}E_3(y,z)                                                                              \\
		                & = \sum_{z,x,y=0}^{n-1} \left[\sum_{s=0}^{n-1} (a_{sz}^{jk}N_{si}^{x} + b_{sz}^{jk}N_{si}^{y})\right]T(x,y,z),                                                                                                            \\
		\delta W(i,j,k) & = \sum_{s,x = 0}^{n-1} a_{s\overline{x}}^{\overline{i}j}\sum_{y=0}^{n-1} N_{s\overline{k}}^{\overline{y}}E_1(x,y) + \sum_{s,x = 0}^{n-1} b_{s\overline{x}}^{\overline{i}j}\sum_{z=0}^{n-1} N_{s\overline{k}}^{z}E_2(x,z) \\
		                & = \sum_{z,x,y=0}^{n-1} \left[\sum_{s=0}^{n-1} (a_{s\overline{x}}^{\overline{i}j}N_{s\overline{k}}^{\overline{y}} + b_{s\overline{x}}^{\overline{i}j}N_{s\overline{k}}^{z})\right]T(x,y,z),                               \\
		\delta W(i,j,k) & = \sum_{s,y = 0}^{n-1} a_{sy}^{k\overline{i}}\sum_{z=0}^{n-1} N_{s\overline{j}}^{\overline{z}}E_3(y,z) + \sum_{s,y = 0}^{n-1} b_{sy}^{k\overline{i}}\sum_{x=0}^{n-1} N_{s\overline{j}}^{\overline{x}}E_1(x,y)            \\
		                & = \sum_{z,x,y=0}^{n-1} \left[\sum_{s=0}^{n-1} (a_{sy}^{k\overline{i}}N_{s\overline{j}}^{\overline{z}} + b_{sy}^{k\overline{i}}N_{s\overline{j}}^{\overline{x}})\right]T(x,y,z).
	\end{align*}
	Compare coefficients of $ T(x,y,z) $, and we obtain Eq.~\eqref{3face_2} and \eqref{3face_3}.

	One shading on Figure~\ref{eva_f} gives
	\begin{align*}
		\delta\  \begin{tikzpicture}[baseline={([yshift=-0.5ex]current bounding box.center)}]
			         \node (i) at (0,1) [rectangle, draw]{$ p_i $};
			         \node (j) at (1,0) [rectangle, draw, rotate=90] {$ p_j $};
			         \node (k) at (0,-1) [rectangle, draw]{$ p_k $};
			         \draw (0.15,0.7) .. controls +(down:5mm) and+(left:5mm) .. (0.7,0.15);
			         \draw (0.15,-0.7) .. controls +(up:5mm) and+(left:5mm) .. (0.7,-0.15);
			         \draw (1.3,0.15) .. controls +(right:5mm) and +(down:5mm) .. (1.8,0.7) -- (1.8,1.3) ;
			         \draw (1.3,-0.15) .. controls +(right:5mm) and +(up:5mm) .. (1.8,-0.7) -- (1.8,-1.6) ;
			         \draw (-0.15,0.7) -- (-0.15,-0.7);
			         \draw (-0.15,1.3) -- (-0.15,1.6);
			         \draw (0.15,-1.3) -- (0.15,-1.6);
			         \draw (-0.15,-1.3) -- (-0.15,-1.6);
			         \draw (0.15,1.3) .. controls +(up:3mm) and +(left:3mm) .. (0.45,1.6) -- (1.5,1.6);
			         \draw (1.5,1.6) .. controls +(right:3mm) and +(up:3mm) .. (1.8,1.3);
		         \end{tikzpicture}
		                                                                                       & = N_{i\overline{j}}^{k} p_k,                                 \\
		\delta \ \begin{tikzpicture}[baseline={([yshift=-0.5ex]current bounding box.center)}]
			         \node (i) at (0,1) [rectangle, draw]{$ p_i $};
			         \node (j) at (1,0) [rectangle, draw, rotate=90] {$ p_j $};
			         \node (k) at (0,-1) [rectangle, draw]{$ p_k $};
			         \draw (0.15,0.7) .. controls +(down:5mm) and+(left:5mm) .. (0.7,0.15);
			         \draw (0.15,-0.7) .. controls +(up:5mm) and+(left:5mm) .. (0.7,-0.15);
			         \draw (1.3,0.15) .. controls +(right:5mm) and +(down:5mm) .. (1.8,0.7) -- (1.8,1.3) ;
			         \draw (1.3,-0.15) .. controls +(right:5mm) and +(up:5mm) .. (1.8,-0.7) -- (1.8,-1.6) ;
			         \draw (-0.15,0.7) -- (-0.15,-0.7);
			         \draw (-0.15,1.3) -- (-0.15,1.6);
			         \draw (0.15,-1.3) -- (0.15,-1.6);
			         \draw (-0.15,-1.3) -- (-0.15,-1.6);
			         \draw (0.15,1.3) .. controls +(up:3mm) and +(left:3mm) .. (0.45,1.6) -- (1.5,1.6);
			         \draw (1.5,1.6) .. controls +(right:3mm) and +(up:3mm) .. (1.8,1.3);
		         \end{tikzpicture} & = \delta\sum_{s=0}^{n-1} a_{sk}^{ij}\ \begin{tikzpicture}[inner sep=0pt,minimum size=6mm,baseline={([yshift=-0.5ex]current bounding box.center)}]
			                                                                   \node (s) at (0,1) [rectangle, draw]{$ p_s $};
			                                                                   \node (t) at (0,0) [rectangle, draw] {$ p_k $};
			                                                                   \draw (-0.15,0.7) -- (-0.15,0.3);
			                                                                   \draw (0.15,1.3) ..controls (0.15,1.6) and (0.45,1.6) .. (0.45,1.3);
			                                                                   \draw (-0.15,1.3) -- (-0.15,1.6);
			                                                                   \draw (0.15,-0.3) -- (0.15,-0.7);
			                                                                   \draw (-0.15,-0.3) -- (-0.15,-0.7);
			                                                                   \draw (0.15,0.7) .. controls (0.15,0.4) and(0.45,0.4) .. (0.45,0.7) -- (0.45,1.3);
			                                                                   \draw (0.15,0.3) .. controls (0.3,0.5) and(0.7,0.5) .. (0.7,-0.7);
		                                                                   \end{tikzpicture} + \delta\sum_{s=0}^{n-1} b_{sk}^{ij} \
		\begin{tikzpicture}[inner sep=0pt,minimum size=6mm,baseline={([yshift=-0.5ex]current bounding box.center)}]
			\node (t) at (0,-1) [rectangle, draw]{$ p_k $};
			\node (s) at (1,0) [rectangle, draw, rotate=90] {$ p_s $};
			\draw (0.2,0.35) .. controls +(down:2mm) and+(left:5mm) .. (0.7,0.15);
			\draw (0.2,0.35) .. controls +(up:2mm) and+(left:5mm) .. (0.7,0.7) -- (1.3,0.7);
			\draw (1.3,0.7) .. controls +(right:5mm) and +(up:2mm) .. (1.8,0.35);
			\draw (0.15,-0.7) .. controls +(up:5mm) and+(left:5mm) .. (0.7,-0.15);
			\draw (1.3,0.15) .. controls +(right:5mm) and +(down:2mm) .. (1.8,0.35);
			\draw (1.3,-0.15) .. controls +(right:5mm) and +(up:5mm) .. (1.8,-0.7) -- (1.8,-1.6) ;
			\draw (-0.15,0.7) -- (-0.15,-0.7);
			\draw (0.15,-1.3) -- (0.15,-1.6);
			\draw (-0.15,-1.3) -- (-0.15,-1.6);
		\end{tikzpicture}                                                                 \\
		                                                                                       & = \sum_{s=0}^{n-1} (a_{sk}^{ij} + b_{sk}^{ij})d_s p_k.
	\end{align*}
	Compare coefficients of $ p_k $, and we get Eq.~\eqref{E_2face_1}.

	Another shading on Figure \ref{eva_f} gives
	\begin{align*}
		\delta \ \begin{tikzpicture}[inner sep=0pt,minimum size=6mm,baseline={([yshift=-0.5ex]current bounding box.center)}]
			         \node (i) at (0,1) [rectangle, draw]{$ p_i $};
			         \node (j) at (1,0) [rectangle, draw, rotate=90] {$ p_j $};
			         \node (k) at (1,2) [rectangle, draw, rotate=90] {$ p_k $};
			         \draw (0.15,1.3) .. controls +(up:5mm) and+(left:5mm) .. (0.7,1.85);
			         \draw (0.15,0.7) .. controls +(down:5mm) and+(left:5mm) .. (0.7,0.15);
			         \draw (0.15,-0.4) .. controls +(up:2mm) and+(left:5mm) .. (0.7,-0.15);
			         \draw (1.3,0.15) .. controls +(right:5mm) and +(down:5mm) .. (1.8,0.7) -- (1.8,1.3);
			         \draw (1.3,2.15) .. controls +(right:5mm) and +(down:2.5mm) .. (1.8,2.4);
			         \draw (0.7,2.15) .. controls +(left:5mm) and +(down:2.5mm) .. (0.15,2.4);
			         \draw (1.3,-0.15) .. controls +(right:5mm) and +(up:5mm) .. (1.8,-0.7) ;
			         \draw (1.3,1.85) .. controls +(right:5mm) and +(up:5mm) .. (1.8,1.3) ;
			         \draw (-0.15,0.7) -- (-0.15,-0.4);
			         \draw (-0.15,-0.4) .. controls (-0.15,-0.7) and (0.15,-0.7) .. (0.15,-0.4);
			         \draw (-0.15,1.3) -- (-0.15,2.4);
		         \end{tikzpicture} & = \sum_{\ell = 0}^{n-1} \delta_{ij} N_{ik}^{\ell}p_{\ell},            \\
		\delta \ 
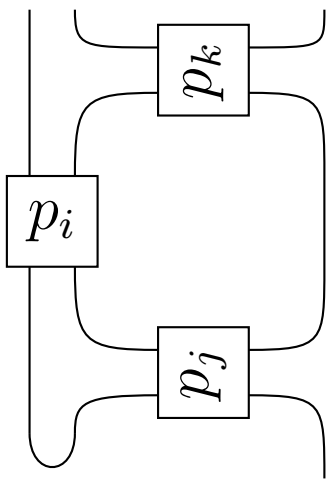
\begin{tikzpicture}[inner sep=0pt,minimum size=6mm,baseline={([yshift=-0.5ex]current bounding box.center)}]
			         \node (i) at (0,1) [rectangle, draw]{$ p_i $};
			         \node (j) at (1,0) [rectangle, draw, rotate=90] {$ p_j $};
			         \node (k) at (1,2) [rectangle, draw, rotate=90] {$ p_k $};
			         \draw (0.15,1.3) .. controls +(up:5mm) and+(left:5mm) .. (0.7,1.85);
			         \draw (0.15,0.7) .. controls +(down:5mm) and+(left:5mm) .. (0.7,0.15);
			         \draw (0.15,-0.4) .. controls +(up:2mm) and+(left:5mm) .. (0.7,-0.15);
			         \draw (1.3,0.15) .. controls +(right:5mm) and +(down:5mm) .. (1.8,0.7) -- (1.8,1.3);
			         \draw (1.3,2.15) .. controls +(right:5mm) and +(down:2.5mm) .. (1.8,2.4);
			         \draw (0.7,2.15) .. controls +(left:5mm) and +(down:2.5mm) .. (0.15,2.4);
			         \draw (1.3,-0.15) .. controls +(right:5mm) and +(up:5mm) .. (1.8,-0.7) ;
			         \draw (1.3,1.85) .. controls +(right:5mm) and +(up:5mm) .. (1.8,1.3) ;
			         \draw (-0.15,0.7) -- (-0.15,-0.4);
			         \draw (-0.15,-0.4) .. controls (-0.15,-0.7) and (0.15,-0.7) .. (0.15,-0.4);
			         \draw (-0.15,1.3) -- (-0.15,2.4);
		         \end{tikzpicture} & = \sum_{s,\ell=0}^{n-1} (a_{s0}^{ij} + b_{s0}^{ij}) N_{sk}^{\ell}p_{\ell}.
	\end{align*}
	Compare coefficients of $ p_{\ell} $, we get $ \sum\limits_{s=0}^{n-1} (a_{s0}^{ij}+b_{s0}^{ij})N_{sk}^{\ell} = \delta_{ij}N_{ik}^{\ell} $, which can be deduced from Eq.~\eqref{3face_1}.

	Condition (1) in Theorem \ref{thm:conthm} involves 14 tangles, only 3 of them may give nontrivial equations, i.e. $ \text{tr}_3(E_1(i,j)E_1(x,y)) $, $ {tr}_3(E_1(i,j)E_2(x,y)) $, and $ \text{tr}_3(E_1(i,j)E_3(x,y)) $.

	First, we apply exchange relations to evaluate $ \text{tr}_3(E_1(i,j)E_1(x,y)) $.
	\begin{align*}
		\delta\text{tr}_3(E_1(i,j)E_1(x,y)) & = \delta_{j\overline{y}}N_{\overline{x}i}^{\overline{y}}\text{tr}_2(\overline{y}),                                                                \\
		\delta\text{tr}_3(E_1(i,j)E_1(x,y)) & = \delta\sum_{s,t=0}^{n-1} a_{st}^{ij}\text{tr}_3(E_2(s,t)E_1(x,y)) + \delta\sum_{\ell,m=0}^{n-1} b_{\ell m}^{ij}\text{tr}_3(E_3(\ell,m)E_1(x,y)) \\
		                                    & = \sum_{s=0}^{n-1} a_{sx}^{ij}N_{\overline{x}s}^{\overline{y}}\text{tr}_2(\overline{y}) + b_{\overline{y} x}^{ij}d_x\text{tr}_2(\overline{y})     \\
		(\text{by Eq.~\eqref{coptrace}} )   & = \sum_{s=0}^{n-1} a_{sx}^{ij}N_{x\overline{y}}^{s}\text{tr}_2(s) + \sum_{s=0}^{n-1}b_{\overline{y} x}^{ij}N_{x\overline{y}}^{s}\text{tr}_2(s)    \\
		(\text{by Eq.~\eqref{3face_1}} )    & = \delta_{j\overline{y}}N_{x\overline{y}}^{i}\text{tr}_2(i)
	\end{align*}
	Hence, two different ways give the same scalar by Frobenius reciprocity. Similarly, applying exchange relations to evaluate $ {tr}_3(E_1(i,j)E_2(x,y)) $ and $ \text{tr}_3(E_1(i,j)E_3(x,y)) $ also gives the same scalar by equations that we have obtained.

	Condition (2) in Theorem \ref{thm:conthm} reduces to basic consistency equation $ \delta^{2} = \sum\limits_{s=0}^{n-1} d_s $, as presented in Eq.~\ref{eq:delta_circle}.

\end{proof}

\begin{remark}
	We call these equations the system of consistency equations for fusion bialgebra with exchange relations. The highest degree of the system is $ 3 $. The number of variables is $ O(n^4) $, while the number of equations is $ O(n^6) $. A solution of the system produces a planar algebra. For comparison, the pentagon equation is also a system of polynomial equations of degree 3, involving several variables and integer coefficients, given a base fusion ring. A solution of the pentagon equation is the main condition for a fusion ring to be the Grothendieck ring of a unitary fusion category. The consistency equations are more complicated than pentagon equations in that the fusion coefficients are unknown. This complexity makes solving the consistency equations a challenging task in the study of exchange relation planar algebras.
\end{remark}

\begin{theorem}\label{thm:exfb_to_pa}
	Let $ \Phi: \mathcal{B}_1 \to \mathcal{B}_2 $ be a fusion bialgebra isomorphism. If both $ \mathcal{B}_1 $ and $ \mathcal{B}_2 $ have exchange relations, then $ \Phi $ extends to an isomorphism between underlying planar algebras $ \mathcal{P}^{1} $ and $ \mathcal{P}^{2} $.
\end{theorem}
\begin{proof}
	By substituting basis element $ p $ with $ \Phi(p) $, we obtain the same consistency equations for exchange relation planar algebras $ \mathcal{P}^{1} $ and $ \mathcal{P}^{2} $. Thus, they are isomorphic.
\end{proof}
\begin{remark}
	The classification of exchange relation planar algebras are reduced to the classification of exchange relation fusion bialgebras.
\end{remark}

\section{Forest fusion graph}\label{sec:cg}
In this section, we introduce the fusion graph of a fusion bialgebra, which encodes the fusion rule of a fusion bialgebra. This concept originates from an observation that $ T(i,j,k) $ is a zero vector if and only if $ {N}_{kj}^{i} = 0 $. The zero entries of $ \{{N}_{kj}^{i}\} $ play a key role in the classification of fusion bialgebras with exchange relations.

\subsection{Fusion graph of a fusion bialgebra}

\begin{definition}\label{def:cg}
	Let $ \mathcal{B} $ be a fusion bialgebra with a basis $ B = \{p_{0}, p_{1}, \cdots, p_{n-1}\} $. The fusion graph $ \Gamma_j $ of $p_j$ is defined as a bipartite graph with $n$ black vertices and $ n $ white vertices labelled by elements in $B$. There is an edge between black $p_k$ and white $p_s$ if $N_{j,k}^{s}\neq 0$. The fusion graph $ \Gamma $ of $ \mathcal{B} $ is defined as the set $ \{\Gamma_j: 0\le j \le n-1\} $.
\end{definition}

\begin{remark}
	The fusion rule of a fusion bialgebra is represented by its fusion graph, which describes the decomposition of convolutions of minimal projections. In contrast, the principal graph of a subfactor describes the decomposition of an irreducible bimodule tensoring with the generating bimodule. Just as the principal graph serves as a fundamental combinatorial invariant for subfactors, the fusion graph plays a similarly crucial role in the study of fusion bialgebras.
\end{remark}

\begin{example}
	The principal graphs of subfactor planar algebras of index less than 4 are classified by Dynkin diagrams of type $ A_n, D_{2n}, E_6 $, and $ E_8 $. The dimensions of 2-box spaces of these subfactor planar algebras are all 2. The fusion graph of $ \mathcal{P}_{2,+} $ contains two bipartite graphs $ \Gamma_0 $ and $ \Gamma_1 $. $ \Gamma_0 $ is trivial for all fusion bialgebras. The fusion graph $ \Gamma_1 $ of $ p_1 $ is shown below. $ \Gamma_1 $ can also be the fusion graph of $ p_1 $ in Temperley-Lieb-Jones planar algebras $ TL(\delta) $ for $ \delta \ge \sqrt{2} $. When $ \delta = \sqrt{2} $, the edge connecting the white vertex $ p_1 $ and the black vertex $ p_1 $ is missing.
	\begin{align}
		\Gamma_1:
		\begin{tikzpicture}[scale=0.8,baseline={([yshift=-0.5ex]current bounding box.center)}]
			\foreach \x in {0,1}{
					\node[circle, fill=black, inner sep=2pt, outer sep=1pt, label=left: $p_{\x}$] (A\x) at (0,-\x) {};
				}
			\foreach \y in {0,1}{
					\node[circle,draw, inner sep=2pt, outer sep=1pt, label=right: $p_{\y}$] (B\y) at (2,-\y) {};
				}
			\draw (A0) -- (B1);
			\draw (A1) -- (B0);
			\draw (A1) -- (B1);
		\end{tikzpicture}.
	\end{align}
\end{example}

\begin{example}
	In the one-parameter BMW planar algebras, $ \dim\mathcal{P}_{2,\pm} = 3 $ and $ \dim \mathcal{P}_{3,\pm} = 14 $. $ p_1 $ and $ p_2 $ are both self-dual.  The fusion graph $ \Gamma $ is shown as follows.
	\begin{align}
		\Gamma_1:
		\begin{tikzpicture}[scale=0.8,baseline={([yshift=-0.5ex]current bounding box.center)}]
			\foreach \x in {0,1,2}{
					\node[circle, fill=black, inner sep=2pt, outer sep=1pt, label=left: $p_{\x}$] (A\x) at (0,-\x) {};
				}
			\foreach \y in {0,1,2}{
					\node[circle,draw, inner sep=2pt, outer sep=1pt, label=right: $p_{\y}$] (B\y) at (2,-\y) {};
				}
			\draw (A0) -- (B1);
			\draw (A1) -- (B0);
			\draw (A1) -- (B2);
			\draw (A2) -- (B1);
			\draw (A2) -- (B2);
		\end{tikzpicture},
		\quad
		\Gamma_2:
		\begin{tikzpicture}[scale=0.8,baseline={([yshift=-0.5ex]current bounding box.center)}]
			\foreach \x in {0,1,2}{
					\node[circle, fill=black, inner sep=2pt, outer sep=1pt, label=left: $p_{\x}$] (A\x) at (0,-\x) {};
				}
			\foreach \y in {0,1,2}{
					\node[circle,draw, inner sep=2pt, outer sep=1pt, label=right: $p_{\y}$] (B\y) at (2,-\y) {};
				}
			\draw (A0) -- (B2);
			\draw (A1) -- (B1);
			\draw (A1) -- (B2);
			\draw (A2) -- (B0);
			\draw (A2) -- (B1);
			\draw (A2) -- (B2);
		\end{tikzpicture}.
	\end{align}
\end{example}

\begin{example}
	The fusion graphs of $ p_1 $ and $ p_2 $ in Yang-Baxter relation planar algebras with $ \dim \mathcal{P}_{2,\pm} = 3 $ and $ \dim \mathcal{P}_{3,\pm} = 15 $.

	Case 1: $ p_1 $ and $ p_2 $ are both self-dual. This case corresponds to 2-parameter BMW planar algebras.
	\begin{align}
		\Gamma_1:
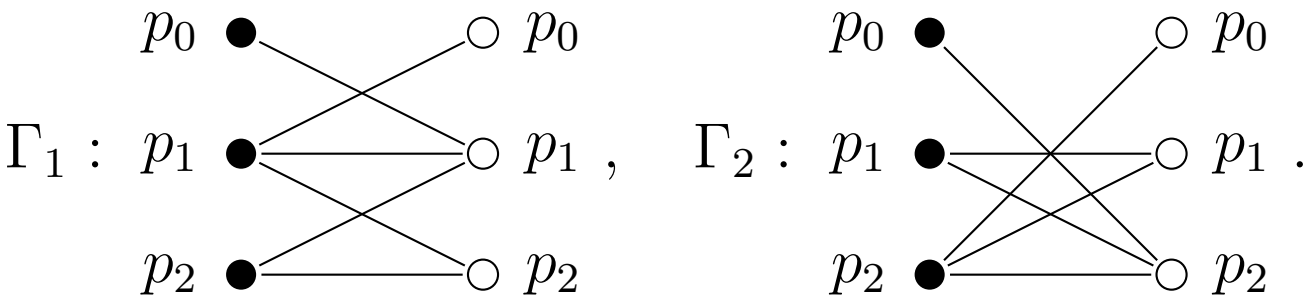
		\begin{tikzpicture}[scale=0.8,baseline={([yshift=-0.5ex]current bounding box.center)}]
			\foreach \x in {0,1,2}{
					\node[circle, fill=black, inner sep=2pt, outer sep=1pt, label=left: $p_{\x}$] (A\x) at (0,-\x) {};
				}
			\foreach \y in {0,1,2}{
					\node[circle,draw, inner sep=2pt, outer sep=1pt, label=right: $p_{\y}$] (B\y) at (2,-\y) {};
				}
			\draw (A0) -- (B1);
			\draw (A1) -- (B0);
			\draw (A1) -- (B1);
			\draw (A1) -- (B2);
			\draw (A2) -- (B1);
			\draw (A2) -- (B2);
		\end{tikzpicture},
		\quad
		\Gamma_2:
		\begin{tikzpicture}[scale=0.8,baseline={([yshift=-0.5ex]current bounding box.center)}]
			\foreach \x in {0,1,2}{
					\node[circle, fill=black, inner sep=2pt, outer sep=1pt, label=left: $p_{\x}$] (A\x) at (0,-\x) {};
				}
			\foreach \y in {0,1,2}{
					\node[circle,draw, inner sep=2pt, outer sep=1pt, label=right: $p_{\y}$] (B\y) at (2,-\y) {};
				}
			\draw (A0) -- (B2);
			\draw (A1) -- (B1);
			\draw (A1) -- (B2);
			\draw (A2) -- (B0);
			\draw (A2) -- (B1);
			\draw (A2) -- (B2);
		\end{tikzpicture}.
	\end{align}

	Case 2: $ p_1 $ and $ p_2 $ are dual to each other. This case corresponds to a new family of planar algebras constructed by the first author.
	\begin{align}
		\Gamma_1:
		\begin{tikzpicture}[scale=0.8,baseline={([yshift=-0.5ex]current bounding box.center)}]
			\foreach \x in {0,1,2}{
					\node[circle, fill=black, inner sep=2pt, outer sep=1pt, label=left: $p_{\x}$] (A\x) at (0,-\x) {};
				}
			\foreach \y in {0,1,2}{
					\node[circle,draw, inner sep=2pt, outer sep=1pt, label=right: $p_{\y}$] (B\y) at (2,-\y) {};
				}
			\draw (A0) -- (B1);
			\draw (A1) -- (B1);
			\draw (A1) -- (B2);
			\draw (A2) -- (B0);
			\draw (A2) -- (B1);
			\draw (A2) -- (B2);
		\end{tikzpicture},
		\quad
		\Gamma_2:
		\begin{tikzpicture}[scale=0.8,baseline={([yshift=-0.5ex]current bounding box.center)}]
			\foreach \x in {0,1,2}{
					\node[circle, fill=black, inner sep=2pt, outer sep=1pt, label=left: $p_{\x}$] (A\x) at (0,-\x) {};
				}
			\foreach \y in {0,1,2}{
					\node[circle,draw, inner sep=2pt, outer sep=1pt, label=right: $p_{\y}$] (B\y) at (2,-\y) {};
				}
			\draw (A0) -- (B2);
			\draw (A1) -- (B1);
			\draw (A1) -- (B2);
			\draw (A1) -- (B0);
			\draw (A2) -- (B1);
			\draw (A2) -- (B2);
		\end{tikzpicture}
	\end{align}
\end{example}

\begin{theorem}
	Let $ \Gamma $ be the fusion graph of a fusion bialgebra $ \mathcal{B} $ with basis $ B $ with distinguished vector $ p_0 $, and Let $ \widetilde{\Gamma} $ be the fusion graph of the nontrivial tensor product of two fusion bialgebras. If $ \Gamma $ and $ \widetilde{\Gamma} $ are identical, then $ \mathcal{B} $ is a nontrivial tensor product of two fusion bialgebras.
\end{theorem}
\begin{proof}
	By the definition of tensor product, there exists two nontrivial subsets $ A $ and $ C $ of $ B $ such that they are closed under convolution and involution and $ A\cap C = \{p_0\} $.
	Moreover, for any $ p_k \in B $, $ p_k  $ can be represented as a scalar multiple of $ p_i*p_j $ or $ p_j*p_i $ for $ p_i\in A $ and $ p_j\in C $ in a unique way. Write
	\begin{align*}
		p_i*p_j = N_{ij}^{k} p_k,
	\end{align*}
	then
	\begin{align}
		d_id_j = N_{ij}^{k}d_k. \label{eq:tensor1}
	\end{align}
	Note that
	\begin{align*}
		(p_i*p_j)^{2} = (N_{ij}^{k})^{2}p_k,
	\end{align*}
	taking linear functional on both sides gives
	\begin{align}
		d((p_i*p_j)^{2}) = (N_{ij}^{k})^{2}d_k. \label{eq:tensor2}
	\end{align}
	On the other hand, by Frobenius reciprocity,
	\begin{align*}
		d((p_i*p_j)^{2}) = d((p_i*p_j*p_{\overline{j}})p_i) = d((p_{\overline{i}}*p_i*p_j*p_{\overline{j}})p_0) = d_id_j.
	\end{align*}
	Combined with Eqs.~\eqref{eq:tensor1} and \eqref{eq:tensor2}, we obtain $ N_{ij}^{k} = 1 $ and $ p_i*p_j = p_k $. Similarly, $ p_j*p_i = p_k $. Let $ q_1 = \sum\limits_{p\in A}^{} p $ and $ q_2 = \sum\limits_{p\in C}^{} p $. Since
	\begin{align*}
		\sum_{p\in B}^{} d(p) = d(q_1)d(q_2) \ne 0,
	\end{align*}
	It follows that $ d(q_1) \ne 0 $ and $ d(q_2) \ne 0 $, which implies that both $ q_1 $ and $ q_2 $ are nontrivial bi-idempotents.

	Let $ \mathcal{A} $ and $ \mathcal{C} $ be the idempotent complete fusion sub-bialgebras corresponding to $ q_1 $ and $ q_2 $, respectively. For $ p_k = p_i*p_j $, sending $ p_k $ to $ p_i\otimes p_j $ induces a fusion bialgebra isomorphism between $ \mathcal{B} $ and $ \mathcal{A}\otimes \mathcal{C} $.
\end{proof}

\begin{theorem}
	Let $ \Gamma $ be the fusion graph of a fusion bialgebra $ \mathcal{B} $ with basis $ B $, and Let $ \widetilde{\Gamma} $ be the fusion graph of the nontrivial free product $ \mathcal{A}*\mathcal{C} $ of two fusion bialgebras. If $ \Gamma $ and $ \widetilde{\Gamma} $ are identical, then $ \mathcal{B}\cong \mathcal{A}*\mathcal{C} $.
\end{theorem}
\begin{proof}
	By the definition of free product, there exists a nontrivial subset $ A \subseteq B $ closed under convolution and involution such that
	\begin{align*}
		p_i*p_j = N_{ij}^{j} p_j, \\
		p_j*p_i = N_{ji}^{j} p_j,
	\end{align*}
	for $ p_i\in A $ and $ p_j\in B\setminus A $. By taking linear functional on both sides, we obtain that
	\begin{align*}
		d_id_j = N_{ij}^{j}d_j = N_{ji}^{j}d_j.
	\end{align*}
	Thus, $ N_{ij}^{j} = N_{ji}^{j} = d_i $. Let $ q = \sum\limits_{p\in A}^{} p $. If $ d(q) \ne 0 $, then $ q $ is a bi-idempotent, and
	\begin{align*}
		q*x*q = d(q)^{2} x,
	\end{align*}
	for all $ x\in B\setminus A $.
	By Theorem~\ref{thm:free_product_fb}, $ \mathcal{B} $ is a nontrivial free product of two fusion bialgebras.
\end{proof}

\subsection{Exchange relation and forest}
\begin{lemma}\label{thm:acyclic}
	Suppose $ \mathcal{B} $ is a fusion bialgebra with exchange relations. If the fusion graph $ \Gamma_k $ of $ p_k $ is acyclic, then $ T(i,j,k) $ can be represented as an alternating sum of $ E_2 $-vectors and $ E_3 $-vectors. Furthermore, let $ C=C_1\sqcup (i,j)\sqcup C_2 $ be the connected component containing the edge $ (i,j) $. Here, $ C_1 $ ($ C_2 $) denotes the connected component containing $ i $ ($ j $) after removing the edge $ (i,j) $ from $ C $. We have the following two formulas.
	\begin{align}
		T(i,j,k) = \sum_{\text{white}\  s\in C_1} E_2(s,k) - \sum_{\substack{\text{black}\  \ell \in C_1 }} E_3(\ell,k), \label{maineq1} \\
		T(i,j,k) = \sum_{\text{black}\  \ell \in C_2} E_3(\ell,k) - \sum_{\substack{\text{white}\  s \in C_2 }} E_2(s,k). \label{maineq2}
	\end{align}
\end{lemma}
\begin{proof}
	We first give an alternative interpretation of the fusion graph $ \Gamma_k $. The white vertex $ s $ represents $ E_2(s,k) $, while the black vertex $ \ell $ represents $ E_3(\ell,k) $. An edge connecting a white vertex $ s $ and a black vertex $ \ell $ corresponds to a $ T $-vector $ T(s,\ell,k) $ that appears as a summand in $ E_2(s,k) $ and $ E_3(\ell,k) $, as given by the following formulas:
	\begin{align*}
		E_2(s,k) = \sum_{\substack{0\le\ell\le n,  \\ N_{k\ell}^{s} \ne 0}} T(s,\ell,k). \\
		E_3(\ell,k) = \sum_{\substack{0\le s\le n, \\ N_{k\ell}^{s} \ne 0}} T(s,\ell,k).
	\end{align*}
	By definition, the edge $ (s,\ell) $ exists if and only if $ T(s,\ell,k) \ne 0 $.

	If $ T(i,j,k) = 0 $, the edge $ (i,j) $ does not exist, and the conclusion is trivial. If $ T(i,j,k) \ne 0 $, the white vertex $ i $ and the black vertex $ j $ are adjacent. Since each edge in $ C $ connects a white vertex to a black vertex, the sum of all $ E_2 $-vectors in $ C $ is equal to the sum of all $ E_3 $-vectors in $ C $,

	Since $ \Gamma_k $ is acyclic, each of its connected components is a tree. Removing the edge $ (i,j) $ from $ C $ divides it into two connected components, $ C_1 $ and $ C_2 $. In $ C_1 $, all black vertices correspond to $ E_3 $-vectors, while all white vertices correspond to $ E_2 $-vectors, except for $ i $, which loses the edge $ (i,j) $ corresponding to $ T(i,j,k) $. Counting edges in $ C_1 $ in two ways gives
	\begin{align*}
		\sum_{\text{white}\  s\in C_1}E_2(s,k) - T(i,j,k) =  \sum_{\substack{\text{black}\  \ell \in C_1 }} E_3(\ell,k).
	\end{align*}

	Thus we obtain Eq.~\eqref{maineq1}. Applying a similar argument to $ C_2 $ yields Eq.~\eqref{maineq2}.
\end{proof}

\begin{theorem}\label{thm:forest}
	Suppose $ \mathcal{B} $ is a fusion bialgebra. $ \mathcal{B} $ has exchange relations if and only if every fusion graph $ \Gamma_k $  of the minimal projection $ p_k $ is a forest.
\end{theorem}
\begin{proof}
	We first prove the ``if" part. Since
	\begin{align*}
		E_1(i,j) = \sum_{k=0}^{n-1} T(i,j,k) ,
	\end{align*}
	and $ T(i,j,k) $ is an alternating sum of $ E_2 $ and $ E_3 $ vectors by Lemma \ref{thm:acyclic}, the $ E_1 $-vector is a linear combination of $ E_2 , E_3 $-vectors. Therefore, $ \mathcal{B} $ has exchange relations.

	Now we prove the ``only if" part by contradiction. Suppose there exists a cycle $ \gamma $ in certain fusion graph $ \Gamma_{k_0} $. We fix an edge $ (i,j) $ in $ \gamma $, and label the coefficients of $ E_2 $-vectors and $ E_3 $-vectors on vertices of $ \gamma $ according to Eq.~\eqref{labeq}. We ignore the edge $ (i,j) $ and traverse $ \gamma $ by starting from the white vertex $ i $ and stopping at the black vertex $ j $. Each white vertex is labelled $ a $ while each black vertex is labelled $ -a $. However, the sum of labels on $ i $ and $ j $ should be $ 1 $, which is a contradiction.
\end{proof}

\begin{remark}
	This theorem provides an alternative proof of the fact that $ \dim \mathcal{P}_{3} \le (\dim \mathcal{P}_{2})^{2} + (\dim \mathcal{P}_{2} - 1)^{2} $. The forest structure of each fusion graph implies more vertices than edges. Thus the number of edges in all fusion graphs, which corresponds to $ \dim \mathcal{P}_{3} $, is at most $ n + (n-1)(2n-1) $, if $ \dim \mathcal{P}_{2} = n $.
\end{remark}

\begin{definition}
	A \textbf{forest fusion graph} $ \Gamma $ is a fusion graph such that every $ \Gamma_k \in \Gamma $ is a forest.
\end{definition}

\begin{example}
	A fusion bialgebra originates from a group if and only if each fusion graph of a minimal projection is a 1-regular graph. Hence, group planar algebras are the simplest planar algebras that demonstrate forest fusion graphs.
\end{example}

\begin{theorem}\label{thm:parameter}
	Given a forest fusion graph $ \Gamma $ in a fusion bialgebra with exchange relations, the parameters $ \{a_{st}^{ij}\} $, $\{b_{st}^{ij}\} $ $ ({0\le i,j,s,t \le n}) $ in Exchange Relation \ref{exr2} are determined to be $ 0 $ or $ \pm 1 $ by $ \Gamma $.
\end{theorem}
\begin{proof}
	Given a forest fusion graph $ \Gamma $, multiplying Eq.~\eqref{exr2} by $ p_k $ from below gives
	\begin{align*}
		T(i,j,k) = \sum_{s=0}^{n-1} a_{sk}^{ij}E_2(s,k) + \sum_{\ell = 0}^{n-1} b_{\ell k}^{ij}E_3(\ell,k).
	\end{align*}
	We compare this formula with Eq.~\eqref{maineq1}. To make ensure the right hand sides of both formulas are formally identical, the coefficients $ a_{sk}^{ij} $ and $ b_{\ell k}^{ij} $ are determined to be $ 0 $ or $ \pm 1 $. Similar result holds for Formula \ref{maineq2}.

	Now, we define the canonical parameters associated with each forest fusion graph $ \Gamma $ based on Eq.~\eqref{maineq1} and Eq.~\eqref{maineq2} as follows:
	\begin{enumerate}[label=(\arabic*)]
		\item If $ T(i,j,k) = 0 $, set $ a_{sk}^{ij} = 0, b_{sk}^{ij} = 0 $ for all $ 0 \le s \le n $.
		\item If $ T(i,j,k) \ne 0 $, there are $ 2 $ cases.
		      \begin{itemize}
			      \item $ k = 0 $. $ i $ and $ j $ should be the same. Thus, set $ a_{i0}^{ii} = 1, b_{i0}^{ii} = 0 $ for all $ 0 \le i \le n $.
			      \item $ k \ne 0 $. There are two sub-cases.
			            \begin{itemize}
				            \item  If either $ i $ or $ j $ is 0, the other should be equal to $ k $ or $ \overline{k} $. Set $ a_{0k}^{0\overline{k}} = 1, b_{kk}^{0\overline{k}} = 0, a_{kk}^{k0} = 0, b_{0k}^{k0} = 1 $ for $ 1 \le k \le n $.
				            \item If both $ i $ and $ j $ are nonzero, set $ a_{sk}^{ij} = 1, b_{\ell k}^{ij} = -1 $ for the appropriate values of $ s, \ell $ in Eq.~\eqref{maineq1}.
			            \end{itemize}
		      \end{itemize}
		\item Any parameters not explicitly specified above are set to 0.
	\end{enumerate}
\end{proof}

\begin{remark}
	It is known to experts that the exchange relation parameters are determined by fusion coefficients. However, solving for these parameters from known fusion coefficients requires solving a large system of linear equations, as presented in Theorem~\ref{thm:polyeq}. Now, we can easily extract the parameters directly from the forest fusion graph for fusion coefficients. As shown in the proof of Theorem~\ref{thm:forest}, this process is equivalent to solving Eq.~\eqref{3face_1}.
\end{remark}

\begin{theorem}\label{thm:fusioncoeff}
	Given a forest fusion graph, the fusion coefficient $ N_{ij}^{k} $ is a sum of $ d_i $, each with a positive or negative sign.
\end{theorem}
\begin{proof}
	The conclusion follows from Theorem \ref{thm:parameter} and Eq.~\eqref{E_2face_1}.
\end{proof}

\begin{theorem}
	Given a forest fusion graph in an exchange relation fusion bialgebra $ \mathcal{B} $, the consistency condition for exchange relations is equivalent to the following \textbf{linear} equations:
	\begin{gather}
		\sum_{s=0}^{n-1} (a_{sz}^{jk}N_{si}^{x} + b_{sz}^{jk}N_{si}^{y} - a_{s\overline{x}}^{\overline{i}j}N_{s\overline{k}}^{\overline{y}} - b_{s\overline{x}}^{\overline{i}j}N_{s\overline{k}}^{z}) = 0, \quad \text{if} \quad N_{zy}^{x} \ne 0 \label{eq:RI1} \\
		\sum_{s=0}^{n-1} (a_{sz}^{jk}N_{si}^{x} + b_{sz}^{jk}N_{si}^{y} - a_{sy}^{k\overline{i}}N_{s\overline{j}}^{\overline{z}} - b_{sy}^{k\overline{i}}N_{s\overline{j}}^{\overline{x}}) = 0. \quad \text{if} \quad N_{zy}^{x} \ne 0, \label{eq:RI2}
	\end{gather}
	Here variables in the equations are quantum dimensions $ \{d_i\} $. $ \{a_{st}^{ij}\} $ and $ \{b_{st}^{ij}\} $ are determined by $ \Gamma $ and fusion coefficients are given by
	\begin{align}
		N_{i\overline{j}}^{k} = \sum_{s=0}^{n-1} (a_{sk}^{ij}+b_{sk}^{ij})d_s. \label{eq:fc}
	\end{align}
\end{theorem}
\begin{proof}
	The consistency equations in Theorem \ref{thm:polyeq} are divided into two parts: the structure equations for a fusion bialgebra and the consistency equations for exchange relations. The latter include Eqs.~\eqref{eq:RI1}, \eqref{eq:RI2}, \eqref{eq:fc}, and Eq.~\eqref{3face_1}. Based on our choice of canonical parameters in Theorem~\ref{thm:parameter}, Eq.~\eqref{3face_1} holds as an identity. By substituting fusion coefficients with quantum dimensions via Eq.~\eqref{eq:fc}, we transform Eqs.~\eqref{eq:RI1}, \eqref{eq:RI2} into linear equations in $ \{d_i\} $.
\end{proof}

\begin{remark}
	Eqs.~\eqref{eq:RI1}, \eqref{eq:RI2} are referred to as \textbf{Rotation Invariance} (RI) equations since they are derived from three distinct Move--3 transformations on a 3-face.
\end{remark}

\begin{remark}
	Given a forest fusion graph, the exchange relations are fully determined, allowing us to derive the exchange relation parameters directly from the forest structure. Thus, the essential variables in the consistency equations become quantum dimensions $ \{d_i\}_{0\le i\le n-1} $, significantly reducing the variable complexity from \( n^4+n^3 \) to just \( n \). Moreover, the consistency equations for exchange relations are linear equations. Consequently, a practical way to solve the consistency equations for a forest fusion graph is first to solve linear RI equations and then to verify structure equations for fusion bialgebras.
\end{remark}

From the perspective of algebraic geometry, we decompose a complicated algebraic variety into many simpler subvarieties with a forest structure. Thus, the complexity of exchange relations shifts from analyzing a complicated algebraic variety to finding out all forest fusion graphs.

Using the forest structure, we obtain the following theorems that generalize the subfactor results in \cite{Liu2016Exchange}.
\begin{theorem}
	Suppose $ \mathcal{B} $ is an exchange relation fusion bialgebra. If $ \mathcal{A} $ is an idempotent complete fusion sub-bialgebra of $ \mathcal{B} $, then $ \mathcal{A} $ is an exchange relation fusion bialgebra.
\end{theorem}

\begin{theorem}
	If $ \mathcal{A} $ and $ \mathcal{C} $ are exchange relation fusion bialgebras, then $ \mathcal{A}*\mathcal{C} $ is an exchange relation fusion bialgebra.
\end{theorem}

\begin{theorem}
	Suppose $ \mathcal{A} $ and $ \mathcal{C} $ are fusion bialgebras. If $ \mathcal{A}*\mathcal{C} $ is an exchange relation fusion bialgebra, then both $ \mathcal{A} $ and $ \mathcal{C} $ are exchange relation fusion bialgebras.
\end{theorem}

\begin{theorem}

	Suppose $ \mathcal{A} $ and $ \mathcal{C} $ are fusion bialgebras. If $ \mathcal{A}\otimes \mathcal{C} $ is an exchange relation fusion bialgebra, then both $ \mathcal{A} $ and $ \mathcal{C} $ are exchange relation fusion bialgebras.
\end{theorem}

\section{Classification of 3-dimensional exchange relation fusion bialgebras}
In this section, we analyze the forest structures of 3-dimensional fusion bialgebras and solve their consistency equations to obtain a classification. Notably, by relaxing the unitarity condition, we discover a new planar algebra beyond those identified by Bisch and Jones in \cite{Bisch2000Singly,Bisch2003Singly}. We will discuss the detail of this planar algebra in \S~\ref{section: binary tree}.

\subsection{Classification over complex field}
\begin{theorem}
	Suppose $ \mathcal{B} $ is an exchange relation fusion bialgebra over $ \mathbb{C} $, then $ \mathcal{B} $ is one of the following planar algebras: $ (1) \mathcal{P}^{\mathbb{Z}_3} $; $ (2) TL*TL $; $ (3) \mathcal{P}^{\mathbb{Z}_2\subset \mathbb{Z}_5\rtimes \mathbb{Z}_2} $;  (4) the binary tree planar algebra $ \mathcal{P}^{B} $.
\end{theorem}
\begin{proof}
	Let $ B = \{p_{0}, p_{1}, p_{2}\} $ be a basis of $ \mathcal{B} $.
	First, we consider the case that $ \overline{p_i} = p_i $ $ (i = 0,1,2) $.
	By Frobenius reciprocity, the nontrivial fusion coefficients are partitioned into four sets:
	\begin{align*}
		\{N_{1,1}^{1}\}, \{N_{1,2}^{1},N_{2,1}^{1},N_{1,1}^{2}\}, \{N_{1,2}^{2},N_{2,2}^{1},N_{2,1}^{2}\}, \{N_{2,2}^{2}\}.
	\end{align*}
	Fusion coefficients in the same set are either all zero or all nonzero simultaneously. The fusion graph is illustrated in Fig.~\ref{fig:3dfb0}, where elements in the four sets are distinguished by four different colors.

	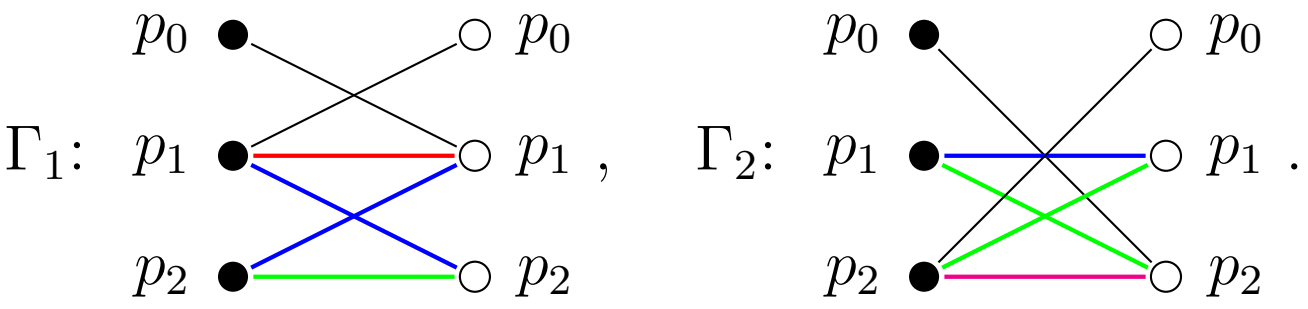
\begin{figure}[ht]
		\centering
		$\Gamma_1$:
		\begin{tikzpicture}[scale=0.8,baseline={([yshift=-0.5ex]current bounding box.center)}]
			\foreach \x in {0,1,2}{
					\node[circle, fill=black, inner sep=2pt, outer sep=1pt, label=left: $p_{\x}$] (A\x) at (0,-\x) {};
				}
			\foreach \y in {0,1,2}{
					\node[circle,draw, inner sep=2pt, outer sep=1pt, label=right: $p_{\y}$] (B\y) at (2,-\y) {};
				}
			\draw (A0) -- (B1);
			\draw (A1) -- (B0);
			\draw[red,thick] (A1) -- (B1);
			\draw[blue,thick] (A1) -- (B2);
			\draw[blue,thick] (A2) -- (B1);
			\draw[green,thick] (A2) -- (B2);
		\end{tikzpicture},
		\quad
		$\Gamma_2$:
		\begin{tikzpicture}[scale=0.8,baseline={([yshift=-0.5ex]current bounding box.center)}]
			\foreach \x in {0,1,2}{
					\node[circle, fill=black, inner sep=2pt, outer sep=1pt, label=left: $p_{\x}$] (A\x) at (0,-\x) {};
				}
			\foreach \y in {0,1,2}{
					\node[circle,draw, inner sep=2pt, outer sep=1pt, label=right: $p_{\y}$] (B\y) at (2,-\y) {};
				}
			\draw (A0) -- (B2);
			\draw[blue,thick] (A1) -- (B1);
			\draw[green,thick] (A1) -- (B2);
			\draw (A2) -- (B0);
			\draw[green,thick] (A2) -- (B1);
			\draw[magenta,thick] (A2) -- (B2);
		\end{tikzpicture}.
		\caption{Fusion graph for 3-dimensional fusion bialgebra (self-dual)}
		\label{fig:3dfb0}
	\end{figure}

	We classify all forest fusion graphs based on the nonzero values of the four sets. Note that $ p_1 $ and $ p_2 $ are symmetric, and transposing $ p_1 $ and $ p_2 $ induces a permutation on the four sets. The possible forest structures are as follows.
	\begin{enumerate}[label=(\arabic*)]
		\item  $ N_{1,2}^{1} \ne 0 $.
		      The RI equations are
		      \begin{align*}
			      d_0 -d_1 +d_2 = 0, \\
			      d_0 - d_2 = 0.
		      \end{align*}
		      Combined with the normalization condition $ d_0 = 1 $,  we obtain $ d_2 = 1 $ and $ d_1 = 2 $. We then verify the structure equations for the fusion bialgebra $ \mathcal{B} $, and conclude that $ \mathcal{B} $ arises from $ \mathcal{P}^{\mathbb{Z}_2}*\mathcal{P}^{\mathbb{Z}_2} $, a special case of $ TL*TL $.
		\item $ N_{1,1}^{1} \ne 0, N_{1,2}^{1} \ne 0 $.
		      The RI equations are
		      \begin{align*}
			      d_0-d_2 = 0.
		      \end{align*}
		      Hence, $ d_2 = d_0 = 1 $ and $ d_1\ne 2 $ is a free variable. We then verify the structure equations for the fusion bialgebra $ \mathcal{B} $, and conclude that $ \mathcal{B} $ arises from $ \mathcal{P}^{\mathbb{Z}_2}*TL $, a special case of $ TL*TL $.
		\item $ N_{1,2}^{1} \ne 0, N_{1,2}^{2} \ne 0 $.
		      The RI equations are
		      \begin{align*}
			      2d_0-d_1 = 0, \\
			      2d_0-d_2 = 0.
		      \end{align*}
		      Hence, $ d_1 = d_2 = 2 $. We then verify the structure equations for the fusion bialgebra $ \mathcal{B} $, and conclude that $ \mathcal{B} $ arises from the group-subgroup planar algebra $ \mathcal{P}^{\mathbb{Z}_2\subset \mathbb{Z}_5\rtimes \mathbb{Z}_2} $.
		\item $ N_{1,1}^{1} \ne 0, N_{2,2}^{2} \ne 0 $.
		      The RI equations are identities. However, the structure equations for the fusion bialgebra $ \mathcal{B} $ are
		      \begin{align*}
			      d_0d_1 = 0, \\
			      d_0d_2 = 0, \\
			      d_1d_2 = 0.
		      \end{align*}
		      Hence, $ d_1 $ or $ d_2 $ must be $ 0 $, which is a contraction.
		\item $ N_{2,2}^{2} \ne 0, N_{1,2}^{1} \ne 0 $.
		      The RI equations are
		      \begin{align*}
			      d_0-d_1+d_2 = 0.
		      \end{align*}
		      Hence, $ d_1 = 1 + d_2 $ and $ d_2 \ne 1 $ is a free variable. We then verify the structure equations for the fusion bialgebra $ \mathcal{B} $, and conclude that $ \mathcal{B} $ arises from $ TL*\mathcal{P}^{\mathbb{Z}_2} $, a special case of $ TL*TL $.
		\item $ N_{1,1}^{1} \ne 0, N_{1,2}^{1} \ne 0, N_{2,2}^{2} \ne 0 $.
		      The RI equations and the structure equations for the fusion bialgebra $ \mathcal{B} $ are identities. Hence, there are two free variables $ d_1 $ and $ d_2 $, where $ d_2 \ne 1 $ and $ d_1 \ne 1+d_2 $. We conclude that $ \mathcal{B} $ arises from $ TL*TL $.
	\end{enumerate}

	Now we consider the case that $ \overline{p_1} = p_2 $. The nontrivial fusion coefficients are partitioned into two sets:
	\begin{align*}
		\{N_{1,1}^{1},N_{1,2}^{2},N_{2,1}^{2},N_{2,2}^{2},N_{2,1}^{1},N_{1,2}^{1}\}, \{N_{1,1}^{2},N_{2,2}^{1}\}.
	\end{align*}
	The fusion graph is illustrated in Fig.~\ref{fig:3dfb1}, where elements in the two sets are distinguished by two different colors.

	\begin{figure}[ht]
		\centering
		$\Gamma_1$:
		\begin{tikzpicture}[scale=0.8,baseline={([yshift=-0.5ex]current bounding box.center)}]
			\foreach \x in {0,1,2}{
					\node[circle, fill=black, inner sep=2pt, outer sep=1pt, label=left: $p_{\x}$] (A\x) at (0,-\x) {};
				}
			\foreach \y in {0,1,2}{
					\node[circle,draw, inner sep=2pt, outer sep=1pt, label=right: $p_{\y}$] (B\y) at (2,-\y) {};
				}
			\draw (A0) -- (B1);
			\draw[red,thick] (A1) -- (B1);
			\draw[blue,thick] (A1) -- (B2);
			\draw (A2) -- (B0);
			\draw[red,thick] (A2) -- (B1);
			\draw[red,thick] (A2) -- (B2);
		\end{tikzpicture},
		\quad
		$\Gamma_2$:
		\begin{tikzpicture}[scale=0.8,baseline={([yshift=-0.5ex]current bounding box.center)}]
			\foreach \x in {0,1,2}{
					\node[circle, fill=black, inner sep=2pt, outer sep=1pt, label=left: $p_{\x}$] (A\x) at (0,-\x) {};
				}
			\foreach \y in {0,1,2}{
					\node[circle,draw, inner sep=2pt, outer sep=1pt, label=right: $p_{\y}$] (B\y) at (2,-\y) {};
				}
			\draw (A0) -- (B2);
			\draw (A1) -- (B0);
			\draw[red,thick] (A1) -- (B1);
			\draw[red,thick] (A1) -- (B2);
			\draw[blue,thick] (A2) -- (B1);
			\draw[red,thick] (A2) -- (B2);
		\end{tikzpicture}.
		\caption{Fusion graph for 3-dimensional fusion bialgebra (dual)}
		\label{fig:3dfb1}
	\end{figure}
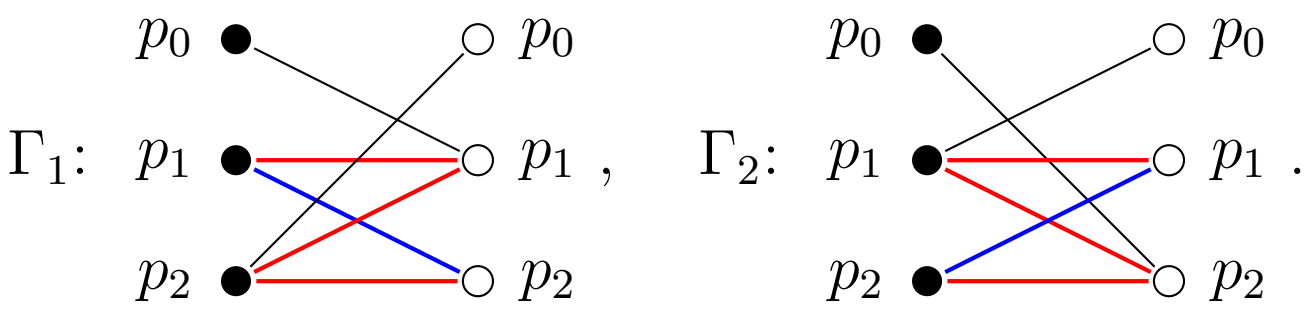

	The forest structure requires that exactly one of $ N_{1,1}^{1} $ and $ N_{1,1}^{2} $ is nonzero.

	\begin{enumerate}[label=(\arabic*)]
		\item $ N_{1,1}^{1} \ne 0 $.
		      The RI equations are identities. The structure equations for the fusion bialgebra $ \mathcal{B} $ are
		      \begin{align*}
			      d_1 - d_2 = 0,    \\
			      d_0d_1+d_1^2 = 0, \\
			      d_0d_2+d_2^2 = 0, \\
		      \end{align*}
		      Hence, we obtain that $ d_1 = d_2 = -d_0 = -1 $. The Jones index is $ -1 $. Thus $ \mathcal{B} $ arises from a planar algebra $ \mathcal{P}^B $, which does not appear in the classification of Bisch and Jones since it does not satisfy the unitarity condition.
		\item $ N_{1,1}^{2} \ne 0 $.
		      The RI equations are
		      \begin{align*}
			      d_0-d_1 = 0, \\
			      d_0-d_2 = 0, \\
			      d_1-d_2 = 0.
		      \end{align*}
		      Hence, we obtain $ d_1 = d_2 = d_0 = 1 $. We then verify the structure equations for the fusion bialgebra $ \mathcal{B} $, and conclude that $ \mathcal{B} $ arises from the group planar algebra $ \mathcal{P}^{\mathbb{Z}_3} $.
	\end{enumerate}
	Hence, we obtain a complete classification of 3-dimensional exchange relation fusion bialgebras.
\end{proof}
\begin{remark}
	We relax the unitarity condition and obtain a new planar algebra $ \mathcal{P}^B $. We will show the principal graph of $ \mathcal{P}^B $ is an infinite binary tree in Section~\ref{section: binary tree}. This example reveals that there should be some new examples in other classification of planar algebras of small dimension, i.e. $ \dim \mathcal{P}_3 = 14 $ or $ 15 $.
\end{remark}

\subsection{Classification over prime field of characteristic \texorpdfstring{$p$}{p}}

We now consider the case where $ \mathbb{K} = \mathbb{Z}_p $ for a prime $ p $. In this setting, we must consider inequalities that are trivial when $ \mathbb{K} = \mathbb{C} $ and the square root of the total quantum dimensions, in addition to solving consistency equations.

Let $ \delta^{2} = d_0 + d_1 + d_2 $. We revisit above proof to find a nonzero solution of $ \delta $.
\begin{enumerate}[label=(\arabic*)]
	\item $ \mathcal{P}^{\mathbb{Z}_2}*\mathcal{P}^{\mathbb{Z}_2} $: $ d_2 = 1, d_1 = 2 $ implies $ p \ne 2 $. Conversely, if $ p \ne 2 $, $ \delta^{2} = 4 \pmod{p} $ always has a nonzero solution.
	\item $ \mathcal{P}^{\mathbb{Z}_2}*TL $: $ d_2 = 1 $ and $ d_1 \ne 2 $. This means $ \delta^{2} \ne 2,4 \pmod{p} $. This inequality has a solution if and only if $ p \ne 3 $.
	\item $ TL*\mathcal{P}^{\mathbb{Z}_2} $: $ d_1 = 1 + d_2 $ and $ d_2 \ne 1 $. $ \delta^{2} = 2(1+d_2) $ implies $ p\ne 2 $. Moreover, $ \delta^{2} \ne 2,4 \pmod{p} $. According to above argument, we obtain $ p \ne 2,3 $. Conversely, if $ p \ne 2,3 $, let $ d_2 = \frac{p-1}{2} $, then $ \delta = 1 $ is a solution.
	\item $ TL*TL $: $ d_1 \ne 1+d_2 $ and $ d_2 \ne 1 $. This forces $ p \ne 2 $. Conversely, if $ p \ne 2 $, let $ d_0 = d_1 = 1 $ and $ d_2 = -1 $, then $ \delta = 1 $ is a solution.
	\item $ \mathcal{P}^{\mathbb{Z}_2\subset \mathbb{Z}_5\rtimes \mathbb{Z}_2} $: $ d_1 = d_2 = 2 $ implies $ p \ne 2 $. This means $ \delta^{2} = 5 \pmod{p} $. This has a solution if and only if $ p \equiv \pm 1 \pmod{5} $ by quadratic reciprocity law.
	\item $ \mathcal{P}^{\mathbb{Z}_3} $: $ d_1 = d_2 = 1 $. Then $ \delta^{2} = 3 \pmod{p} $ has a nonzero solution if and only if $ p = 2 $ or $ p \equiv \pm 1 \pmod{12} $ by quadratic reciprocity law.
	\item $ \mathcal{P}^B $: $ d_1 = d_2 = -1 $. Then $ \delta^{2} = -1 \pmod{p} $ has a solution if and only if $ p = 2 $ or $ p \equiv 1 \pmod{4} $.
\end{enumerate}

The results are summarized in Table~\ref{table:3dfbp}.

\begin{table}[htbp]
	\centering
	\begin{tabular}{@{}l@{\hspace{2cm}}l@{}}
		\toprule
		\textbf{Planar Algebras}                                               & \textbf{Values of $p$}                     \\
		\midrule
		$ \mathcal{P}^{\mathbb{Z}_2}*\mathcal{P}^{\mathbb{Z}_2} $              & $ p \neq 2 $                               \\
		$ \mathcal{P}^{\mathbb{Z}_2}*TL $                                      & $ p \neq 3 $                               \\
		$ TL*\mathcal{P}^{\mathbb{Z}_2} $                                      & $ p \neq 2, 3 $                            \\
		$ TL*TL $                                                              & $ p \neq 2 $                               \\
		$ \mathcal{P}^{\mathbb{Z}_2\subset \mathbb{Z}_5\rtimes \mathbb{Z}_2} $ & $ p \equiv \pm 1 \pmod{5} $                \\
		$ \mathcal{P}^{\mathbb{Z}_3} $                                         & $ p = 2 $ or $ p \equiv \pm 1 \pmod{12}  $ \\
		$ \mathcal{P}^B $                                                      & $ p = 2 $ or $ p \equiv 1 \pmod{4} $       \\
		\bottomrule
	\end{tabular}
	\caption{3-dimensional Exchange Relation Fusion Bialgebras over $ \mathbb{Z}_p $}
	\label{table:3dfbp}
\end{table}
\begin{remark}
	As can be seen, it is easy to solve consistency equations manually for every forest fusion graph since most of the equations are linear.
\end{remark}

\section{A classification program for exchange relation fusion bialgebras}

Although solving consistency equations manually for each forest fusion graph is straightforward, the number of such graphs quickly exceeds the manual calculation limit as the number of generators increases, making the classification problem extremely challenging. Therefore, computers are necessary to help enumerate all forest fusion graphs. We give an equivalent definition of a fusion graph, the indicator function of fusion coefficients. The advantage of the indicator function is that it can be encoded into a binary string, thereby facilitating our computer implementation.

\subsection{Indicator function of fusion coefficients}
Let $ \mathcal{B} $ be a fusion bialgebra with a $ \mathbb{K} $-linear basis $ B = \{p_i\}_{0\le i\le n-1} $. We identify each basis element $ p_i $ with its subscript $ i $. The fusion coefficients $ N_{ij}^{k} $ can be regarded as a 3-tensor with $ B $ as the index set. We use the indicator functions to record the zero entries of the fusion coefficients.

\begin{definition}
	Let $ \varphi: B\times B\times B\to \{0,1\} $ be the indicator function of $ B\times B\times B $. We set $ \varphi(p_i,p_j,p_k) = 0 $ or $ 1 $ to indicate whether $ N_{ij}^{k} $ is zero or nonzero, respectively.
\end{definition}

\begin{proposition}
	Suppose there are $ m $ pairs of dual minimal idempotents in the fusion bialgebra $ \mathcal{B} $ with $ n $ basis elements. The automorphism group $ \operatorname{Aut}(\mathcal{B}) \cong S_m\times \mathbb{Z}_2^{m}\times S_{n-2m-1} $.
\end{proposition}
\begin{proof}
	It suffices to consider the action of $ \operatorname{Aut}(\mathcal{B}) $ on the $ n $ basis elements.
	Let $ g\in \operatorname{Aut}(\mathcal{B}) $, then $ g $ must fix $ 0 $. $ g $ maps each pair of dual idempotents to a pair of dual idempotents and each self-dual idempotent to a self-dual idempotent. When $ g $ acts on self-dual idempotents, it is a permutation on $ n-2m-1 $ elements. When $ g $ acts on the $ m $ pairs of dual idempotents, it is a permutation on $ m $ pairs. However, within each pair, for a minimal idempotent $ p $, $ g(p) $ has two possible choices within the corresponding image pair. Thus the conclusion follows.
\end{proof}

\begin{definition}
	Let $ \varphi $ be an indicator function on $ B\times B\times B $.
	The automorphism group $ \operatorname{Aut}(\mathcal{B}) $ acts naturally on $ \varphi $ by $ (g\varphi)(i,j,k) := \varphi(g^{-1}i,g^{-1}j,g^{-1}k) $ for $ g\in \operatorname{Aut}(\mathcal{B}) $. Two indicator functions are called isomorphic if they are in the same $ \operatorname{Aut}(\mathcal{B}) $-orbit.
\end{definition}

\begin{definition}
	We define an equivalence relation $ \sim $ on $ B\times B\times B $ as follows:
	\begin{gather}
		(i,j,k) \sim (j,\overline{k},\overline{i}), \\
		(i,j,k) \sim (\overline{j},\overline{i},\overline{k}),
	\end{gather}
	according to Frobenius reciprocity. Additionally, if the convolution in $ \mathcal{B} $ is commutative, we impose the relation
	\begin{align}
		(i,j,k) \sim (j,i,k).
	\end{align}
	An indicator function $ \varphi $ on $ B\times B\times B $ is said to be \textbf{admissible} if it takes the same value on all equivalent elements.
\end{definition}
\begin{remark}
	An \textbf{Admissible Indicator Function} (AIF) on $ B\times B\times B $ is naturally an indicator function on $ B\times B\times B/\sim $. Moreover, the action of $ \operatorname{Aut}(\mathcal{B}) $ is compatible with Frobenius reciprocity and possible commutativity. Consequently, $ \operatorname{Aut}(\mathcal{B}) $ acts naturally on both $ B\times B\times B/\sim $ and  admissible indicator functions.
\end{remark}

\begin{remark}
	Theorem~\ref{thm:exfb_to_pa} implies that we only need to select one admissible indicator function in each $ \operatorname{Aut}(\mathcal{B}) $-orbit to detect the forest structure and solve the consistency equations.
\end{remark}

By the definition of indicator functions, there are $ 2^{m} $ admissible indicator functions in total if the cardinality of $ B\times B\times B/\sim $ is $ m $. Despite the exponential growth, $ \operatorname{Aut}(\mathcal{B}) $-action and the forest structure significantly reduce the number, especially when $ \dim \mathcal{P}_{2,\pm} $ is small. Note that the value of $ N_{ij}^{k} $ is clear if any of $ i,j $ or $ k $ is 0, so we do not need to consider such fusion coefficients.

\subsection{Analytic criteria}

The total number of consistency equations for exchange relation fusion bialgebras is $ O(n^6) $, while there are only $ n $ variables, so this is an overdetermined system, which has no solution in general. This indicates the presence of obstructions to the solutions.

Given a fusion bialgebra with exchange relations, we propose two novel analytic criteria to detect whether it is subfactorizable. The criteria are called ``analytic'' because they rely on the positivity of fusion coefficients, which reflects the unitary property of subfactors.

According to Eq.~\eqref{associativity}, we define the following formula:
\begin{align}
	f(i,j,k,\ell) = \sum_{s=0}^{n-1} N_{ij}^{s}N_{sk}^{\ell} - \sum_{s=0}^{n-1} N_{is}^{\ell}N_{jk}^{s}.
\end{align}
View $ f $ as a multivariate polynomial on fusion coefficients, we have the following positivity criterion.
\begin{theorem}[Associative Positivity Criterion]
	Given an indicator function $ \varphi $ of a fusion bialgebra $ \mathcal{B} $, if there exists $ i,j,k,\ell $ such that  every monomial in $ f(i,j,k,\ell) $ has the same sign, then $ \mathcal{B} $ is not subfactorizable.
\end{theorem}
\begin{proof}
	If every monomial in $ f(i,j,k,\ell) $ has the same sign, then the equation $ f(i,j,k,\ell) = 0 $ can only have zero solutions due to positivity of fusion coefficients. However, this contradicts to the assumption of the indicator function $ \varphi $.
\end{proof}

\begin{remark}
	This criterion is effective for exchange relation fusion bialgebras. Since the forest structure of exchange relations is independent of the algebraic structure of a fusion bialgebra, the compatibility between the forest structure and the associativity of convolution makes this criterion powerful.
\end{remark}

\begin{theorem}\label{thm:free_product_theorem}
	Let $ \mathcal{B} $ be a fusion bialgebra with basis $ B $. Suppose $ \mathcal{B} $ can be realized as the 2-box space of a planar algebra $ \mathcal{P} $ generated by $ B $. If there exists a nontrivial bi-idempotent $ q $ such that $ q*x*q = d(q)^{2}x $ for all $ x\in B $ satisfying $ xq = 0 $, then $ \mathcal{B} $ arises from the free product of two planar algebras.
\end{theorem}
\begin{proof}
	The cut down of the bi-idempotent $ q $ on $ B $ with respect to multiplication generates a planar subalgebra $ \mathcal{P}_q $, while the cut down with respect to convolution generates another planar subalgebra $ \mathcal{P}^{q} $. Since $ \mathcal{P} $ is generated by $ B $, and $ B $ is contained in the 2-box space of $ \mathcal{P}_q*\mathcal{P}^{q} $, we conclude that $ \mathcal{P} = \mathcal{P}_q*\mathcal{P}^{q} $.
\end{proof}

\begin{definition}
	Let $ \mathcal{B} $ be a subfactorizable fusion bialgebra with basis $ B $. We define a relation $ \leqq $ on $ B $ such that $ p_i \leqq p_j $ if both $ p_i * p_j $ and $ p_j * p_i $ are scalar multiples of $ p_j $.
\end{definition}
\begin{remark}
	The relation $ \leqq $ is antisymmetric and transitive.
\end{remark}

\begin{theorem}\label{thm:FreeProduct}
	Suppose $ \mathcal{B} $ is a subfactorizable fusion bialgebra with basis $ B $.
	Then $ \mathcal{B} $ originates from a free product of subfactor planar algebras generated by 2-boxes if and only if $ B $ can be partitioned into two non-empty subsets $ S $ and $ R $ such that $ p_i \leqq p_k $ for any $ p_i \in S, p_k \in R $.
\end{theorem}
\begin{proof}
	The ``only if" part is easy. In this case, there exists a nontrivial biprojection $ q $ such that $ qxq = x $ or $ q*x*q = (d(q))^{2} x $ for $ x \in B $. Then it suffices to let $ S $ be the subset of $ B $ such that $ qxq = x $, and let $ R $ be the subset of $ B $ such that $ q*x*q = (d(q))^{2} x $.

	Now we prove the ``if" part.
	\textbf{Claim:} The convolution is closed in $ S $.

	Suppose not. Then there exists $ p_i, p_j \in S $ such that $ p_i*p_j $ contains $ p_r $ where $ p_r \in R $. Then $ p_{\overline{r}} \in R $ since $ p_{\overline{r}} \nleqq p_r $. Note that
	\begin{align*}
		(p_i*p_j)*p_{\overline{r}} = c_1p_{\overline{r}}, \\
		p_{\overline{r}}*(p_i*p_j) = c_2p_{\overline{r}},
	\end{align*}
	where $ c_1,c_2 $ are positive scalars. This implies that $ p_r \leqq p_{\overline{r}} $, which is a contradiction.

	Let $ q = \sum\limits_{p_i\in S}^{} p_i  $. Then $ d(q) \ge 0 $. Obviously, $ p_0\in S $. By the correspondence established in Theorem~\ref{thm:fusub_biidem}, $ q $ is a biprojection. Furthermore,
	\begin{gather*}
		qxq = x, \text{ for } x \in S, \\
		q*x*q = (d(q))^{2} x, \text{ for } x \in R.
	\end{gather*}
	Thus $ \mathcal{B} $ originates from a free product of subfactor planar algebras.
\end{proof}

We provide a generative algorithm (Algorithm~\ref{algorithm:genS} in Appendix~\ref{app:algorithm}) to generate the set $ S $. The sketch of the algorithm is as follows:
\begin{enumerate}[label=(\arabic*)]
	\item Initialize two empty sets $ S $ and $ R $. Put $ p_0 $ in $ S $.
	\item Find all $ p_i $ such that if $ p_j \leqq p_i $, then $ j = 0 $. Put such $ p_i $ in $ S $. 
	{ Put all minimal elements except $ p_0 $ in $ S $.}
	\item For $ x\in B\setminus (S\cup R) $, check whether $ p_i \leqq x $ for any $ p_i\in S $. If so, put $ x $ in $ R $. Otherwise, put $ x $ in $ S $, and move $ p_r $ from $ R $ to $ S $ if $ x \nleqq p_r $.
\end{enumerate}
Finally, we obtain a set $ S $ such that $ p_i \leqq p_k $ for any $ p_i \in S, p_k \in B\setminus S $.

\begin{theorem}[Unitary Free Product Criterion]
	$ \mathcal{B} $ originates from a free product of subfactor planar algebras if and only if $ B\setminus S $ is non-empty.
\end{theorem}
\begin{proof}
	The ``if" part follows from Theorem \ref{thm:FreeProduct}. The ``only if'' part follows from the fact that our algorithm generates the set $ S $ with minimum cardinality.
\end{proof}

\begin{remark}
	This provides a universal criterion for detecting the free product of subfactor planar algebras generated by 2-boxes. Its advantage is that it depends only on the fusion graph rathe than the specific fusion coefficients. If $ \mathcal{P}*\mathcal{Q} $ is an exchange relation planar algebra, then both $ \mathcal{P} $ and $ \mathcal{Q} $ must be exchange relation planar algebras, and the converse holds as well. Thus one can determine from a forest fusion graph whether a subfactorizable exchange relation fusion bialgebra $ \mathcal{B} $ arises from a free product of two exchange relation planar algebras. In the free product case, $ \mathcal{B} $ is explicitly determined if the classification for fewer generators is already known.
\end{remark}

It can be read from a fusion graph whether a subset of $ B $ is closed under convolution and involution. Moreover, the free product can be detected by forest structure.

We build a database for known examples of subfactorizable fusion bialgebras with exchange relations. If the dimension is a composite number, we construct all possible forest fusion graphs from tensor product construction and sieve graphs that are isomorphic to them according to above proposition.

\subsection{A delicate classification scheme}

Based on forest fusion graph and analytic criteria, we propose an delicate classification scheme on subfactorizable fusion bialgebras with exchange relations. We anticipate this scheme will help explore new examples of exchange relation planar algebras.

The proposed classification scheme consists of the following steps:
\begin{enumerate}[label={\textbf{Step} $\mathbf{\arabic*}$.},leftmargin=9ex]
	\item List complete Consistency Equations.  (Theorem \ref{thm:evathm}, \ref{thm:conthm}, \ref{thm:polyeq}).
	\item Simplify Consistency Equations for every forest fusion graph. (Theorem \ref{thm:parameter}).
	\item \textbf{(FF)} Enumerate all Forest Fusion graphs.
	\item \textbf{(RG)} Select representative fusion graphs up to graph isomorphism.
	\item \textbf{(APC)} Sieve graphs that do not satisfy the Associative Positivity Criterion.
	\item \textbf{(FTPC)} Sieve graphs from the Free/Tensor Product of two planar algebras.
	\item Solve consistency equations for each remaining fusion graph. If a solution exists, verify the unitarity condition to confirm that it arises from a subfactor planar algebra.
\end{enumerate}

Theoretical results in Step 1 and 2 have been established. Step 3 to 7 have been implemented by our automated computer program \textbf{EFB} except the verification for unitarity.

In Step 3, We encode admissible indicator functions, which are equivalent to fusion graphs, into binary strings. \textbf{EFB} will traverse over all possible binary strings to single out forest fusion graphs. From Step 4 to 6, \textbf{EFB} applies various criteria to sieve graphs based on the binary string. For every remaining forest fusion graph, \textbf{EFB} solve its corresponding structure equations derived from Step 2. If a solution exists, the consistency condition will be satisfied, and we need to verify the unitarity condition manually.

\subsection{Classification for 5-dimension}

In this section, we follow our classification program to classify subfactorizable fusion bialgebras $ \mathcal{B} $ with $ \dim \mathcal{B} = 5 $. We first need to determine the number of duals in  $ L_2=\{p_{0}, p_{1}, p_2, p_3, p_4 \} $. There are three different cases:
\begin{enumerate}
	\item[(1)] $ \overline{p_{1}}=p_{1}, \overline{p_{2}}=p_{2}, \overline{p_{3}}=p_{3}, \overline{p_{4}}=p_{4} $;
	\item[(2)] $ \overline{p_{1}}=p_{2}, \overline{p_{3}}=p_{3}, \overline{p_{4}}=p_{4} $;
	\item[(3)] $ \overline{p_{1}}=p_{2}, \overline{p_{3}}=p_{4} $.
\end{enumerate}

In case (1), convolution is commutative since
\begin{align*}
	p_i*p_j=\sum\limits_{k=0}^{4} N_{i,j}^{k}p_k=\sum\limits_{k=0}^{4} N_{i,j}^{k}\overline{p_k}=\overline{(p_i*p_j)}=p_j*p_i
\end{align*}
for any $ 0 \le i,j \le 4 $.

\begin{proposition}
	Convolution is commutative in case (3).
\end{proposition}
\begin{proof}
	Without loss of generality, it suffices to verify $ p_1*p_2=p_2*p_1 $ and $ p_1*p_3=p_3*p_1 $ to prove convolution is commutative.

	Consider the associativity equation $ (p_1*p_2)*p_1=p_1*(p_2*p_1) $. The fusion coefficients of $ p_1 $ on both sides give the following equation:
	\begin{equation}\label{eq1}
		\begin{aligned}
			N_{1,2}^{0}N_{0,1}^{1}+N_{1,2}^{1}N_{1,1}^{1}+N_{1,2}^{2}N_{2,1}^{1}+N_{1,2}^{3}N_{3,1}^{1}+N_{1,2}^{4}N_{4,1}^{1}= & N_{2,1}^{0}N_{1,0}^{1}+N_{2,1}^{1}N_{1,1}^{1}+N_{2,1}^{2}N_{1,2}^{1} \\
			                                                                                                                    & +N_{2,1}^{3}N_{1,3}^{1}+N_{2,1}^{4}N_{1,4}^{1}.
		\end{aligned}
	\end{equation}

	According to Frobenius reciprocity, we have
	\begin{align*}
		N_{1,1}^{1}=N_{1,2}^{2}=N_{2,1}^{2}          & =N_{2,2}^{2}=N_{2,1}^{1}=N_{1,2}^{1},          \\
		N_{1,3}^{1}d_1=N_{3,2}^{2}d_2=N_{2,1}^{4}d_4 & =N_{4,2}^{2}d_2=N_{2,1}^{3}d_3=N_{1,4}^{1}d_1, \\
		N_{3,1}^{1}d_1=N_{1,2}^{4}d_4=N_{2,3}^{2}d_2 & =N_{2,4}^{2}d_2=N_{4,1}^{1}d_1=N_{1,2}^{3}d_3.
	\end{align*}
	So Eq.~\eqref{eq1} reduces to $ N_{1,2}^{3}=N_{2,1}^{3} $. Hence, $ N_{1,2}^{4} = N_{2,1}^{4} $. So the coefficients of $ p_i $ for $ 0 \le i \le 4 $ on both sides of $ p_1*p_2 $ and $ p_2*p_1 $ are equal, and we obtain $ p_1*p_2=p_2*p_1 $.

	Furthermore, we observe that $ N_{1,3}^{1}=N_{3,1}^{1} $, and Frobenius reciprocity gives $ N_{1,3}^{2}=N_{3,1}^{2} $ and $ N_{1,3}^{4}=N_{3,1}^{4} $. Consider the associativity equation $ (p_3*p_4)*p_3=p_3*(p_4*p_3) $. The fusion coefficients of $ p_3 $ on both sides give the following equation:
	\begin{equation}\label{eq2}
		\begin{aligned}
			N_{3,4}^{0}N_{0,3}^{3}+N_{3,4}^{1}N_{1,3}^{3}+N_{3,4}^{2}N_{2,3}^{3}+N_{3,4}^{3}N_{3,3}^{3}+N_{3,4}^{4}N_{4,3}^{3}= & N_{4,3}^{0}N_{3,0}^{3}+N_{4,3}^{1}N_{3,1}^{3}+N_{4,3}^{2}N_{3,2}^{3} \\
			                                                                                                                    & +N_{4,3}^{3}N_{3,3}^{3}+N_{4,3}^{4}N_{3,4}^{3}.
		\end{aligned}
	\end{equation}

	According to Frobenius reciprocity, we have
	\begin{align*}
		N_{3,4}^{1}d_1=N_{4,2}^{4}d_4=N_{2,3}^{3}d_3 & =N_{3,4}^{2}d_2=N_{4,1}^{4}d_4=N_{1,3}^{3}d_3, \\
		N_{4,3}^{1}d_1=N_{3,2}^{3}d_3=N_{2,4}^{4}d_4 & =N_{4,3}^{2}d_2=N_{3,1}^{3}d_3=N_{1,4}^{4}d_4, \\
		N_{3,3}^{3}=N_{3,4}^{4}=N_{4,3}^{4}          & =N_{4,4}^{4}=N_{4,3}^{3}=N_{3,4}^{3}.
	\end{align*}
	So Eq.~\eqref{eq2} reduces to $ N_{1,3}^{3}=N_{3,1}^{3} $, and we obtain $ p_1*p_3=p_3*p_1 $. Therefore, convolution is commutative.
\end{proof}

Now we determine the admissible indicator functions for each case according to Frobenius reciprocity and commutativity. The equivalence classes of fusion coefficients and group actions on them are listed in Appendix~\ref{app:fusion_coefficients_and_group_actions}. Fusion coefficients concerning $ p_0 $ are omitted.

\subsubsection{Results}

\begin{theorem}
	Suppose $ \mathcal{B} $ is a 5-dimensional subfactorizable fusion bialgebra with exchange relations. Then $ \mathcal{B} $ arises from one of the following subfactor planar algebras:
	\begin{enumerate}
		\item[(1)] $ \mathcal{P}^{\mathbb{Z}_5} $;
		\item[(2)] $ \mathcal{P}*\mathcal{S} $ for two exchange relation planar algebras $ \mathcal{P} $ and $ \mathcal{S} $ with $ 2 \le \dim \mathcal{P}_{2,\pm} \le 4 $ and $ \dim \mathcal{P}_{2,\pm}+\dim \mathcal{S}_{2,\pm}=6 $.
	\end{enumerate}
\end{theorem}

\begin{proof}
	We follow our classification scheme from Step 3 to Step 7.

	First, we list all admissible indicator functions (AIFs) in each case, the number of which depends on the number of equivalence classes shown above. Note that AIFs are just binary numbers. There are $ 2^{20} $, $ 2^{16} $, $ 2^{10} $ AIFs in cases (1), (2), (3) respectively. Then we check each AIF to detect whether its equivalent fusion graph is a forest. Put all forest fusion graphs in a set $ F_1 $. $ |F_1| = 47381, 4435, 137 $ in cases (1), (2), (3) respectively.

	Next, we partition $ F $ by orbits of group action. Select each element in an orbit to form a set $ F_2 $. $ |F_2| = 2137, 1292, 46 $ in cases (1), (2), (3) respectively.

	And then, we apply APC to sieve $ F_2 $ to obtain a set $ F_3 $. $ |F_3| = 41, 18, 2 $ in cases (1), (2), (3) respectively.

	Next, we apply FTPC to sieve $ F_3 $ to obtain a set $ F_4 $. $ |F_4| = 0, 0, 1 $ in cases (1), (2), (3) respectively.

	Finally, only one forest fusion graph $ \Gamma $ in case $ (3) $ passes all sieving criteria. We observe that each $ \Gamma_k $ is 1-regular, indicating that $ \Gamma $ is derived from a group planar algebra. Note that $ \mathbb{Z}_5 $ is the unique group of order $ 5 $ and it contains $ 2 $ pairs of dual minimal projections. Therefore, $ \Gamma $ originates from $ \mathcal{P}^{\mathbb{Z}_5} $.

	Since $ 5 $ is a prime number, the tensor product criterion does not apply. Hence all other subfactorizable fusion bialgebras with exchange relations originate from a free product of exchange relation planar algebras.
\end{proof}

\begin{remark}
	Luckily, we achieve a classification result for 5-dimensional subfactorizable fusion bialgebra with exchange relations without the need to solve any polynomial equations directly.
\end{remark}

All data that appear in the proof are presented in Table \ref{table:5d}, which provides a comprehensive overview of the sieving process for subfactorizable fusion bialgebras with exchange relations, specifically for $ \dim \mathcal{P}_{2,\pm} = 5 $. The data were obtained by running our computer program \textbf{FuBi} on a 6-core AMD Ryzen 5600X @ 3.70 GHz with 16 GB of RAM using Microsoft Windows 10.

We traverse over all admissible indicator functions (AIFs) to apply our sieving criteria from top to bottom in the table. The efficiency of the sieving process is particularly noteworthy given the large number of candidates involved. The forest structure of fusion graphs, denoted as \textbf{FF}, plays a crucial role in this efficiency, successfully eliminating 95.48\%, 93.23\% and 86.62\% AIFs in cases (1), (2), and (3), respectively. Additionally, the $ G $-action criterion \textbf{RG} effectively selects representative fusion graphs without duplicate. This process rules out 95.49\%, 70.87\%, and 66.42\% duplicate forest fusion graphs in cases (1), (2), and (3), respectively. The associative positivity criterion \textbf{APC} significantly reduces the number of forest fusion graphs. The sieving rate is 98.08\%, 98.61\%, and 95.65\% respectively.  The sieving rate of forest/tensor product criterion \textbf{FTPC} is 100\% in cases (1) and (2), indicating that every forest fusion graph derived from subfactor planar algebras originates from a free product of exchange relation planar algebras.

Ultimately, the application of these various criteria results in a unique forest fusion graph remaining, demonstrating the efficiency of the sieving process. Furthermore, the computational time required for this process is remarkably small, as detailed in the table below.

\begin{table}[htbp]
	\centering
	\begin{tabular}{crrr}
		\toprule
		Criteria      & \# AIFs(case 1) & \# AIFs(case 2) & \# AIFs(case 3) \\
		\midrule
		              & $ 1048576 $     & $ 65536 $       & $ 1024 $        \\
		\textbf{FF}   & $ 47381 $       & $ 4435 $        & $ 137 $         \\
		\textbf{RG}   & $ 2137 $        & $ 1292 $        & $ 46 $          \\
		\textbf{APC}  & $ 41 $          & $ 18 $          & $ 2 $           \\
		\textbf{FTPC} & $ 0 $           & $ 0 $           & $ 1 $           \\
		\hline
		Time(seconds) & 1.059           & 0.149           & 0.004           \\
		\bottomrule
	\end{tabular}
	\caption{Sieving process for $ \dim \mathcal{P}_{2,\pm} = 5 $.}
	\label{table:5d}
\end{table}

This example illustrates that our classification scheme is highly efficient and practical.
While the computational complexity may pose challenges for larger numbers of generators due to the exponential growth of admissible indicator functions with respect to $ \dim \mathcal{P}_{2,+} $, our current scheme demonstrates a robust capability to handle the classification of 5-dimensional subfactorizable fusion bialgebras with exchange relations effectively.

If we relax the restriction of subfactor planar algebras, we can obtain an algebraic classification.
\begin{theorem}
	Suppose $ \mathcal{B} $ is a 5-dimensional fusion bialgebra with exchange relations. Then $ \mathcal{B} $ arises from one of the following planar algebras:
	\begin{enumerate}
		\item[(1)] $ \mathcal{P}^{\mathbb{Z}_5} $;
		\item[(2)] $ \mathcal{P}*\mathcal{S} $ for two exchange relation planar algebras $ \mathcal{P} $ and $ \mathcal{S} $ with $ 2 \le \dim \mathcal{P}_{2,\pm} \le 4 $ and $ \dim \mathcal{P}_{2,\pm}+\dim \mathcal{S}_{2,\pm}=6 $.
	\end{enumerate}
\end{theorem}

\begin{table}[ht]
	\centering
	\begin{tabular}{crrr}
		\toprule
		Criteria      & \# AIFs(case 1) & \# AIFs(case 2) & \# AIFs(case 3) \\
		\midrule
		              & $ 1048576 $     & $ 65536 $       & $ 1024 $        \\
		\textbf{FF}   & $ 47381 $       & $ 4435 $        & $ 137 $         \\
		\textbf{RG}   & $ 2137 $        & $ 1292 $        & $ 46 $          \\
		\textbf{CE}   & $ 41 $          & $ 32 $          & $ 5 $           \\
		\textbf{FTPC} & $ 0 $           & $ 0 $           & $ 1 $           \\
		\hline
		Time(seconds) & 49.051          & 30.021          & 1.052           \\
		\bottomrule
	\end{tabular}
	\caption{Sieving process for $ \dim \mathcal{P}_{2,\pm} = 5 $.}
	\label{table:5d_consistency}
\end{table}

\subsection{Quick proof of previous work}\label{prevwork}
Bisch, Jones, and the first author classified exchange relation planar algebras up to 4-dimension.
We show tables of classification process for 4-dimensional and 3-dimensional fusion bialgebras to give a quick proof of their results.

\begin{table}[htbp]
	\centering
	\begin{tabular}{crr}
		\toprule
		Criteria      & \# Graphs(case 1) & \# Graphs(case 2) \\
		\midrule
		              & $ 1024 $          & $ 64 $            \\
		\textbf{FF}   & $ 308 $           & $ 20 $            \\
		\textbf{RG}   & $ 64 $            & $ 20 $            \\
		\textbf{APC}  & $ 15 $            & $ 5 $             \\
		\textbf{FTPC} & $ 1 $             & $ 1 $             \\
		\hline
		Time(seconds) & 0.084             & 0.038             \\
		\bottomrule
	\end{tabular}
	\caption{Sieving process for $ \dim \mathcal{P}_{2,\pm} = 4 $.}
	\label{table:4d}
\end{table}

Table \ref{table:4d} shows the classification process for $ \mathcal{P}_{2,\pm} = 4 $. When the number of duals is 1 (case 2), only one forest fusion graph passes all criteria and all of its fusion graphs are 1-regular, so it originates from the group planar algebra $ \mathcal{P}^{\mathbb{Z}_4} $. When the number of duals is 0 (case 1), there are 1 remaining forest fusion graph. we demonstrate its fusion graphs of $ p_1, p_2, p_3 $.

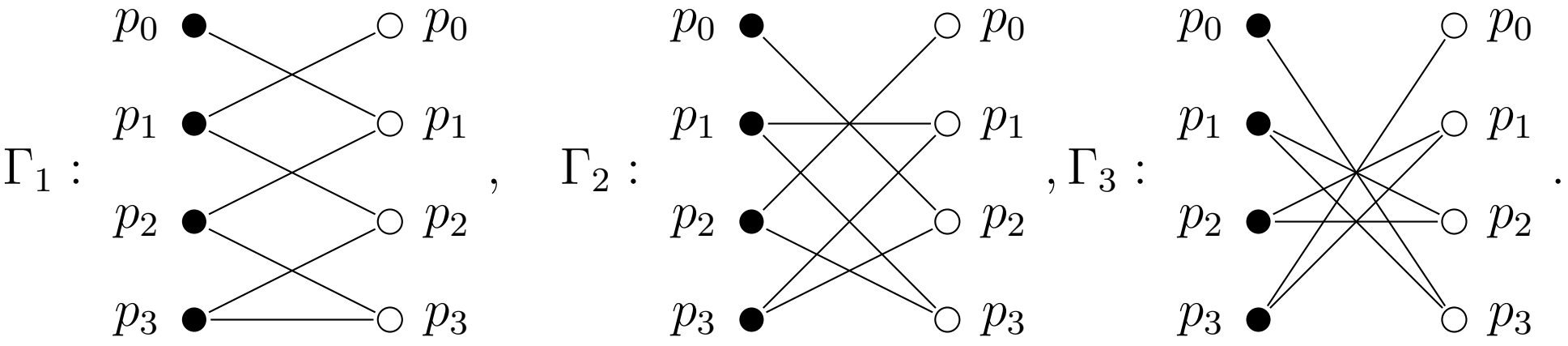
\begin{align}
	\Gamma_1:
	\begin{tikzpicture}[scale=0.8,baseline={([yshift=-0.5ex]current bounding box.center)}]
		\foreach \x in {0,1,2,3}{
				\node[circle, fill=black, inner sep=2pt, outer sep=1pt, label=left: $p_{\x}$] (A\x) at (0,-\x) {};
			}
		\foreach \y in {0,1,2,3}{
				\node[circle,draw, inner sep=2pt, outer sep=1pt, label=right: $p_{\y}$] (B\y) at (2,-\y) {};
			}
		\draw (A0) -- (B1);
		\draw (A1) -- (B0);
		\draw (A1) -- (B2);
		\draw (A2) -- (B1);
		\draw (A2) -- (B3);
		\draw (A3) -- (B2);
		\draw (A3) -- (B3);
	\end{tikzpicture},
	\quad
	\Gamma_2:
	\begin{tikzpicture}[scale=0.8,baseline={([yshift=-0.5ex]current bounding box.center)}]
		\foreach \x in {0,1,2,3}{
				\node[circle, fill=black, inner sep=2pt, outer sep=1pt, label=left: $p_{\x}$] (A\x) at (0,-\x) {};
			}
		\foreach \y in {0,1,2,3}{
				\node[circle,draw, inner sep=2pt, outer sep=1pt, label=right: $p_{\y}$] (B\y) at (2,-\y) {};
			}
		\draw (A0) -- (B2);
		\draw (A1) -- (B1);
		\draw (A1) -- (B3);
		\draw (A2) -- (B0);
		\draw (A2) -- (B3);
		\draw (A3) -- (B1);
		\draw (A3) -- (B2);
	\end{tikzpicture},
	\Gamma_3:
	\begin{tikzpicture}[scale=0.8,baseline={([yshift=-0.5ex]current bounding box.center)}]
		\foreach \x in {0,1,2,3}{
				\node[circle, fill=black, inner sep=2pt, outer sep=1pt, label=left: $p_{\x}$] (A\x) at (0,-\x) {};
			}
		\foreach \y in {0,1,2,3}{
				\node[circle,draw, inner sep=2pt, outer sep=1pt, label=right: $p_{\y}$] (B\y) at (2,-\y) {};
			}
		\draw (A0) -- (B3);
		\draw (A1) -- (B2);
		\draw (A1) -- (B3);
		\draw (A2) -- (B1);
		\draw (A2) -- (B2);
		\draw (A3) -- (B0);
		\draw (A3) -- (B1);
	\end{tikzpicture}.
\end{align}

We solve its structure equations and conclude that this fusion graph originates from the group-subgroup subfactor planar algebra $ \mathcal{P}^{\mathbb{Z}_2\subset \mathbb{Z}_7\rtimes \mathbb{Z}_2} $.

\begin{table}[htbp]
	\centering
	\begin{tabular}{crr}
		\toprule
		Criteria      & \# Graphs(case 1) & \# Graphs(case 2) \\
		\midrule
		              & $ 16 $            & $ 4 $             \\
		\textbf{FF}   & $ 10 $            & $ 2 $             \\
		\textbf{RG}   & $ 6 $             & $ 2 $             \\
		\textbf{APC}  & $ 5 $             & $ 1 $             \\
		\textbf{FTPC} & $ 1 $             & $ 1 $             \\
		\hline
		Time(seconds) & 0.01              & 0.006             \\
		\bottomrule
	\end{tabular}
	\caption{Sieving process for $ \dim \mathcal{P}_{2,\pm} = 3 $.}
	\label{table:3d}
\end{table}

Table \ref{table:3d} shows the sieving process for $ \mathcal{P}_{2,\pm} = 3 $. When the number of duals is 1 (case 2), the unique forest fusion graph originates from the group planar algebra $ \mathcal{P}^{\mathbb{Z}_3} $. When the number of duals is 0 (case 1), the fusion graphs of $ p_1 $ and $ p_2 $ of the remaining forest fusion graph are as follows.
\begin{align}
	\Gamma_1:
	\begin{tikzpicture}[scale=0.8,baseline={([yshift=-0.5ex]current bounding box.center)}]
		\foreach \x in {0,1,2}{
				\node[circle, fill=black, inner sep=2pt, outer sep=1pt, label=left: \x] (A\x) at (0,-\x) {};
			}
		\foreach \y in {0,1,2}{
				\node[circle,draw, inner sep=2pt, outer sep=1pt, label=right: \y] (B\y) at (2,-\y) {};
			}
		\draw (A0) -- (B1);
		\draw (A1) -- (B0);
		\draw (A1) -- (B2);
		\draw (A2) -- (B1);
		\draw (A2) -- (B2);
	\end{tikzpicture},
	\quad
	\Gamma_2:
	\begin{tikzpicture}[scale=0.8,baseline={([yshift=-0.5ex]current bounding box.center)}]
		\foreach \x in {0,1,2}{
				\node[circle, fill=black, inner sep=2pt, outer sep=1pt, label=left: \x] (A\x) at (0,-\x) {};
			}
		\foreach \y in {0,1,2}{
				\node[circle,draw, inner sep=2pt, outer sep=1pt, label=right: \y] (B\y) at (2,-\y) {};
			}
		\draw (A0) -- (B2);
		\draw (A1) -- (B1);
		\draw (A1) -- (B2);
		\draw (A2) -- (B0);
		\draw (A2) -- (B1);
	\end{tikzpicture}.
\end{align}
We solve its structure equations and conclude that it originates from $ \mathcal{P}^{\mathbb{Z}_2\subset \mathbb{Z}_5\rtimes \mathbb{Z}_2} $.

Note that exchange relation planar algebras of 2-dimensional 2-box space are precisely Temperley-Lieb-Jones planar algebras $ TL $ or $ \mathcal{P}^{\mathbb{Z}_2} $ in the reduced case. The Tensor Product construction gives planar algebras $ \mathcal{P}^{\mathbb{Z}_2}\otimes \mathcal{P}^{\mathbb{Z}_2} \cong \mathcal{P}^{\mathbb{Z}_2\oplus \mathbb{Z}_2} $ and $ \mathcal{P}^{\mathbb{Z}_2}\otimes TL $ in the 4-dimensional case. Thus we obtain the following theorems.

\begin{theorem}[\cite{Bisch2000Singly,Bisch2003Singly}]\label{expa3d}
	Suppose $ \mathcal{P} $ is an exchange relation planar algebra with $ \dim \mathcal{P}_2=3 $. Then $ \mathcal{P} $ is one of the following: $ (1) \mathcal{P}^{\mathbb{Z}_3} $; $ (2) TL*TL $; $ (3) \mathcal{P}^{\mathbb{Z}_2\subset \mathbb{Z}_5\rtimes \mathbb{Z}_2} $.
\end{theorem}

\begin{theorem}[\cite{Liu2016Exchange}]\label{expa4d}
	Suppose $ \mathcal{P} $ is an exchange relation planar algebra with $ \dim \mathcal{P}_2=4 $. Then $ \mathcal{P} $ is one of the following:
	\begin{enumerate}
		\item[(1)] $ \mathcal{P}^{\mathbb{Z}_4} $, or $ \mathcal{P}^{\mathbb{Z}_2\oplus \mathbb{Z}_2} $;
		\item[(2)] $ \mathcal{A}*TL $, or $ TL*\mathcal{A} $, for an exchange relation planar algebra $ \mathcal{A} $ with $ \dim \mathcal{A}_2=3 $;
		\item[(3)] $ \mathcal{P}^{\mathbb{Z}_2}\otimes TL $;
		\item[(4)] $ \mathcal{P}^{\mathbb{Z}_2\subset \mathbb{Z}_7\rtimes \mathbb{Z}_2} $.
	\end{enumerate}
\end{theorem}

\section{New subfactors from rank 6 fusion bialgebras}\label{section:new_subfactors_from_rank6}
For $n=6$, there are 6 forest types which are neither groups, nor tensor or free products. They include
\begin{itemize}
	\item a self-dual planar algebra with index $-2$;
	\item a self-dual one with index $10$;
	\item a dual pair with index $8$;
	\item a dual pair of one-parameter families.
\end{itemize}
Fusion bialgebras in the latter three cases can be realized by subfactors.
The first unitary solution in the one-parameter family has index $6+2\sqrt{5}$ and it produces a new infinite depth subfactor. 
The dual pair with index $8$ arises as a degenerate case of the dual pair of one-parameter families.  
Finally, although the origin of the self-dual case with index $10$ was initially unknown, it was resolved via a specialized approach, ultimately proving to arise from a group-subgroup planar algebra.

\subsection{The infinite depth one-parameter family}

In this subsection, we prove the unitarity of the exchange relation fusion bialgebra $\mathcal{B}$ associated with the one-parameter family of planar algebras $\mathcal{P}$.
We show that $\mathcal{P}$ is semisimple over the field of rational functions $\mathbb{C}(\delta)$, where $\delta$ is the parameter, classify all minimal projections, and compute their trace formulas. To establish unitarity, we pass to a semisimple quotient and show that the trace of every minimal projection is positive for suitable choices of the parameter.

The fusion matrices of the basis $ B = \{p_0,p_1,p_2,p_3,p_4,p_5\} $ are:
\begin{equation}\label{eq:fusion_matrix_bbtree}
\begin{aligned}
	N_{0} &= \begin{pmatrix}
  1 & 0 & 0 & 0 & 0 & 0 \\
  0 & 1 & 0 & 0 & 0 & 0 \\
  0 & 0 & 1 & 0 & 0 & 0 \\
  0 & 0 & 0 & 1 & 0 & 0 \\
  0 & 0 & 0 & 0 & 1 & 0 \\
  0 & 0 & 0 & 0 & 0 & 1
\end{pmatrix}, &
N_{1} &= \begin{pmatrix}
  0 & 0 & 1 & 0 & 0 & 0 \\
  1 & 0 & 0 & 0 & 0 & 0 \\
  0 & 0 & 0 & 0 & 0 & 1 \\
  0 & 0 & 0 & 0 & 1 & 0 \\
  0 & 0 & 0 & 1 & 0 & 0 \\
  0 & 1 & 0 & 0 & 0 & 0
\end{pmatrix}, \\[1ex]
N_{2} &= \begin{pmatrix}
  0 & 1 & 0 & 0 & 0 & 0 \\
  0 & 0 & 0 & 0 & 0 & 1 \\
  1 & 0 & 0 & 0 & 0 & 0 \\
  0 & 0 & 0 & 0 & 1 & 0 \\
  0 & 0 & 0 & 1 & 0 & 0 \\
  0 & 0 & 1 & 0 & 0 & 0
\end{pmatrix}, &
N_{3} &= \begin{pmatrix}
  0 & 0 & 0 & d_{3} & 0 & 0 \\
  0 & 0 & 0 & 0 & d_{3} & 0 \\
  0 & 0 & 0 & 0 & d_{3} & 0 \\
  1 & 0 & 0 & d_{3} -2 & 0 & 1 \\
  0 & 1 & 1 & 0 & d_{3} -2 & 0 \\
  0 & 0 & 0 & d_{3} & 0 & 0
\end{pmatrix}, \\[1ex]
N_{4} &= \begin{pmatrix}
  0 & 0 & 0 & 0 & d_{3} & 0 \\
  0 & 0 & 0 & d_{3} & 0 & 0 \\
  0 & 0 & 0 & d_{3} & 0 & 0 \\
  0 & 1 & 1 & 0 & d_{3} -2 & 0 \\
  1 & 0 & 0 & d_{3} -2 & 0 & 1 \\
  0 & 0 & 0 & 0 & d_{3} & 0
\end{pmatrix}, &
N_{5} &= \begin{pmatrix}
  0 & 0 & 0 & 0 & 0 & 1 \\
  0 & 0 & 1 & 0 & 0 & 0 \\
  0 & 1 & 0 & 0 & 0 & 0 \\
  0 & 0 & 0 & 1 & 0 & 0 \\
  0 & 0 & 0 & 0 & 1 & 0 \\
  1 & 0 & 0 & 0 & 0 & 0
\end{pmatrix}.
\end{aligned}
\end{equation}
Here $ d_3 $ is the quantum dimension of $ p_3 $. Other quantum dimensions are $ d_0 = d_1 = d_2 = d_5 = 1 $, $ d_4 = d_3 $. Hence, the Jones index $ \delta^2 = 2d_3 + 4 $. In order that $ \mathcal{B} $ can be subfactorized, $ d_3 > 2 $ is a direct consequence. 

Let $ \{q_0, q_1, q_2, q_3, q_4, q_5\} $ be the basis of the dual fusion bialgebra.
By definition, the Fourier transform \[ \mathscr{F}(p_j) = \sum_{i=0}^{5}s_{ij}q_i, \quad 0\le j \le 5. \]
The simultaneous diagonalization of the fusion matrices in Eq.~\eqref{eq:fusion_matrix_bbtree} leads to the matrix of the Fourier transform:
\begin{align}
	S = \begin{pmatrix}
	1 & 1 & 1 & d_3 & d_3 & 1 \\
	1 & -1 & -1 & d_3 & -d_3 & 1 \\
	1 & 1 & 1 & -2 & -2 & 1 \\
	1 & -1 & -1 & -2 & 2 & 1 \\
	1 & -i & i & 0 & 0 & -1 \\
	1 & i & -i & 0 & 0 & -1
\end{pmatrix}.
\end{align}
Its inverse is
\begin{align}
	S^{-1} = \frac{1}{2(d_3+2)}\begin{pmatrix}
 1 & 1 & \frac{d_3}{2} & \frac{d_3}{2} & \frac{d_3+2}{2} & \frac{d_3+2}{2} \\
 1 & -1 & \frac{d_3}{2} & -\frac{d_3}{2} & \frac{i(d_3+2)}{2} & -\frac{i(d_3+2)}{2} \\
 1 & -1 & \frac{d_3}{2} & -\frac{d_3}{2} & -\frac{i(d_3+2)}{2} & \frac{i(d_3+2)}{2} \\
 1 & 1 & -1 & -1 & 0 & 0 \\
 1 & -1 & -1 & 1 & 0 & 0 \\
 1 & 1 & \frac{d_3}{2} & \frac{d_3}{2} & -\frac{d_3+2}{2} & -\frac{d_3+2}{2}
\end{pmatrix}
\end{align}
From the $ S^{-1} $ matrix, we obtain that $ q_0, q_1, q_2, q_3 $ are self-dual and $ \overline{q_4} = q_5 $.

The exchange relations concerning $ p_3, p_4 $ are:
\begin{align}
	E_1(3,0) &= E_3(0,3), \\
E_1(3,1) &= E_3(1,4), \\
E_1(3,2) &= E_3(2,4), \\
E_1(3,3) &= E_2(3,0) + E_2(3,3) + E_2(3,5) - E_3(0,3) - E_3(5,3),  \\
E_1(3,4) &= E_2(3,1) + E_2(3,2) + E_2(3,4) - E_3(1,4) - E_3(2,4), \\
E_1(3,5) &= E_3(5,3).
\end{align}
\begin{align}
	E_1(4,0) &= E_3(0,4) \\
E_1(4,1) &= E_3(1,3) \\
E_1(4,2) &= E_3(2,3) \\
E_1(4,3) &= E_2(4,1) + E_2(4,2) + E_2(4,4) - E_3(0,4) - E_3(5,4) \\
E_1(4,4) &= E_2(4,0) + E_2(4,3) + E_2(4,5) - E_3(1,3) - E_3(2,3)  \\
E_1(4,5) &= E_3(5,4)
\end{align}

First, we introduce the 3-box diagrams $\widetilde{E}_1(p,q)$ and $\widetilde{E}_3(q,p)$ for $p \in \mathcal{P}_{2,+}$ and $q \in \mathcal{P}_{2,-}$:
\begin{align}
	\widetilde{E}_1(p,q) := 
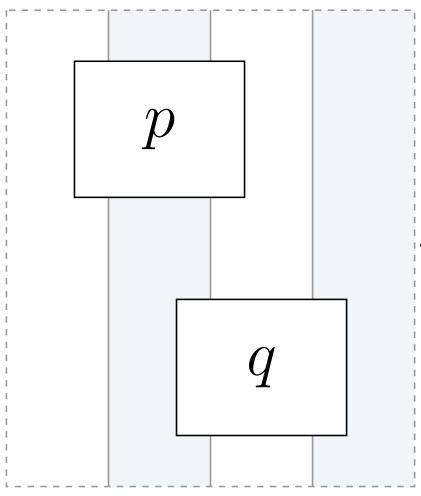
\begin{tikzpicture}[pa diagram
  ,paUnit=0.015cm
]
  \path[use as bounding box] (0,0) rectangle (120,140);
  \begin{scope}
    \clip (0,0) rectangle (120,140);
    \paBackground{120}{140}{30}{3}{0}{0}{4}
    \paBox{20}{15}{50}{40}{p}{0}{1}{1}
    \paBox{50}{85}{50}{40}{q}{0}{1}{1}
  \end{scope}
  \paBorder{120}{140}
\end{tikzpicture}, \quad 
\widetilde{E}_3(q,p) := 
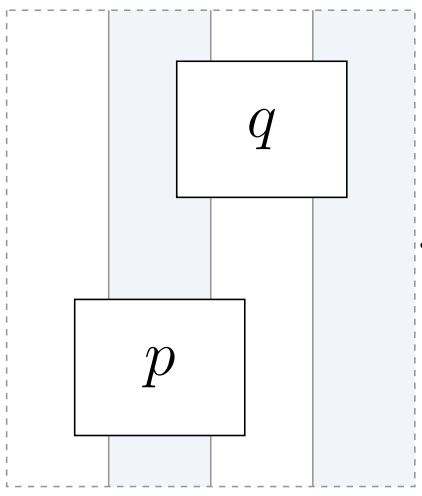
\begin{tikzpicture}[pa diagram
  ,paUnit=0.015cm
]
  \path[use as bounding box] (0,0) rectangle (120,140);
  \begin{scope}
    \clip (0,0) rectangle (120,140);
    \paBackground{120}{140}{30}{3}{0}{0}{4}
    \paBox{20}{85}{50}{40}{p}{0}{1}{1}
    \paBox{50}{15}{50}{40}{q}{0}{1}{1}
  \end{scope}
  \paBorder{120}{140}
\end{tikzpicture}.
\end{align}
For any integer $n \ge 3$, we define the $n$-box diagram $D_n(\mathbf{X}; \mathbf{Y})$ by
\begin{align}
	D_n(\mathbf{X}; \mathbf{Y}) :=\begin{cases}
		\begin{tikzpicture}[pa diagram
  ,paUnit=0.018cm
]
  \path[use as bounding box] (0,0) rectangle (240,140);
  \begin{scope}
    \clip (0,0) rectangle (240,140);
    \paBackground{240}{140}{30}{7}{0}{0}{8}
    \paBox{20}{15}{50}{40}{x_1}{0}{1}{1}
    \paBox{50}{85}{50}{40}{y_1}{0}{1}{1}
    \paBox{80}{15}{50}{40}{x_2}{0}{1}{1}
    \paBox{140}{15}{50}{40}{x_{\frac{n-1}{2}}}{0}{1}{1}
    \paBox{170}{85}{50}{40}{y_{\frac{n-1}{2}}}{0}{1}{1}
  \end{scope}
	\node at (135, 80) {$ ... $};
  \paBorder{240}{140}
\end{tikzpicture}, & \text{ if } n \text{ is odd,} \\
\\
	\begin{tikzpicture}[pa diagram
  ,paUnit=0.018cm
]
  \path[use as bounding box] (0,0) rectangle (270,140);
  \begin{scope}
    \clip (0,0) rectangle (270,140);
    \paBackground{270}{140}{30}{8}{0}{0}{9}
    \paBox{80}{15}{50}{40}{x_2}{0}{1}{1}
    \paBox{110}{85}{50}{40}{y_2}{0}{1}{1}
    \paBox{170}{85}{50}{40}{y_{\frac{n-2}{2}}}{0}{1}{1}
    \paBox{200}{15}{50}{40}{x_{\frac{n}{2}}}{0}{1}{1}
    \paBox{20}{15}{50}{40}{x_1}{0}{1}{1}
    \paBox{50}{85}{50}{40}{y_1}{0}{1}{1}
  \end{scope}
	\node at (165, 60) {$ ... $};
  \paBorder{270}{140}
\end{tikzpicture}, & \text{ if } n \text{ is even,} 
	\end{cases} 
\end{align}
where $\mathbf{X} = (x_1, \ldots, x_k) \in \mathcal{P}_{2,+}^k$ and $\mathbf{Y} = (y_1, \ldots, y_m) \in \mathcal{P}_{2,-}^m$. The dimensions are specified by $(k, m) = (\frac{n-1}{2}, \frac{n-1}{2})$ for odd $n$, and $(k, m) = (\frac{n}{2}, \frac{n-2}{2})$ for even $n$.

\begin{lemma}\label{lem:extend_exchange_relations}
		The following identities hold:
		\begin{align}
			\widetilde{E}_1(p_3, q_0-q_1+q_2-q_3) &= \widetilde{E}_3(q_0-q_1+q_2-q_3, p_4), \\
			\widetilde{E}_1(p_3, q_0+q_1+q_2+q_3) &= \widetilde{E}_3(q_0+q_1+q_2+q_3, p_3), \\
			\widetilde{E}_1(p_3, q_4-q_5) &= \widetilde{E}_3(q_4-q_5, p_4), \\
			\widetilde{E}_1(p_3, q_4+q_5) &= \widetilde{E}_3(q_4+q_5, p_3), \\
			\widetilde{E}_1(p_4, q_0-q_1+q_2-q_3) &= \widetilde{E}_3(q_0-q_1+q_2-q_3, p_3), \\
			\widetilde{E}_1(p_4, q_0+q_1+q_2+q_3) &= \widetilde{E}_3(q_0+q_1+q_2+q_3, p_4), \\
			\widetilde{E}_1(p_4, q_4-q_5) &= \widetilde{E}_3(q_4-q_5, p_3), \\
			\widetilde{E}_1(p_4, q_4+q_5) &= \widetilde{E}_3(q_4+q_5, p_4).
		\end{align}
\end{lemma}
\begin{proof}
		The identities follow from a direct calculation. We prove the first four identities, and the remaining four identities can be proved in a similar manner.
		\begin{align*}
			\widetilde{E}_1(p_3,q_0-q_1+q_2-q_3) &= \frac{\delta}{2}E_1(p_3, p_1+p_2) \\
			 &= \frac{\delta}{2}E_3(p_1+p_2, p_4) \\
			 &= \widetilde{E}_3(q_0-q_1+q_2-q_3, p_4).
		\end{align*}
		\begin{align*}
			\widetilde{E}_1(p_3,q_0+q_1+q_2+q_3) &= \frac{\delta}{2}E_1(p_3, p_0+p_5) \\
			 &= \frac{\delta}{2}E_3(p_0+p_5, p_3) \\
			 &= \widetilde{E}_3(q_0+q_1+q_2+q_3, p_3).
		\end{align*}
		\begin{align*}
			\widetilde{E}_1(p_3, q_4-q_5) &= \frac{i\delta}{2}E_1(p_3, p_1 - p_2) \\
			&= \frac{i\delta}{2}E_3(p_1 - p_2, p_4) \\
			&= \widetilde{E}_3(q_4-q_5, p_4).
		\end{align*}
		\begin{align*}
			\widetilde{E}_1(p_3, q_4+q_5) &= \frac{\delta}{2}E_1(p_3, p_0 - p_5) \\
			&= \frac{\delta}{2}E_3(p_0 - p_5, p_3) \\
			&= \widetilde{E}_3(q_4+q_5, p_3).
		\end{align*}
\end{proof}

\begin{lemma}
		The following identities hold:
		\begin{align}
			\widetilde{E}_1(p_3, q_0-q_1+q_2-q_3)^{*}\widetilde{E}_1(p_3, q_0-q_1+q_2-q_3) &= \widetilde{E}_1(p_3, q_0+q_1+q_2+q_3), \\
			\widetilde{E}_1(p_3, q_0-q_1+q_2-q_3)\widetilde{E}_1(p_3, q_0-q_1+q_2-q_3)^{*} &= \widetilde{E}_1(p_4, q_0+q_1+q_2+q_3), \\
			\widetilde{E}_1(p_3, q_4-q_5)^{*}\widetilde{E}_1(p_3, q_4-q_5) &= \widetilde{E}_1(p_3, q_4+q_5), \\
			\widetilde{E}_1(p_3, q_4-q_5)\widetilde{E}_1(p_3, q_4-q_5)^{*} &= \widetilde{E}_1(p_4, q_4+q_5).
		\end{align}
\end{lemma}
\begin{proof}
		It follows from Lem.~\ref{lem:extend_exchange_relations}.
\end{proof}

For convenience, let $\mathcal{C} = \{p_3, p_4\}$, $\mathcal{D} = \{q_0+q_1+q_2+q_3, q_4+q_5\}$, and $\mathcal{E} = \{q_0-q_1+q_2-q_3, q_4-q_5\}$.

\begin{lemma}\label{lem:equivalence_class_projections}
  Let $n \ge 3$ be an integer.
  \begin{enumerate}[label = (\arabic*)]
    \item \textbf{Odd $n$ case:} For any $\mathbf{X}_1, \mathbf{X}_2 \in \mathcal{C}^{\frac{n-1}{2}}$ and $\mathbf{Y} \in \mathcal{D}^{\frac{n-1}{2}}$, the projections $D_n(\mathbf{X}_1; \mathbf{Y})$ and $D_n(\mathbf{X}_2; \mathbf{Y})$ are equivalent, with the equivalence implemented by a partial isometry $ D_n(\mathbf{X}_1; \mathbf{Z}) $ for some $ \mathbf{Z}\in (\mathcal{D}\cup \mathcal{E})^{\frac{n-1}{2}} $.
    \item \textbf{Even $n$ case:} For any $\mathbf{X}_1, \mathbf{X}_2 \in \mathcal{C}^{\frac{n}{2}}$ and $\mathbf{Y} \in \mathcal{D}^{\frac{n-2}{2}}$, if the occurrences of $p_3$ in $\mathbf{X}_1$ and those in $\mathbf{X}_2$ have the same parity, then $D_n(\mathbf{X}_1; \mathbf{Y})$ and $D_n(\mathbf{X}_2; \mathbf{Y})$ are equivalent, with the equivalence implemented by a partial isometry $ D_n(\mathbf{X}_1; \mathbf{Z}) $ for some $ \mathbf{Z}\in (\mathcal{D}\cup \mathcal{E})^{\frac{n-2}{2}} $.
  \end{enumerate}
\end{lemma}
\begin{proof}
  Set $k = \frac{n-1}{2}$ and $m = \frac{n-1}{2}$ for odd $n$, and $k = \frac{n}{2}$ and $m = \frac{n-2}{2}$ for even $n$. Let $\mathbf{X}_1 = (x_1, \ldots, x_k) \in \mathcal{C}^k$ and $\mathbf{Y} = (y_1, \ldots, y_m) \in \mathcal{D}^m$. By Lemma~\ref{lem:extend_exchange_relations}, $D_n(\mathbf{X}_1; \mathbf{Y})$ is a projection.

  Note that 
	\begin{align*}
		(q_0-q_1+q_2-q_3)^2 &= q_0+q_1+q_2+q_3, \\
		(q_4-q_5)^2 &= q_4+q_5.
	\end{align*}
	We consider all configurations $\mathbf{Z} = (z_1, \ldots, z_m) \in (\mathcal{D} \cup \mathcal{E})^m$ satisfying $z_j^2 = y_j$ for $1 \le j \le m$. There are $2^m$ such choices of $\mathbf{Z}$, and each associated operator satisfies
  \[
    D_n(\mathbf{X}_1; \mathbf{Z})^* D_n(\mathbf{X}_1; \mathbf{Z}) = D_n(\mathbf{X}_1; \mathbf{Y}).
  \]

  Next, consider the operator product $D_n(\mathbf{X}_1; \mathbf{Z}) D_n(\mathbf{X}_1; \mathbf{Z})^*$, which forms a concatenated diagram (as illustrated in Figure~\ref{fig:diagram_move}). 
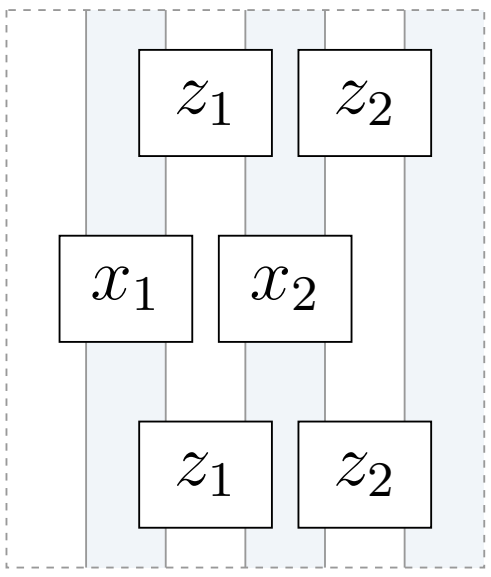
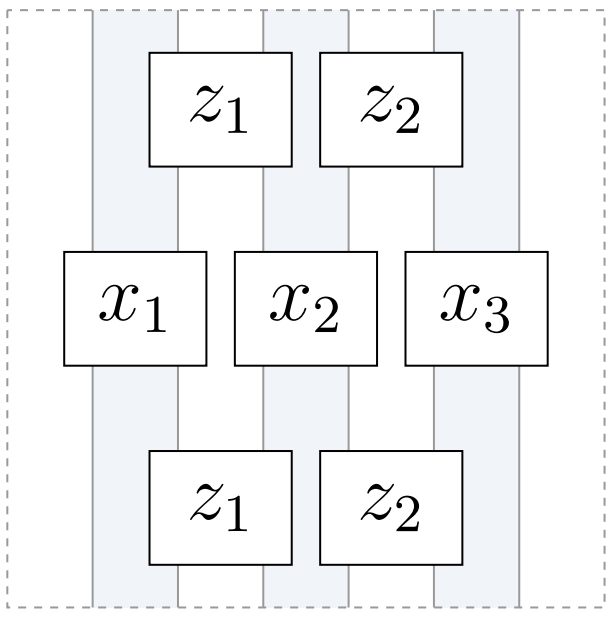
\begin{figure}[ht]
	\centering
	\captionsetup[subfloat]{farskip=4pt,captionskip=2pt}
	\begin{minipage}[c]{0.20\textwidth}
		\centering
		\subfloat[{\small Odd $ n $ case}\label{fig:pa_sub1}]{%
			\resizebox{\linewidth}{!}{%
				\begin{tikzpicture}[pa diagram
				]
					\path[use as bounding box] (0,0) rectangle (180,210);
					\begin{scope}
						\clip (0,0) rectangle (180,210);
						\paBackground{180}{210}{30}{5}{0}{0}{6}
						\paBox{20}{85}{50}{40}{x_1}{0}{1}{1}
						\paBox{50}{155}{50}{40}{z_1}{0}{1}{1}
						\paBox{50}{15}{50}{40}{z_1}{0}{1}{1}
						\paBox{80}{85}{50}{40}{x_2}{0}{1}{1}
						\paBox{110}{15}{50}{40}{z_2}{0}{1}{1}
						\paBox{110}{155}{50}{40}{z_2}{0}{1}{1}
					\end{scope}
					\paBorder{180}{210}
				\end{tikzpicture}%
			}%
		}%
	\end{minipage}%
	\hspace{0.08\textwidth}%
	\begin{minipage}[c]{0.25\textwidth}
		\centering
		\subfloat[{\small Even $ n $ case}\label{fig:pa_sub2}]{%
			\resizebox{\linewidth}{!}{%
				\begin{tikzpicture}[pa diagram
				]
					\path[use as bounding box] (0,0) rectangle (210,210);
					\begin{scope}
						\clip (0,0) rectangle (210,210);
						\paBackground{210}{210}{30}{6}{0}{0}{7}
						\paBox{20}{85}{50}{40}{x_1}{0}{1}{1}
						\paBox{50}{155}{50}{40}{z_1}{0}{1}{1}
						\paBox{50}{15}{50}{40}{z_1}{0}{1}{1}
						\paBox{80}{85}{50}{40}{x_2}{0}{1}{1}
						\paBox{110}{15}{50}{40}{z_2}{0}{1}{1}
						\paBox{110}{155}{50}{40}{z_2}{0}{1}{1}
						\paBox{140}{85}{50}{40}{x_3}{0}{1}{1}
					\end{scope}
					\paBorder{210}{210}
				\end{tikzpicture}%
			}%
		}%
	\end{minipage}
	\caption{The action of a product of $ \mathbb{Z}_2 $}
	\label{fig:diagram_move}
\end{figure}

	By Lemma~\ref{lem:extend_exchange_relations}, as each $z_j$ is moved across its adjacent 2-boxes from top to bottom, it swaps $p_3$ and $p_4$ whenever $z_j \in \mathcal{E}$ (i.e., $z_j \neq y_j$), while leaving them unchanged if $z_j \in \mathcal{D}$ (i.e., $z_j = y_j$). 
	After all $z_j$ pass through and simplify via $z_j^2 = y_j$, this transformation yields a projection of the form $D_n(\mathbf{X}_2; \mathbf{Y})$ for some $\mathbf{X}_2 \in \mathcal{C}^k$.

  This process defines a natural group action of $\mathbb{Z}_2^m$ on $\mathcal{C}^k$. Since only the identity choice $\mathbf{Z} = \mathbf{Y}$ acts trivially on $\mathbf{X}_1$, the stabilizer of $\mathbf{X}_1$ is trivial. Thus, by the orbit-stabilizer theorem, every orbit has size $2^m$.

\begin{enumerate}[label = (\arabic*)]
  \item \textbf{Even $n$ case ($m = k - 1$):} Here, each $z_j$ ($1 \le j \le k-1$) acts on the pair of adjacent 2-boxes $(x_j, x_{j+1})$ by simultaneously swapping $p_3$ and $p_4$. 
	This operation changes the number of $p_3$ occurrences by $0$ or $\pm 2$, thereby preserving the parity of $p_3$ occurrences in $\mathbf{X}_1$. 
	Since each orbit has size $2^{k-1}$ and $|\mathcal{C}^k| = 2^k$, there exist exactly two orbits, uniquely distinguished by the parity of $p_3$ occurrences. 
	Hence, $D_n(\mathbf{X}_1; \mathbf{Y}) \sim D_n(\mathbf{X}_2; \mathbf{Y})$ holds via a partial isometry $D_n(\mathbf{X}_1; \mathbf{Z})$ if and only if the number of $p_3$ occurrences in $\mathbf{X}_1$ and that in $\mathbf{X}_2$ have the same parity.

  \item \textbf{Odd $n$ case ($m = k$):} In addition to the pair actions of $z_1, \ldots, z_{k-1}$ described above, $z_k$ acts solely on the boundary 2-box $x_k$, swapping its state between $p_3$ and $p_4$. 
	This extra action changes the number of $p_3$ occurrences by $\pm 1$, thus flipping its parity and merging the two parity orbits into a single one. 
	Since each orbit has size $2^k$ and $|\mathcal{C}^k| = 2^k$, the action is transitive. 
	Consequently, all projections $D_n(\mathbf{X}_1; \mathbf{Y})$ and $D_n(\mathbf{X}_2; \mathbf{Y})$ are equivalent via a partial isometry $D_n(\mathbf{X}_1; \mathbf{Z})$.
\end{enumerate}
\end{proof}

Suppose $ \mathcal{P}_n $ is semisimple and the Markov trace on $ \mathcal{P}_n $ is non-degenerate. Let $\mathcal{I}_n$ be the basic construction ideal of $\mathcal{P}_n$, and let $\mathcal{P}_n/\mathcal{I}_n$ be its orthogonal complement in $\mathcal{P}_n$, so that $\mathcal{P}_n = \mathcal{I}_n \oplus (\mathcal{P}_n/\mathcal{I}_n)$. 
Let $f_n$ denote the support projection of $\mathcal{P}_n/\mathcal{I}_n$. 
Then $f_n$ is a central projection in $\mathcal{P}_n$, and $f_{n+1}$ is a subprojection of $f_n$ in $ \mathcal{P}_{n+1} $.

Since the projections $D_n(\mathbf{X}; \mathbf{Y}) \in \mathcal{P}_n$ corresponding to admissible choices of $\mathbf{X}$ (for a fixed $\mathbf{Y}$) are equivalent, their truncations by $f_n$ are also equivalent. Furthermore, $D_n(\mathbf{X}; \mathbf{Y})$ contains two orthogonal subprojections in $\mathcal{P}_{n+1}$ obtained by extending the configuration at the rightmost position:
\begin{itemize}
  \item \textbf{Odd $n$ case:} $D_n(\mathbf{\widetilde{X}}; \mathbf{Y})$, where $\mathbf{\widetilde{X}} = (\mathbf{X}, x_{\frac{n+1}{2}})$ with $x_{\frac{n+1}{2}} \in \mathcal{C}$;
  \item \textbf{Even $n$ case:} $D_n(\mathbf{X}; \mathbf{\widetilde{Y}})$, where $\mathbf{\widetilde{Y}} = (\mathbf{Y}, y_{\frac{n}{2}})$ with $y_{\frac{n}{2}} \in \mathcal{D}$.
\end{itemize}
Consequently, we have the following relations:
\begin{align*}
  f_n D_n(\mathbf{X};\mathbf{Y}) f_{n+1} D_{n+1}(\mathbf{\widetilde{X}}; \mathbf{Y}) &= f_{n+1} D_{n+1}(\mathbf{\widetilde{X}}; \mathbf{Y}), \quad \text{if } n \text{ is odd,} \\
  f_n D_n(\mathbf{X};\mathbf{Y}) f_{n+1} D_{n+1}(\mathbf{X}; \mathbf{\widetilde{Y}}) &= f_{n+1} D_{n+1}(\mathbf{X}; \mathbf{\widetilde{Y}}), \quad \text{if } n \text{ is even.}
\end{align*}

\begin{lemma}\label{lem:dim_bound_subfactor}
		$ \dim \mathcal{P}_n/\mathcal{I}_n \le \begin{cases}
			2^{\frac{3n-3}{2}}, & n \ \text{odd} \\
			2^{\frac{3n-4}{2}}, & n \ \text{even}
		\end{cases} $ for $ n \ge 3 $.
\end{lemma}
\begin{proof}
	By the exchange relations, $ \widetilde{E}_1 $-vectors are linearly spanned by $ \widetilde{E}_3 $-vectors in $ \mathcal{P}_3/\mathcal{I}_3 $, and vice versa.
	Since exchange relation planar algebras are generated by 2-boxes, the diagrams below (Fig.~\ref{fig:generator_PmodIn}), with each 2-box being a minimal projection, form a set of generators in $ \mathcal{P}_n/\mathcal{I}_n $. 
	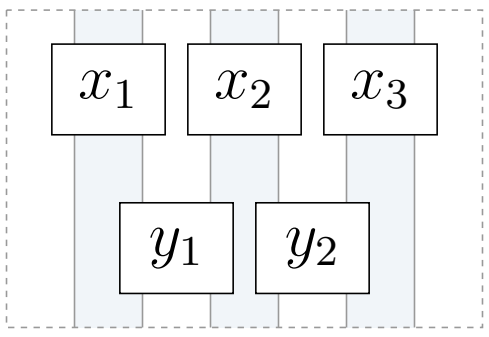
\begin{figure}[H]
		\centering
		\begin{tikzpicture}[pa diagram
]
  \path[use as bounding box] (0,0) rectangle (210,140);
  \begin{scope}
    \clip (0,0) rectangle (210,140);
    \paBackground{210}{140}{30}{6}{0}{0}{7}
    \paBox{20}{15}{50}{40}{x_1}{0}{1}{1}
    \paBox{50}{85}{50}{40}{y_1}{0}{1}{1}
    \paBox{80}{15}{50}{40}{x_2}{0}{1}{1}
    \paBox{110}{85}{50}{40}{y_2}{0}{1}{1}
    \paBox{140}{15}{50}{40}{x_3}{0}{1}{1}
  \end{scope}
  \paBorder{210}{140}
\end{tikzpicture}
		\caption{The generators of $ \mathcal{P}_n/\mathcal{I}_n $}
		\label{fig:generator_PmodIn}
	\end{figure}
	Moreover, if a minimal projection $p \in \mathcal{P}_{2,+}$ (resp. $q \in \mathcal{P}_{2,-}$) satisfies $d(p) = 1$ (resp. $d(q) = 1$), then any diagram containing $p$ (resp. $q$) belongs to the ideal $\mathcal{I}_n$. 
	Hence, a 2-box in $ \mathcal{P}_{2,+} $ has two choices: $ p_3 $ and $ p_4 $, while a 2-box in $ \mathcal{P}_{2,-} $ has four choices: $ q_2, q_3, q_4, q_5 $. 
	The diagram has $ \frac{n-1}{2} $ 2-boxes in $ \mathcal{P}_{2,+} $ and $ \frac{n-1}{2} $ 2-boxes in $ \mathcal{P}_{2,-} $ for an odd $ n $. The diagram has $ \frac{n}{2} $ 2-boxes in $ \mathcal{P}_{2,+} $ and $ \frac{n-2}{2} $ 2-boxes in $ \mathcal{P}_{2,-} $ for an even $ n $. 
	It follows that
	\begin{align*}
		\dim \mathcal{P}_n/\mathcal{I}_n &\le 2^{\frac{n-1}{2}} 4^{\frac{n-1}{2}} = 2^{\frac{3n-3}{2}}, \quad n \text{ odd}, \\
		\dim \mathcal{P}_n/\mathcal{I}_n &\le 2^{\frac{n}{2}} 4^{\frac{n-2}{2}} = 2^{\frac{3n-4}{2}}, \quad n \text{ even}.
	\end{align*}
\end{proof}

\begin{theorem}\label{thm:generic_butterfly}
		Let $ \delta $ be a generic parameter. Then the planar algebra $ \mathcal{P} $ over the field $ \mathbb{C}(\delta) $ is semisimple and the principal graph is:
		\begin{figure}[H]
		\centering
		\begin{tikzpicture}
				\node[dot] (A-1) at (-1,-1) {};
				\node[dot] (A-2) at (-1,-2) {};
				\node[dot] (A-3) at (-1,1) {};
				\node (AS) at (-1,0) {$ \ast $};
				\node[dot] (A0) at (0,0) {};
				\draw (A0) -- (AS);
				\draw (A0) -- (A-1);
				\draw (A0) -- (A-2);
				\draw (A0) -- (A-3);
		\ApplyButterflyOperator{A}{0}{60}{1.5}{1}{B}
		\ApplyButterflyOperator{B}{1}{35}{1}{1}{C}
		\ApplyButterflyOperator{C}{3}{20}{1}{1}{D}
		\foreach \i in {0,...,7} {
			\node at ($ (D\i) + (0.5,0) $) {$ \dots $};
		}
		\end{tikzpicture}
		\caption{The butterfly binary tree}
		\label{fig: generic_parameter_bbtree}
	\end{figure}
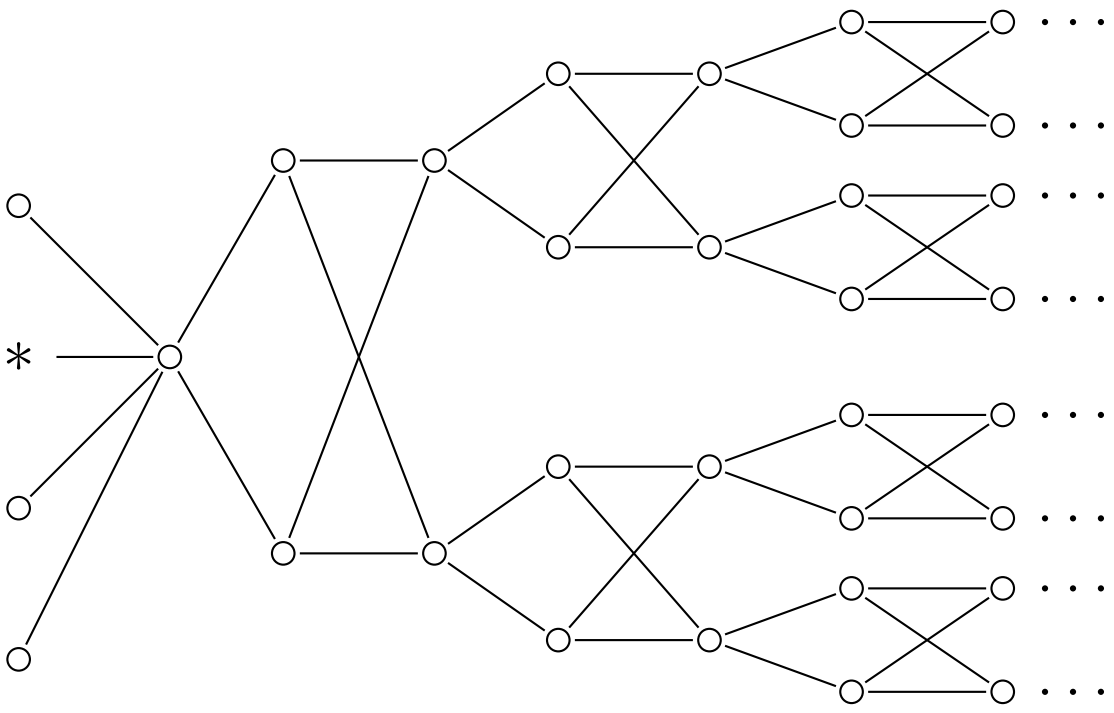
	Let $T_n$ be a minimal projection corresponding to a vertex at depth $n$ in the principal graph.
Suppose $T_{n-2}$ is connected to $T_{n-1}$, and $T_{n-1}$ is connected to $T_n$.
For $n \ge 4$ even, the trace formula is given by
\begin{align}
	\operatorname{tr}(T_n) = \frac{\delta}{2}\operatorname{tr}(T_{n-1}) - \operatorname{tr}(T_{n-2}),
\end{align}
whereas for $n \ge 3$ odd, we have
\begin{align}
	\operatorname{tr}(T_n^{+}) &= \frac{\delta}{2}\operatorname{tr}(T_{n-1}), \\
	\operatorname{tr}(T_n^{-}) &= \frac{\delta}{2}\operatorname{tr}(T_{n-1}) - \operatorname{tr}(T_{n-2}),
\end{align}
where $T_n^{+}$ and $T_n^{-}$ are two types of minimal projections connected to $T_{n-1}$.
\end{theorem}

\begin{proof}
	Note that $ \{p_0,p_1,p_2,p_5\} $ form a cyclic group $ \mathbb{Z}_4 $ in the sense of convolution. Denote $ p_1 $ by $ g $, then $ p_2 = g^3, p_5 = g^2 $.

	Since $ \operatorname{tr}(g) = 1 $, we have the following relation:
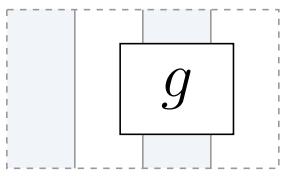
\begin{align}\label{eq:group_element_inclusion}
	\begin{tikzpicture}[pa diagram
]
  \path[use as bounding box] (0,0) rectangle (120,70);
  \begin{scope}
    \clip (0,0) rectangle (120,70);
    \paBackground{120}{70}{30}{3}{0}{1}{3}
    \paBox{50}{15}{50}{40}{g}{0}{1}{1}
  \end{scope}
  \paBorder{120}{70}
\end{tikzpicture}
= \delta
	
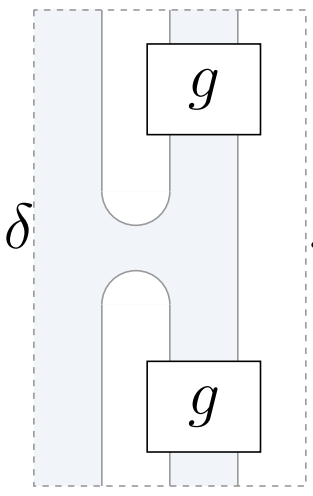
\begin{tikzpicture}[pa diagram
]
  \path[use as bounding box] (0,0) rectangle (120,210);
  \begin{scope}
    \clip (0,0) rectangle (120,210);
    \paBackground{120}{210}{30}{3}{0}{1}{4}
    \paBox{50}{15}{50}{40}{g}{0}{1}{1}
    \paMask{20}{80}{50}{50}{pagridgrey}
    \paCup{30}{80}{white}
    \paCap{30}{130}{white}
    \paBox{50}{155}{50}{40}{g}{0}{1}{1}
  \end{scope}
  \paBorder{120}{210}
\end{tikzpicture}.
\end{align}
It follows that $ g $ induces a trace-preserving algebra automorphism of the $ 2n $-box space $ \mathcal{P}_{2n} $, defined by the following map:
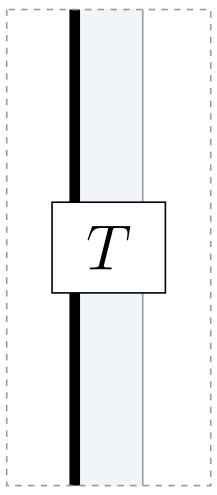
\begin{align}
	\begin{tikzpicture}[pa diagram
]
  \path[use as bounding box] (0,0) rectangle (90,210);
  \begin{scope}
    \clip (0,0) rectangle (90,210);
    \paBackground{90}{210}{30}{2}{0}{0}{3}
		\draw[line width=2pt] (30,0) -- (30,210);
    \paBox{20}{85}{50}{40}{T}{0}{1}{1}
  \end{scope}
  \paBorder{90}{210}
\end{tikzpicture}
\mapsto \delta
	
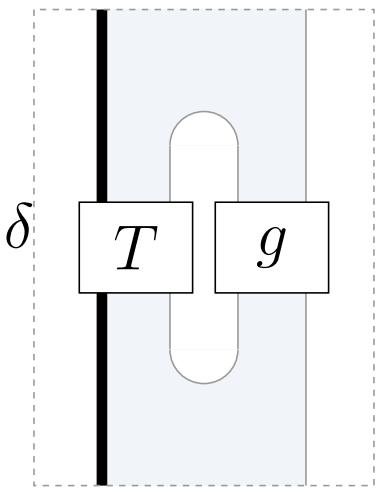
\begin{tikzpicture}[pa diagram
]
  \path[use as bounding box] (0,0) rectangle (150,210);
  \begin{scope}
    \clip (0,0) rectangle (150,210);
    \paBackground{150}{210}{30}{4}{0}{0}{5}
    \paMask{50}{0}{50}{60}{pagridgrey}
		\draw[line width=2pt] (30,0) -- (30,210);
		\paBox{20}{85}{50}{40}{T}{0}{1}{1}
    \paCap{60}{60}{white}
    \paMask{50}{150}{50}{60}{pagridgrey}
    \paCup{60}{150}{white}
    \paBox{80}{85}{50}{40}{g}{0}{1}{1}
  \end{scope}
  \paBorder{150}{210}
\end{tikzpicture} =: T*g,
\end{align}
where the leftmost thick line represents $ 2n-1 $ parallel vertical lines. Eq.~\eqref{eq:group_element_inclusion} also shows that $ T*g \in \mathcal{I}_{2n} $ whenever $ T \in \mathcal{I}_{2n} $. 
Suppose $ \mathcal{I}_{2n} $ is semisimple, then there exists a maximal central idempotent $ s_{2n} \in \mathcal{P}_{2n} $ serving as the unit of $ \mathcal{I}_{2n} $. Hence, $ s_{2n}*g = s_{2n} $. Let $ f_{2n} = 1 - s_{2n} $. Then we have $ f_{2n}* g = f_{2n} $.
	
It follows from $ p_3*g=p_4 $ and $ p_4*g=p_3 $ that
\begin{align}
	D_{2n}((\mathbf{X}_{n-1}, p_3);\mathbf{Y})*g = D_{2n}((\mathbf{X}_{n-1}, p_4);\mathbf{Y}), \label{eq:transpose_by_g} \\
	D_{2n}((\mathbf{X}_{n-1}, p_4);\mathbf{Y})*g = D_{2n}((\mathbf{X}_{n-1}, p_3);\mathbf{Y}).
\end{align}
Hence, 
\begin{align}\label{eq:D_2n_fixed_by_g}
	D_{2n}(\mathbf{X};\mathbf{Y})*g^2=D_{2n}(\mathbf{X};\mathbf{Y}),
\end{align}
and 
\begin{align}\label{eq:convolution_with_g2}
	(f_{2n}D_{2n}(\mathbf{X};\mathbf{Y}))*g^2 = (f_{2n}*g^2)(D_{2n}(\mathbf{X};\mathbf{Y})*g^2) = f_{2n}D_{2n}(\mathbf{X};\mathbf{Y}).
\end{align}

We prove by induction on $ n $ that
\begin{enumerate}[label={$(\arabic*)$}]
	\item the $n$-box space $\mathcal{P}_n$ is semisimple;
	\item $\mathcal{P}_n = \mathcal{I}_n \oplus \mathcal{K}_n$, where $ \mathcal{K}_n $ is a semisimple algebra.
	\item every minimal projection $ T_n $ satisfies $ T_n*g^2 = T_n $ if $ n\ge 4 $ is even.
	\item the Markov trace on $\mathcal{P}_n$ is non-degenerate.
\end{enumerate}
For the base cases $n = 1, 2$, both $\mathcal{P}_1$ and $\mathcal{P}_2$ are semisimple, the Markov trace on each is non-degenerate, and $\mathcal{P}_2 = \mathcal{I}_2 \oplus \mathcal{K}_2$. Here $ \mathcal{K}_2 $ is the abelian algebra spanned by $ \{p_1, p_2, p_3, p_4, p_5\} $.

Assume now that for a given $n \ge 2$, the above claims hold. Both $\mathcal{P}_{n-1}$ and $\mathcal{P}_n$ are semisimple and carry a non-degenerate Markov trace.
By basic properties of Jones' basic construction, the ideal $\mathcal{I}_{n+1} = \mathcal{P}_n e_n \mathcal{P}_n \cong \operatorname{End}_{\mathcal{P}_{n-1}}(\mathcal{P}_n)$ is semisimple, and the restriction of the Markov trace to $\mathcal{I}_{n+1}$ is non-degenerate.

Since $ \mathcal{I}_{n+1} $ is semisimple, its support projection $ s_{n+1} $ exists and is central. Let $ f_{n+1} = 1 - s_{n+1} $.
Now let $ \mathcal{K}_{n+1} $ be the subspace spanned by elements of the form $ f_{n+1}D_{n+1}(\mathbf{X}; \mathbf{Y}) $ for $ \mathbf{X}\in \mathcal{C}^{[\frac{n}{2}]} $ and $ \mathbf{Y} \in (\mathcal{D}\cup \mathcal{E})^{[\frac{n}{2}]} $.

If $ n $ is even, let $ T_n = f_n D_n(\mathbf{X};\mathbf{Y}) $ be a minimal projection in $ \mathcal{K}_n $. The generalized Wenzl's formula gives 
\begin{align}
	H_{n+1} = T_n\otimes 1 - \frac{\text{tr}(T_{n-1})}{\text{tr}(T_{n})}T_n e_n T_n
\end{align}
Here $ e_n $ is the $ n $-th Jones projection. Note that $ D_n(\mathbf{X};\mathbf{Y}) $ has two sub-projections when included in $ \mathcal{P}_{n+1} $: $ D_{n+1}(\mathbf{X};(\mathbf{Y}, q_4+q_5)) $ and $ D_{n+1}(\mathbf{X};(\mathbf{Y}, q_0+q_1+q_2+q_3)) $. The $ S^{-1} $ matrix shows that 
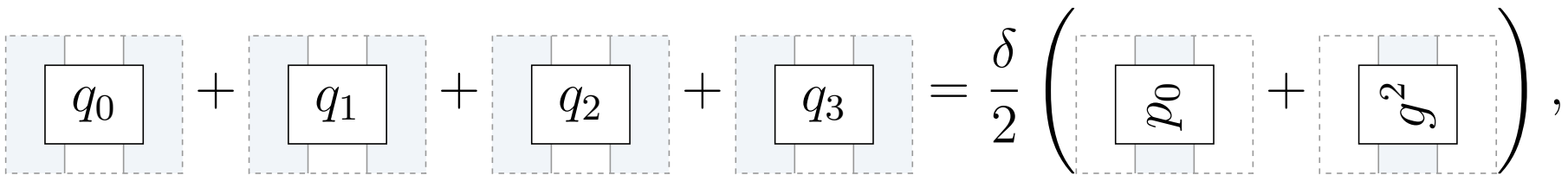
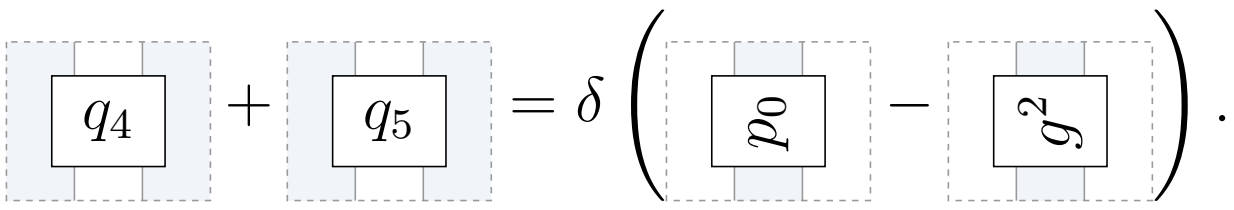
\begin{align}
			\begin{tikzpicture}[pa diagram
]
  \path[use as bounding box] (0,0) rectangle (90,70);
  \begin{scope}
    \clip (0,0) rectangle (90,70);
    \paBackground{90}{70}{30}{2}{0}{1}{3}
    \paBox{20}{15}{50}{40}{q_0}{0}{1}{1}
  \end{scope}
  \paBorder{90}{70}
\end{tikzpicture}
+
\begin{tikzpicture}[pa diagram
]
  \path[use as bounding box] (0,0) rectangle (90,70);
  \begin{scope}
    \clip (0,0) rectangle (90,70);
    \paBackground{90}{70}{30}{2}{0}{1}{3}
    \paBox{20}{15}{50}{40}{q_1}{0}{1}{1}
  \end{scope}
  \paBorder{90}{70}
\end{tikzpicture}
+
\begin{tikzpicture}[pa diagram
]
  \path[use as bounding box] (0,0) rectangle (90,70);
  \begin{scope}
    \clip (0,0) rectangle (90,70);
    \paBackground{90}{70}{30}{2}{0}{1}{3}
    \paBox{20}{15}{50}{40}{q_2}{0}{1}{1}
  \end{scope}
  \paBorder{90}{70}
\end{tikzpicture}
+\begin{tikzpicture}[pa diagram
]
  \path[use as bounding box] (0,0) rectangle (90,70);
  \begin{scope}
    \clip (0,0) rectangle (90,70);
    \paBackground{90}{70}{30}{2}{0}{1}{3}
    \paBox{20}{15}{50}{40}{q_3}{0}{1}{1}
  \end{scope}
  \paBorder{90}{70}
\end{tikzpicture}
&=
\frac{\delta}{2}
 \left(
	\begin{tikzpicture}[pa diagram
]
  \path[use as bounding box] (0,0) rectangle (90,70);
  \begin{scope}
    \clip (0,0) rectangle (90,70);
    \paBackground{90}{70}{30}{2}{0}{0}{3}
    \paBox{20}{15}{50}{40}{p_0}{90}{1}{1}
  \end{scope}
  \paBorder{90}{70}
\end{tikzpicture}
+
\begin{tikzpicture}[pa diagram
]
  \path[use as bounding box] (0,0) rectangle (90,70);
  \begin{scope}
    \clip (0,0) rectangle (90,70);
    \paBackground{90}{70}{30}{2}{0}{0}{3}
    \paBox{20}{15}{50}{40}{g^2}{90}{1}{1}
  \end{scope}
  \paBorder{90}{70}
\end{tikzpicture}
\right), \\
\begin{tikzpicture}[pa diagram
]
  \path[use as bounding box] (0,0) rectangle (90,70);
  \begin{scope}
    \clip (0,0) rectangle (90,70);
    \paBackground{90}{70}{30}{2}{0}{1}{3}
    \paBox{20}{15}{50}{40}{q_4}{0}{1}{1}
  \end{scope}
  \paBorder{90}{70}
\end{tikzpicture}
+
\begin{tikzpicture}[pa diagram
]
  \path[use as bounding box] (0,0) rectangle (90,70);
  \begin{scope}
    \clip (0,0) rectangle (90,70);
    \paBackground{90}{70}{30}{2}{0}{1}{3}
    \paBox{20}{15}{50}{40}{q_5}{0}{1}{1}
  \end{scope}
  \paBorder{90}{70}
\end{tikzpicture}
&=
\delta \left(
	\begin{tikzpicture}[pa diagram
]
  \path[use as bounding box] (0,0) rectangle (90,70);
  \begin{scope}
    \clip (0,0) rectangle (90,70);
    \paBackground{90}{70}{30}{2}{0}{0}{3}
    \paBox{20}{15}{50}{40}{p_0}{90}{1}{1}
  \end{scope}
  \paBorder{90}{70}
\end{tikzpicture}
-
\begin{tikzpicture}[pa diagram
]
  \path[use as bounding box] (0,0) rectangle (90,70);
  \begin{scope}
    \clip (0,0) rectangle (90,70);
    \paBackground{90}{70}{30}{2}{0}{0}{3}
    \paBox{20}{15}{50}{40}{g^2}{90}{1}{1}
  \end{scope}
  \paBorder{90}{70}
\end{tikzpicture}
\right).
		\end{align}
Hence, we obtain
\begin{align}
	H_{n+1}D_{n+1}(\mathbf{X};(\mathbf{Y}, q_4+q_5)) &= (T_n\otimes 1)D_{n+1}(\mathbf{X};(\mathbf{Y}, q_4+q_5)),  \\
	H_{n+1}D_{n+1}(\mathbf{X};(\mathbf{Y}, q_0+q_1+q_2+q_3)) &= (T_n\otimes 1)D_{n+1}(\mathbf{X};(\mathbf{Y}, q_0+q_1+q_2+q_3)) \nonumber \\
	&\quad - \frac{\text{tr}(T_{n-1})}{\text{tr}(T_{n})}T_n e_n T_n.
\end{align}
By induction hypothesis, $ T_n*g^2 = T_n $. Hence, we obtain the trace formulas:
\begin{align}
	\operatorname{tr}(H_{n+1}D_{n+1}(\mathbf{X};(\mathbf{Y}, q_4+q_5))) &= \frac{\delta}{2}\operatorname{tr}(T_n), \label{eq:trace_formula_p} \\
	\operatorname{tr}(H_{n+1}D_{n+1}(\mathbf{X};(\mathbf{Y}, q_0+q_1+q_2+q_3))) &= \frac{\delta}{2}\operatorname{tr}(T_n) - \operatorname{tr}(T_{n-1}), \label{eq:trace_formula_m}
\end{align}
Here $ T_{n-1} \in \mathcal{K}_{n-1} $ is the minimal projection that having $ T_n $ as the sub-projection. The trace of these two projections are non-zero polynomials in $ \delta $.
By Lemma~\ref{lem:equivalence_class_projections}, there exists at least $ 2^{\frac{n}{2}} $ equivalence class of $ \mathcal{K}_{n+1} $, and each class have $ 2^{\frac{n}{2}} $ equivalent projections. Each class together with their partial isometry form a matrix algebra of dimension $ 2^{n} $. Hence, $ \dim\mathcal{K}_{n+1} \ge 2^{\frac{3n}{2}} \ge \operatorname{dim}\mathcal{P}_{n+1}/\mathcal{I}_{n+1} $. The second inequality follows from Lemma~\ref{lem:dim_bound_subfactor}. By the definition of $ \mathcal{K}_{n+1} $, $ \mathcal{I}_{n+1}\cap \mathcal{K}_{n+1} = 0 $. Hence, we obtain the direct sum decomposition $ \mathcal{P}_{n+1} = \mathcal{I}_{n+1} \oplus \mathcal{K}_{n+1} $. Thus $ \mathcal{P}_{n+1} $ is semisimple. This also implies that $ f_{n+1}D_{n+1}(\mathbf{X};(\mathbf{Y}, q_4+q_5)) $ and $ f_{n+1}D_{n+1}(\mathbf{X};(\mathbf{Y}, q_0+q_1+q_2+q_3)) $ are minimal projections. The trace formulas show that the Markov trace of each minimal projection of $ \mathcal{K}_{n+1} $ is non-zero. Hence, the Markov trace is non-degenerate on $ \mathcal{P}_{n+1} $.

If $ n $ is odd, $ T_n = f_n D_n(\mathbf{X};\mathbf{Y}) $ has two sub-projections: $ f_{n+1}D_{n+1}((\mathbf{X}, p_3);\mathbf{Y}) $ and $ D_{n+1}((\mathbf{X}, p_4);\mathbf{Y}) $. We have
\begin{align}
	f_{n+1}(T_n\otimes 1) &= f_{n+1}(D_n\otimes 1) \nonumber \\
	&= f_{n+1}D_{n+1}((\mathbf{X}, p_3);\mathbf{Y}) + D_{n+1}((\mathbf{X}, p_4);\mathbf{Y}).
\end{align}
These two sub-projections have the same trace by Eq.~\eqref{eq:transpose_by_g}. Note that generalized Wenzl's formula indicates that 
\begin{align}
	\operatorname{tr}(f_{n+1}(T_n\otimes 1)) = \delta\operatorname{tr}(T_n)- 2\operatorname{tr}(T_{n-1}) \ne 0,
\end{align}
where $ T_{n-1} $ has $ T_n $ as a sub-projection. Therefore, $ f_{n+1}D_{n+1}((\mathbf{X}, p_3);\mathbf{Y}) $ and $ D_{n+1}((\mathbf{X}, p_4);\mathbf{Y}) $ are non-zero projections.
By Lemma~\ref{lem:equivalence_class_projections}, there exists at least $ 2*2^{\frac{n-1}{2}} $ equivalence class of $ \mathcal{K}_{n+1} $, and each class contains $ 2^{\frac{n-1}{2}} $ equivalent projections. 
Each class together with their partial isometry form a matrix algebra of dimension $ 2^{n-1} $. Hence, $ \dim\mathcal{K}_{n+1} \ge 2^{\frac{3n-1}{2}} \ge \operatorname{dim}\mathcal{P}_{n+1}/\mathcal{I}_{n+1} $. By the definition of $ \mathcal{K}_{n+1} $, $ \mathcal{I}_{n+1}\cap \mathcal{K}_{n+1} = 0 $. 
Hence, we obtain the direct sum decomposition $ \mathcal{P}_{n+1} = \mathcal{I}_{n+1} \oplus \mathcal{K}_{n+1} $. Thus $ \mathcal{P}_{n+1} $ is semisimple. This also implies that $ f_{n+1}D_{n+1}((\mathbf{X}, p_3);\mathbf{Y}) $ and $ f_{n+1}D_{n+1}((\mathbf{X}, p_4);\mathbf{Y}) $ are minimal projections. Hence, claim (3) obviously holds by Eq.~\eqref{eq:convolution_with_g2}.
Their trace formula is 
\begin{align}
	\operatorname{tr}(f_{n+1}D_{n+1}((\mathbf{X}, p_3);\mathbf{Y})) = \operatorname{tr}(f_{n+1}D_{n+1}((\mathbf{X}, p_4);\mathbf{Y})) = \frac{\delta}{2}\operatorname{tr}(T_n) - \operatorname{tr}(T_{n-1}).
\end{align}
Hence, the trace on $ \mathcal{P}_{n+1} $ is non-degenerate.

We have described how the minimal projection $ T_n $ splits when it includes in $ \mathcal{P}_{n+1} $. 
The principal graph is calculated by Lemma~\ref{lem:equivalence_class_projections}. 

\end{proof}

\begin{theorem}
	 $ \mathcal{P} $ is a subfactor planar algebra if and only if the Jones index $ \delta^2 $ lies in
	 \begin{align*}
		\{16\cos^2(\frac{\pi}{n})\ |\ n\ge 5\}\bigcup [16,+\infty].
	 \end{align*}
\end{theorem}
\begin{proof}
	The first author has tackled the semisimple quotient problem in \cite{Liu2016Yang}. 
		It suffices to determine the value of $ \delta $ such that the trace of each minimal projection in the principal graph is non-negative. 
		Whenever a minimal projection has trace zero, it lies in the kernel of the partition function, and its successive projections will be omitted. The planar algebra quotient this kernel will be semisimple, and each minimal projection has positive trace, which will result in a subfactor.

By Theorem~\ref{thm:generic_butterfly}, the traces of the equivalence classes of minimal projections in the principal graph are governed by two coupled recurrence relations. Indexing the nodes by $ 01 $ words $w \in \{0,1\}^n$ ($n \ge 1$) starting from depth-$2$, we denote the traces at depth-$2n$ by $a(i_1,\dots,i_n)$ and those at depth-$(2n+1)$ by $b(i_1,\dots,i_n)$, with initial values $a(0) = a(1) = \frac{\delta^2}{2} - 2$ and $b(\emptyset) = \delta$. For $n \ge 1$, these traces satisfy the alternating recurrence
\begin{align}
    a(i_1,\dots,i_n) &= \frac{\delta}{2} b(i_1,\dots,i_{n-1}) - a(i_1,\dots,i_{n-1}), \label{eq:rec-a} \\
    b(i_1,\dots,i_{n-1},0) &= \frac{\delta}{2} a(i_1,\dots,i_n) - b(i_1,\dots,i_{n-1}), \label{eq:rec-b0} \\
    b(i_1,\dots,i_{n-1},1) &= \frac{\delta}{2} a(i_1,\dots,i_n), \label{eq:rec-b1}
\end{align}
where $(i_1,\dots,i_{n-1})$ is understood to be the empty word $\emptyset$ when $n = 1$.

Set $x = \frac{\delta}{2} > \sqrt{2}$, and assign to the empty word $\emptyset$ the initial state vector
\[
    v(\emptyset) = \begin{pmatrix} a(\emptyset) \\ b(\emptyset) \end{pmatrix} = \begin{pmatrix} 2 \\ 2x \end{pmatrix}.
\]
Substituting $v(\emptyset)$ into \eqref{eq:rec-a}--\eqref{eq:rec-b1} recovers the $n = 1$ values:
\[
    a(0) = a(1) = x(2x) - 2 = 2x^2 - 2 = \frac{\delta^2}{2} - 2,
\]
and
\[
    b(0) = x a(0) - 2x = 2x^3 - 4x, \qquad b(1) = x a(1) = 2x^3 - 2x.
\]
More generally, for any word $w = (i_1,\dots,i_{n-1})$ with state vector $v(w) = \begin{pmatrix} a(w) \\ b(w) \end{pmatrix}$, equations \eqref{eq:rec-a}--\eqref{eq:rec-b1} give
\[
    a(w0) = a(w1) = x b(w) - a(w),
\]
and
\[
    b(w0) = x a(w0) - b(w) = (x^2 - 1)b(w) - x a(w), \qquad b(w1) = x a(w1) = x^2 b(w) - x a(w).
\]
Hence, appending $0$ or $1$ to $w$ acts linearly on $v(w)$ via
\[
    v(w0) = M_0 v(w), \qquad v(w1) = M_1 v(w),
\]
where
\[
    M_0 = \begin{pmatrix} -1 & x \\ -x & x^2 - 1 \end{pmatrix}, \qquad M_1 = \begin{pmatrix} -1 & x \\ -x & x^2 \end{pmatrix}.
\]

we have
\[
    v(w1) = \bigl(x b(w) - a(w)\bigr)\begin{pmatrix} 1 \\ x \end{pmatrix} = a(w1)\begin{pmatrix} 1 \\ x \end{pmatrix}.
\]
Since $v(\emptyset) = 2\begin{pmatrix} 1 \\ x \end{pmatrix}$ is also proportional to $\begin{pmatrix} 1 \\ x \end{pmatrix}$, the state vector of any word ending in $k$ trailing zeros is proportional to
\[
    \begin{pmatrix} \alpha_k \\ \beta_k \end{pmatrix} := M_0^k \begin{pmatrix} 1 \\ x \end{pmatrix} \qquad (k \ge 0).
\]
Specifically, $v(0^k) = 2\begin{pmatrix} \alpha_k \\ \beta_k \end{pmatrix}$ for $k \ge 1$, and $v(w10^k) = a(w1)\begin{pmatrix} \alpha_k \\ \beta_k \end{pmatrix}$ for $k \ge 0$. Because the alternating evaluation proceeds in the order
\[
    \alpha_0 \to \beta_0 \to \alpha_1 \to \beta_1 \to \alpha_2 \to \beta_2 \to \cdots
\]
and terminates immediately at the first zero entry encountered, induction on the number of $1$'s in a word shows that all values $a(w)$ and $b(w)$ are non-negative if and only if the alternating sequence
\[
    S(x) := (\alpha_0, \beta_0, \alpha_1, \beta_1, \alpha_2, \beta_2, \dots)
\]
contains no strictly negative entry prior to its first zero entry.

Since $\operatorname{tr}(M_0) = x^2 - 2$ and $\det(M_0) = 1$, the Cayley--Hamilton theorem gives $M_0^{k+1} = (x^2 - 2)M_0^k - M_0^{k-1}$ for all $k \ge 1$. Thus both $\{\alpha_k\}_{k \ge 0}$ and $\{\beta_k\}_{k \ge 0}$ satisfy the second-order linear recurrence
\begin{equation} \label{eq:uk-rec}
    u_{k+1} = (x^2 - 2)u_k - u_{k-1} \qquad (k \ge 1),
\end{equation}
with initial values
\[
    \alpha_0 = 1, \quad \alpha_1 = x^2 - 1, \qquad \text{and} \qquad \beta_0 = x, \quad \beta_1 = x(x^2 - 2).
\]
We analyze $S(x)$ across the two cases for $x = \frac{\delta}{2} > \sqrt{2}$:

\medskip
\noindent\textbf{Case 1: $x \ge 2$.}
Set $c = x^2 - 2 \ge 2$. Then
\[
    \alpha_1 = c + 1 > \alpha_0 = 1 > 0, \qquad \beta_1 = cx \ge 2x > \beta_0 = x > 0.
\]
If $u_k > u_{k-1} > 0$ for some $k \ge 1$, then \eqref{eq:uk-rec} implies
\[
    u_{k+1} = c\,u_k - u_{k-1} \ge 2u_k - u_{k-1} = u_k + (u_k - u_{k-1}) > u_k > 0.
\]
By induction, both $\{\alpha_k\}_{k \ge 0}$ and $\{\beta_k\}_{k \ge 0}$ are strictly increasing and strictly positive for all $k \ge 0$. Hence $S(x)$ never hits zero and remains strictly positive throughout.

\medskip
\noindent\textbf{Case 2: $\sqrt{2} < x < 2$.}
In this range, $\frac{x^2 - 2}{2} \in (0, 1)$, so there is a unique angle $\phi \in \bigl(0, \frac{\pi}{2}\bigr)$ such that
\[
    \cos\phi = \frac{x^2 - 2}{2}, \qquad \text{or equivalently,} \qquad x = 2\cos\frac{\phi}{2}.
\]
Solving the recurrence \eqref{eq:uk-rec} with the initial conditions above yields
\[
    \alpha_k = \frac{\sin\bigl((k+1)\phi\bigr) + \sin(k\phi)}{\sin\phi} = \frac{2\sin\bigl((k+\tfrac{1}{2})\phi\bigr)\cos\frac{\phi}{2}}{\sin\phi}, \qquad \beta_k = x\,\frac{\sin\bigl((k+1)\phi\bigr)}{\sin\phi}
\]
for all $k \ge 0$. The signs of the entries of $S(x)$ are governed by the strictly increasing sequence of angles
\[
    \theta_0 = \frac{\phi}{2}, \quad \theta_1 = \phi, \quad \theta_2 = \frac{3\phi}{2}, \quad \dots, \quad \theta_j = \frac{(j+1)\phi}{2} \quad (j \ge 0),
\]
where $\theta_{2k} = (k+\tfrac{1}{2})\phi$ corresponds to $\alpha_k$ and $\theta_{2k+1} = (k+1)\phi$ corresponds to $\beta_k$.

Because $\theta_0 = \frac{\phi}{2} \in \bigl(0, \frac{\pi}{2}\bigr)$ and the step size $\theta_{j+1} - \theta_j = \frac{\phi}{2} \in \bigl(0, \frac{\pi}{2}\bigr)$ is less than $\frac{\pi}{2}$, the angles $\theta_j$ remain in $(0, \pi)$, until either:
\begin{enumerate}[label = (\arabic*)]
    \item $\theta_j = \pi$ for some $j \ge 1$, in which case $\sin\theta_j = 0$ and the sequence $S(x)$ terminates at this zero with all preceding entries strictly positive; or
    \item $\theta_{j-1} < \pi < \theta_j$ for some $j \ge 1$, in which case $\theta_j \in \bigl(\pi, \frac{3\pi}{2}\bigr)$ so $\sin\theta_j < 0$, producing a strictly negative entry before any zero occurs.
\end{enumerate}
Consequently, $S(x)$ avoids negative entries prior to termination if and only if there exists an integer $j \ge 1$ such that $\theta_j = \pi$, i.e.,
\[
    \frac{(j+1)\phi}{2} = \pi \iff \phi = \frac{2\pi}{j+1}.
\]
Setting $m = j + 1$, the condition $\phi \in \bigl(0, \frac{\pi}{2}\bigr)$ is equivalent to $m \ge 5$, yielding
\[
    \delta = 2x = 4\cos\frac{\phi}{2} = 4\cos\frac{\pi}{m} \qquad (m = 5, 6, \dots).
\]
Combining Cases 1 and 2 completes the proof.
\end{proof}

\begin{remark}
		The index 8 example is the degenerate case of the one-parameter family of planar algebras when $ d_3 = 2 $. It arises from a subfactor planar algebra, too.
\end{remark}

\section{The binary tree planar algebra}\label{section: binary tree}

In this section, we calculate the principal graph of the binary tree planar algebra and derive its trace formula of each minimal idempotent.

Let $\mathbb{K}$ be a field over which the equation $\delta^2 = -1$ has a solution, and let $\mathcal{P}^{B}$ be the binary tree planar algebra over $\mathbb{K}$.
Let $\mathcal{B} = \mathcal{P}_{2,+}$ denote the $2$-box space of $\mathcal{P}^{B}$, and let $B_2 = \{p_0, p_1, p_2\}$ be a basis of $\mathcal{B}$ satisfying $\overline{p_1} = p_2$.
The fusion rule of $ \mathcal{B} $ is given by
the fusion matrix
\begin{align}
	N_1 = \begin{bmatrix}
  0 & 0  &  -1  \\		
  1 & -1  &  -1  \\
  0 & 0  &  -1  
	\end{bmatrix},\quad
	N_2 = \begin{bmatrix}
	0	& -1 & 0 \\
  0  &-1  & 0 \\
  1  &-1  & -1
	\end{bmatrix}.
\end{align}
The Jones index is $ \delta^{2} = -1 $, which is the unique consistency equation of $ \mathcal{P}^{B} $. The quantum dimensions of $ p_1 $ and $ p_2 $ are $ -1 $.  The forest fusion graph $ \Gamma $ is given by
\begin{figure}[ht]
	\centering
	$\Gamma_1$:
	\begin{tikzpicture}[scale=0.8,baseline={([yshift=-0.5ex]current bounding box.center)}]
		\foreach \x in {0,1,2}{
				\node[circle, fill=black, inner sep=2pt, outer sep=1pt, label=left: $p_{\x}$] (A\x) at (0,-\x) {};
			}
		\foreach \y in {0,1,2}{
				\node[circle,draw, inner sep=2pt, outer sep=1pt, label=right: $p_{\y}$] (B\y) at (2,-\y) {};
			}
		\draw (A0) -- (B1);
		\draw (A1) -- (B1);
		\draw (A2) -- (B0);
		\draw (A2) -- (B1);
		\draw (A2) -- (B2);
	\end{tikzpicture}
	\quad \quad
	$\Gamma_2$:
	\begin{tikzpicture}[scale=0.8,baseline={([yshift=-0.5ex]current bounding box.center)}]
		\foreach \x in {0,1,2}{
				\node[circle, fill=black, inner sep=2pt, outer sep=1pt, label=left: $p_{\x}$] (A\x) at (0,-\x) {};
			}
		\foreach \y in {0,1,2}{
				\node[circle,draw, inner sep=2pt, outer sep=1pt, label=right: $p_{\y}$] (B\y) at (2,-\y) {};
			}
		\draw (A0) -- (B2);
		\draw (A1) -- (B0);
		\draw (A1) -- (B1);
		\draw (A1) -- (B2);
		\draw (A2) -- (B2);
	\end{tikzpicture}
	\caption{Fusion graph for the fusion bialgebra of the binary tree planar algebra}
	\label{fig:fusion binarytree}
\end{figure}
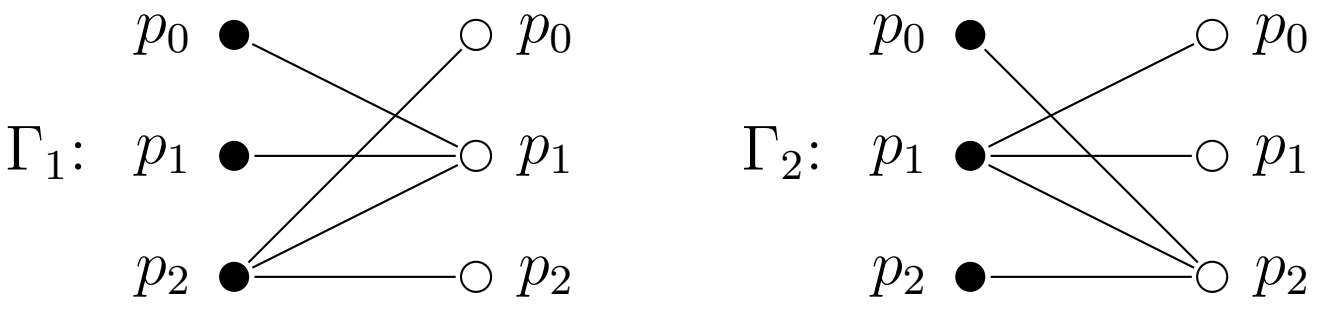

By the simultaneous diagonalization of $ N_1 $ and $ N_2 $, we obtain the $ S $-matrix of the Fourier Transform:
\begin{align}\label{eq:S-matrix_binary_tree}
	S = \begin{bmatrix}
		1  &  -1  &   -1  \\
		1  &  0  &   -1  \\
		1  &  -1  &   0  
	\end{bmatrix},
\end{align}
and its inverse is 
\begin{align}\label{eq:Sinv-matrix_binary_tree}
	S^{-1} = \begin{bmatrix}
		-1  &  1  &   1  \\
		-1  &  1  &   0  \\
		-1  &  0  &   1  
	\end{bmatrix}.
\end{align}
The calculation 
\begin{align*}
	S^2 = -\begin{bmatrix}
		1  &  0  &   0  \\
		0  &  0  &   1  \\
		0  &  1  &   0  
	\end{bmatrix}
\end{align*}
shows that the fusion bialgebra $ \mathcal{B} $ is self-dual, and hence so is the binary tree planar algebra $ \mathcal{P}^B $.
Let $ L_2 = \{q_0,q_1,q_2\} $ be the basis of the dual fusion bialgebra. They have the same fusion matrices with $ B_2 $.

\begin{theorem}\label{thm:binarytree}
	The principal graph of the semisimple exchange relation planar algebra $ \mathcal{P}^{B} $ over $ \mathbb{K} $ is an infinite binary tree given by Fig.~\ref{fig:principalgraph binarytree}. Moreover, the trace of each minimal idempotent of depth-$ n $ is $ \delta^{n} $.
	\begin{figure}[htbp]
		\centering
		\begin{tikzpicture}[scale=1,baseline={([yshift=-0.5ex]current bounding box.center)}]
			\node[inner sep=1.5pt, outer sep=1pt] (A0) at (0,0) {$ \star $};
			\node[circle, draw, inner sep=1.5pt, outer sep=1pt] (A1) at (1,0) {};
			\draw (A0) -- (A1);
			\node[circle, draw, inner sep=1.5pt, outer sep=1pt] (B0) at ($ (A1)+(60:1) $) {};
			\node[circle, draw, inner sep=1.5pt, outer sep=1pt] (B1) at ($ (A1)+(-60:1) $) {};
			\node[circle, draw, inner sep=1.5pt, outer sep=1pt] (B00) at ($ (B0)+(26:1) $) {};
			\node[circle, draw, inner sep=1.5pt, outer sep=1pt] (B01) at ($ (B0)+(-26:1) $) {};
			\node[circle, draw, inner sep=1.5pt, outer sep=1pt] (B10) at ($ (B1)+(26:1) $) {};
			\node[circle, draw, inner sep=1.5pt, outer sep=1pt] (B11) at ($ (B1)+(-26:1) $) {};
			\node[circle, draw, inner sep=1.5pt, outer sep=1pt] (B000) at ($ (B00)+(10:1) $) {};
			\node[circle, draw, inner sep=1.5pt, outer sep=1pt] (B001) at ($ (B00)+(-10:1) $) {};
			\node[circle, draw, inner sep=1.5pt, outer sep=1pt] (B010) at ($ (B01)+(10:1) $) {};
			\node[circle, draw, inner sep=1.5pt, outer sep=1pt] (B011) at ($ (B01)+(-10:1) $) {};
			\node[circle, draw, inner sep=1.5pt, outer sep=1pt] (B100) at ($ (B10)+(10:1) $) {};
			\node[circle, draw, inner sep=1.5pt, outer sep=1pt] (B101) at ($ (B10)+(-10:1) $) {};
			\node[circle, draw, inner sep=1.5pt, outer sep=1pt] (B110) at ($ (B11)+(10:1) $) {};
			\node[circle, draw, inner sep=1.5pt, outer sep=1pt] (B111) at ($ (B11)+(-10:1) $) {};
			\draw (A1) -- (B0);
			\draw (A1) -- (B1);
			\draw (B0) -- (B00);
			\draw (B0) -- (B01);
			\draw (B1) -- (B10);
			\draw (B1) -- (B11);
			\draw (B00) -- (B000);
			\draw (B00) -- (B001);
			\draw (B01) -- (B010);
			\draw (B01) -- (B011);
			\draw (B10) -- (B100);
			\draw (B10) -- (B101);
			\draw (B11) -- (B110);
			\draw (B11) -- (B111);
		\end{tikzpicture}$\cdots\cdots$
		\caption{The principal graph of the binary tree planar algebra}
		\label{fig:principalgraph binarytree}
	\end{figure}
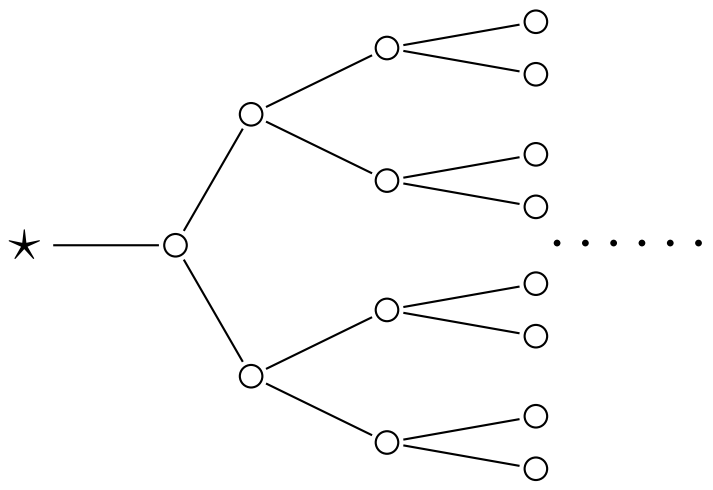
\end{theorem}

Let $ \mathcal{I}_n $ be the two-sided ideal of $ \mathcal{P}_n $ generated by the Jones projection $ e_{n-1} $, i.e., $ \mathcal{I}_n = \mathcal{P}_ne_{n-1}\mathcal{P}_n $, called the $ n $-th basic construction ideal. Then $ E_2 $-vectors belong to $ \mathcal{I}_3 $. There exists a bijection between the equivalent classes of minimal idempotents of $ \mathcal{P}_n/\mathcal{I}_n $ and vertices in the principal graph at distance $ n $ from the distinguished point $ \star $.

\begin{remark}
	By Theorem 2.1 in \cite{Bisch2000Singly} and Theorem 6.8 in \cite{Liu2016Exchange}, If a subfactor planar algebra $ \mathcal{P} $ is generated by 2-box and $ \mathcal{P}_3/\mathcal{I}_3 $ is abelian, then it is either depth-2 or a free product of planar algebras. This example is surprising that the abelian condition still holds, but it is non-unitary.
\end{remark}

\begin{lemma}
	For $ \mathcal{P}^{B} $, the multiplication of $ \mathcal{P}_3/\mathcal{I}_3 $ is abelian.
\end{lemma}
\begin{proof}
	According to the fusion rule, we have the following exchange relations:
	\begin{align}
		E_1(1,1) & = E_2(1,0) + E_2(1,2) + E_3(1,1),   \label{eq:exr11_binary_tree}\\
		E_1(1,2) & = - E_2(0,1) - E_2(2,1) + E_3(2,1), \\
		E_1(2,1) & = - E_2(0,2) - E_2(1,2) + E_3(1,2), \\
		E_1(2,2) & = E_2(2,0) + E_2(2,1) + E_3(2,2).
	\end{align}
	Since $ E_2 $-vectors belong to $ \mathcal{I}_3 $, it follows that $ E_1(i,j) = E_3(j,i) \pmod{\mathcal{I}_3} $ for $ i,j\in \{1,2\} $. If either $ i $ or $ j $ is $ 0 $, then $ E_1(i,j), E_3(j,i) \in \mathcal{I}_3 $. This implies that any two 2-boxes sharing a common vertical string can be exchanged.

	Since $ \mathcal{P}_3/\mathcal{I}_3 $ is linearly spanned by $ E_1 $-vectors and $ E_3 $-vectors, the multiplication corresponds to their vertical concatenation. By the commutativity of multiplication and convolution of $ \mathcal{P}_{2,+} $, any two 2-boxes in the same vertical 2-strings are exchangeable. Therefore, the multiplication of $ \mathcal{P}_3/\mathcal{I}_3 $ is abelian.
\end{proof}

\begin{lemma}\label{lem:abelian}
	For $ \mathcal{P}^{B} $, the multiplication of $ \mathcal{P}_n/\mathcal{I}_n $ is abelian.
\end{lemma}
\begin{proof}
	Using exchange relations, vectors in $ \mathcal{P}_n/\mathcal{I}_n $ are generated by vectors of the form 

\begin{tikzpicture}[baseline={([yshift=-0.5ex]current bounding box.center)}]
		\draw[] (0,0) -- (0.5,1);
		\draw[] (0.5,0) -- (1,1);
		\draw[] (0,1) -- (1,0);
		\node (A1) at (0.1,0) {$ \cdot $};
		\node (A2) at (0.25,0) {$ \cdot $};
		\node (A3) at (0.4,0) {$ \cdot $};
		\node (B1) at (0.6,1) {$ \cdot $};
		\node (B2) at (0.75,1) {$ \cdot $};
		\node (B3) at (0.9,1) {$ \cdot $};
	\end{tikzpicture}.
	If any crossing is labelled by $ p_0 $, the Jones projection, then this diagram belongs to the ideal $ \mathcal{I}_n $. In order to prove the multiplication is abelian, consider the vertical concatenation of two such diagrams. The relative positions of two 2-boxes have three possibilities:
	\begin{enumerate}[label = (\arabic*)]
		\item They are in the same vertical 2-strings.
		\item They share a single common vertical string.
		\item They do not share any vertical strings.
	\end{enumerate}
	For the first case, they are exchangeable by commutativity of multiplication and convolution of $ \mathcal{P}_{2,+} $. For the second case, they are exchangeable by $ E_1(i,j) = E_3(j,i) \pmod{\mathcal{I}_3} $. For the third case, the 2-boxes can be freely moved up or down. Hence, the multiplication of $ \mathcal{P}_n/\mathcal{I}_n $ is abelian.
\end{proof}

We make the conventions:
\begin{align}
	T_{+}(\alpha,\beta,\gamma) :=
	\begin{tikzpicture}[pa diagram
]
  \path[use as bounding box] (0,0) rectangle (120,210);
  \begin{scope}
    \clip (0,0) rectangle (120,210);
    \paBackground{120}{210}{30}{3}{0}{0}{4}
    \paBox{20}{15}{50}{40}{\alpha}{0}{1}{1}
    \paBox{50}{85}{50}{40}{\beta}{0}{1}{1}
    \paBox{20}{155}{50}{40}{\gamma}{0}{1}{1}
  \end{scope}
  \paBorder{120}{210}
\end{tikzpicture}, \quad
T_{-}(\alpha,\beta,\gamma) :=
\begin{tikzpicture}[pa diagram
]
  \path[use as bounding box] (0,0) rectangle (120,210);
  \begin{scope}
    \clip (0,0) rectangle (120,210);
    \paBackground{120}{210}{30}{3}{0}{1}{4}
    \paBox{20}{15}{50}{40}{\alpha}{0}{1}{1}
    \paBox{50}{85}{50}{40}{\beta}{0}{1}{1}
    \paBox{20}{155}{50}{40}{\gamma}{0}{1}{1}
  \end{scope}
  \paBorder{120}{210}
\end{tikzpicture},
\end{align}
\begin{align}
	W_{+}(\alpha,\beta,\gamma) :=
	\begin{tikzpicture}[pa diagram
]
  \path[use as bounding box] (0,0) rectangle (120,210);
  \begin{scope}
    \clip (0,0) rectangle (120,210);
    \paBackground{120}{210}{30}{3}{0}{0}{4}
    \paBox{50}{15}{50}{40}{\alpha}{0}{1}{1}
    \paBox{20}{85}{50}{40}{\beta}{0}{1}{1}
    \paBox{50}{155}{50}{40}{\gamma}{0}{1}{1}
  \end{scope}
  \paBorder{120}{210}
\end{tikzpicture},\quad
W_{-}(\alpha,\beta,\gamma) :=
\begin{tikzpicture}[pa diagram
]
  \path[use as bounding box] (0,0) rectangle (120,210);
  \begin{scope}
    \clip (0,0) rectangle (120,210);
    \paBackground{120}{210}{30}{3}{0}{1}{4}
    \paBox{50}{15}{50}{40}{\alpha}{0}{1}{1}
    \paBox{20}{85}{50}{40}{\beta}{0}{1}{1}
    \paBox{50}{155}{50}{40}{\gamma}{0}{1}{1}
  \end{scope}
  \paBorder{120}{210}
\end{tikzpicture}.
\end{align}

\begin{theorem}\label{thm:YBE}
	The Yang-Baxter equations hold:
	\begin{align}
			T_{+}(p_1,q_1,p_1) &= W_{+}(q_1,p_1,q_1), \label{eq:YBE1_binary_tree} \\
			T_{+}(p_1,q_2,p_1) &= W_{+}(q_2,p_1,q_2), \label{eq:YBE2_binary_tree} \\
			T_{+}(p_2,q_1,p_2) &= W_{+}(q_1,p_2,q_1), \label{eq:YBE3_binary_tree} \\
			T_{+}(p_2,q_2,p_2) &= W_{+}(q_2,p_2,q_2), \label{eq:YBE4_binary_tree} \\
			T_{-}(q_1,p_1,q_1) &= W_{-}(p_1,q_1,p_1), \label{eq:YBE5_binary_tree} \\
			T_{-}(q_1,p_2,q_1) &= W_{-}(p_2,q_1,p_2), \label{eq:YBE6_binary_tree} \\
			T_{-}(q_2,p_1,q_2) &= W_{-}(p_1,q_2,p_1), \label{eq:YBE7_binary_tree} \\
			T_{-}(q_2,p_2,q_2) &= W_{-}(p_2,q_2,p_2). \label{eq:YBE8_binary_tree}
	\end{align}
\end{theorem}
\begin{proof}
		Note that the $ S^{-1} $-matrix of Fourier Transform shows that
		
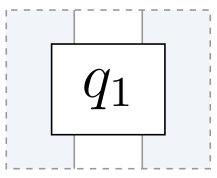
\begin{align}
			\begin{tikzpicture}[pa diagram
]
  \path[use as bounding box] (0,0) rectangle (90,70);
  \begin{scope}
    \clip (0,0) rectangle (90,70);
    \paBackground{90}{70}{30}{2}{0}{1}{3}
    \paBox{20}{15}{50}{40}{q_1}{0}{1}{1}
  \end{scope}
  \paBorder{90}{70}
\end{tikzpicture}
&=
\delta \left(
	
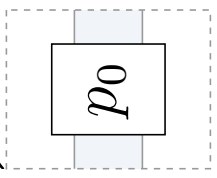
\begin{tikzpicture}[pa diagram
]
  \path[use as bounding box] (0,0) rectangle (90,70);
  \begin{scope}
    \clip (0,0) rectangle (90,70);
    \paBackground{90}{70}{30}{2}{0}{0}{3}
    \paBox{20}{15}{50}{40}{p_0}{90}{1}{1}
  \end{scope}
  \paBorder{90}{70}
\end{tikzpicture}
+
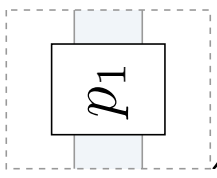
\begin{tikzpicture}[pa diagram
]
  \path[use as bounding box] (0,0) rectangle (90,70);
  \begin{scope}
    \clip (0,0) rectangle (90,70);
    \paBackground{90}{70}{30}{2}{0}{0}{3}
    \paBox{20}{15}{50}{40}{p_1}{90}{1}{1}
  \end{scope}
  \paBorder{90}{70}
\end{tikzpicture}
\right), \\
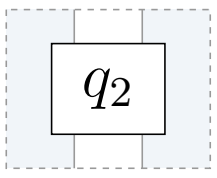
\begin{tikzpicture}[pa diagram
]
  \path[use as bounding box] (0,0) rectangle (90,70);
  \begin{scope}
    \clip (0,0) rectangle (90,70);
    \paBackground{90}{70}{30}{2}{0}{1}{3}
    \paBox{20}{15}{50}{40}{q_2}{0}{1}{1}
  \end{scope}
  \paBorder{90}{70}
\end{tikzpicture}
&=
\delta \left(
	
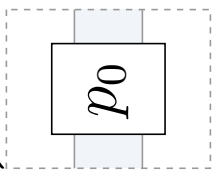
\begin{tikzpicture}[pa diagram
]
  \path[use as bounding box] (0,0) rectangle (90,70);
  \begin{scope}
    \clip (0,0) rectangle (90,70);
    \paBackground{90}{70}{30}{2}{0}{0}{3}
    \paBox{20}{15}{50}{40}{p_0}{90}{1}{1}
  \end{scope}
  \paBorder{90}{70}
\end{tikzpicture}
+
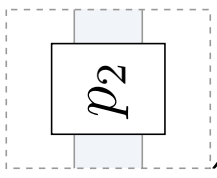
\begin{tikzpicture}[pa diagram
]
  \path[use as bounding box] (0,0) rectangle (90,70);
  \begin{scope}
    \clip (0,0) rectangle (90,70);
    \paBackground{90}{70}{30}{2}{0}{0}{3}
    \paBox{20}{15}{50}{40}{p_2}{90}{1}{1}
  \end{scope}
  \paBorder{90}{70}
\end{tikzpicture}
\right).
		\end{align}

We have
\begin{align}
	\widetilde{E}_1(p_1, q_1) &= \delta E_1(p_1, p_0+p_1) \\
	&= \delta E_2(p_1, p_0+p_2) + \delta E_3(p_0 + p_1, p_1) \\
	&= \delta E_2(p_1, p_0+p_2) + \widetilde{E}_3(q_1, p_1),
\end{align}
where the second equality follows from Eq.~\eqref{eq:exr11_binary_tree}.
Multiplying both sides on the left by $p_1$, we obtain
\begin{align*}
	T_{+}(p_1, q_1, p_1) = \widetilde{E}_3(q_1, p_1).
\end{align*}
Multiplying both sides on the right by $q_1$, we obtain
\begin{align*}
	W_{+}(q_1, p_1, q_1) = \widetilde{E}_3(q_1, p_1).
\end{align*}
Hence, Eq.~\eqref{eq:YBE1_binary_tree} holds, and Eqs.~\eqref{eq:YBE2_binary_tree}--\eqref{eq:YBE4_binary_tree} follow similarly. Finally, Eqs.~\eqref{eq:YBE5_binary_tree}--\eqref{eq:YBE8_binary_tree} are obtained by rotating the first four equalities by $180^{\circ}$.
\end{proof}
\begin{remark}
		We adopt the dot notation to simplify the Yang-Baxter equation with labels (see Fig.~\ref{fig:dot_YBE}), where dots in the same column share the same label in $\{p_1, p_2, q_1, q_2\}$.
		\begin{figure}[ht]
        \centering
        \begin{tikzpicture}[scale=1, every node/.style={circle, fill=black, inner sep=1.5pt}]
            \pgfmathtruncatemacro{\layers}{2}
        
            \foreach \i in {1,...,\layers} {
                \node (n\i-0) at (\i,2-\i) {}; 
                \node (n\i-1) at (\i,\i-2) {}; 
            }
        
            \foreach \i [evaluate=\i as \next using int(\i+1)] in {1,...,\numexpr\layers-1} {
                \foreach \j in {0,1}
                  \draw (n\i-\j) -- (n\next-\j);
            }

            \foreach \i in {1,...,\layers} {
                \node (n\i-2) at (\i+2,\i-1) {}; 
                \node (n\i-3) at (\i+2,-\i+1) {}; 
            }
        
            \foreach \i [evaluate=\i as \next using int(\i-1)] in {2,...,\layers} {
                \foreach \j in {2,3}
                  \draw (n\i-\j) -- (n\next-\j);
            }
            \node[fill=white] (e) at (2.5,0) {$ = $};
        
          \end{tikzpicture}
        \caption{Dotted Yang-Baxter equation}
        \label{fig:dot_YBE}
    \end{figure}
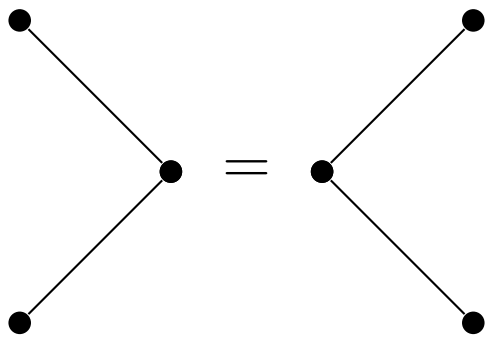
\end{remark}

\begin{proposition}\label{prop:YBE_zero}
	The following identities hold:
	\begin{align}
			T_{+}(p_1,q_2,p_2) &= 0, \\
			T_{+}(p_2,q_1,p_1) &= 0, \\
			W_{+}(q_1,p_1,q_2) &= 0, \\
			W_{+}(q_2,p_2,q_1) &= 0, \\
			T_{-}(q_1,p_2,q_2) &= 0, \\
			T_{-}(q_2,p_1,q_1) &= 0, \\
			W_{-}(p_1,q_1,p_2) &= 0, \\
			W_{-}(p_2,q_2,p_1) &= 0.
	\end{align}
\end{proposition}
\begin{proof}
		The argument is similar to that in Theorem~\ref{thm:YBE}.
\end{proof}

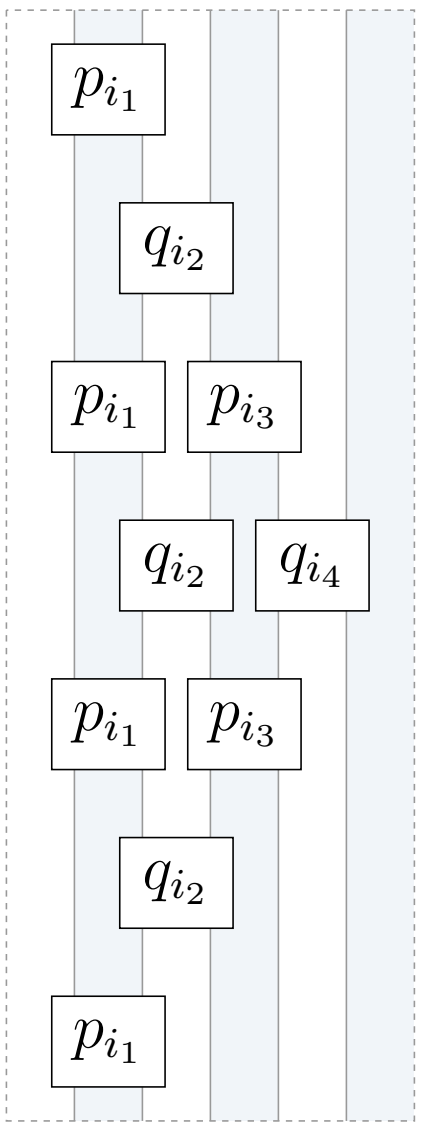
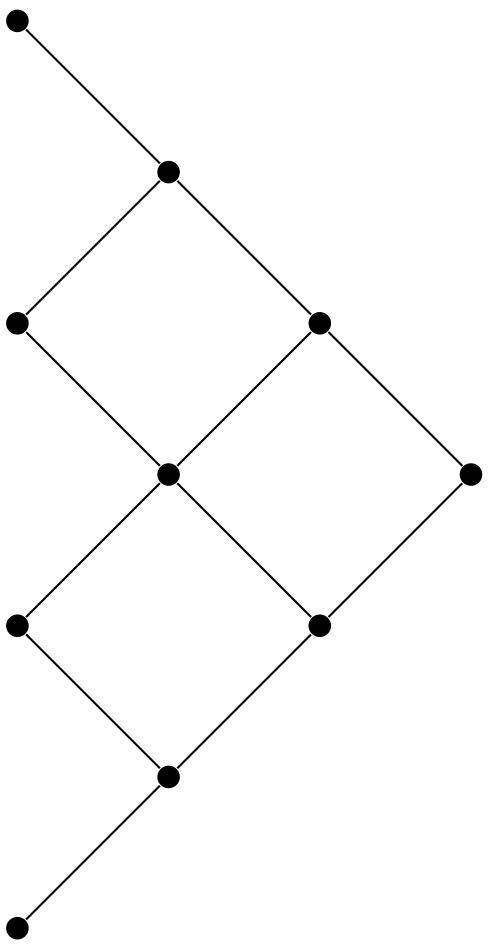
\begin{figure}[ht]
	\centering
	\begin{minipage}[c]{0.48\textwidth}
		\centering
		\subfloat[Fish diagram $F(i_1,i_2,i_3,i_4)$\label{fig:fish_sub}]{%
			\begin{tikzpicture}[pa diagram
			]
				\path[use as bounding box] (0,0) rectangle (180,490);
				\begin{scope}
					\clip (0,0) rectangle (180,490);
					\paBackground{180}{490}{30}{5}{0}{0}{6}
					\paBox{20}{15}{50}{40}{p_{i_1}}{0}{1}{1}
					\paBox{50}{85}{50}{40}{q_{i_2}}{0}{1}{1}
					\paBox{20}{155}{50}{40}{p_{i_1}}{0}{1}{1}
					\paBox{50}{225}{50}{40}{q_{i_2}}{0}{1}{1}
					\paBox{20}{295}{50}{40}{p_{i_1}}{0}{1}{1}
					\paBox{80}{155}{50}{40}{p_{i_3}}{0}{1}{1}
					\paBox{110}{225}{50}{40}{q_{i_4}}{0}{1}{1}
					\paBox{80}{295}{50}{40}{p_{i_3}}{0}{1}{1}
					\paBox{50}{365}{50}{40}{q_{i_2}}{0}{1}{1}
					\paBox{20}{435}{50}{40}{p_{i_1}}{0}{1}{1}
				\end{scope}
				\paBorder{180}{490}
			\end{tikzpicture}%
		}%
	\end{minipage}%
	\hfill
	\begin{minipage}[c]{0.48\textwidth}
		\centering
		\subfloat[Simplified fish graph $F_4$\label{fig:sim_fish_sub}]{%
			\DrawFishGraph{4}%
		}%
	\end{minipage}
	\caption{The fish diagram $F(i_1,i_2,i_3,i_4)$ and its simplified fish graph $F_4$.}
	\label{fig:fish_combined}
\end{figure}

We introduce the \textbf{Fish Diagram} to construct minimal idempotents in $ \mathcal{P}_{n+1}/\mathcal{I}_{n+1} $.
The Fish Diagram $ F(i_1,\cdots, i_n) $, where each $ i_{k}\in \{1,2\} $, consists of $ n+1 $ parallel vertical lines labelled from left to right, with alternating shaded regions between them. There are $ n+1-k $ 2-boxes between the $k$-th and $(k+1)$-th vertical lines. These 2-boxes are alternately labelled $ p_{i_k} $ and $ q_{i_k} $, with $ p $-nodes placed in odd-indexed gaps, while $ q $-nodes appear in even-indexed gaps. The number of nodes typically decreases from left to right, giving the diagram a shape reminiscent of a fish skeleton. See Fig.~\ref{fig:fish_sub} for an illustration.

When there is no ambiguity, we use the \textbf{Simplified Fish Graph} to represent a Fish Diagram $ F(i_1,\cdots, i_n) $ and denote it by $ F_n $. $ F_n $ consists of $ n $ columns labelled from left to right. There are $ n+1-k $ vertices at the $ k $-th column. See Fig.~\ref{fig:sim_fish_sub} for an example. 

\begin{lemma}\label{lem:fish_diagram_idempotent_trace}
		The fish diagrams $ F(i_1,i_2,\cdots,i_{n}) $ $ (i_1, \cdots, i_{n}\in \{1,2\}) $ are pairwise orthogonal idempotents in $ \mathcal{P}_{n+1} $. Moreover,
		\begin{align}
			F(i_1,\cdots,i_{n-1})F(i_1,\cdots,i_{n}) &= F(i_1,\cdots,i_{n})F(i_1,\cdots,i_{n-1}) = F(i_1,\cdots,i_{n}), \label{eq:subproj_F_n} \\
			\text{tr}(F(i_1,\cdots,i_{n})) &= \delta^{n+1}. \label{eq:trace_F_n}
		\end{align}
\end{lemma}
\begin{proof}
		First, we prove that $ F_n $ are idempotents.
		We introduce the \textbf{Headless Fish Graph} $ D(i_1,\cdots,i_{n}) $, which we denote by $ D_n $ (see Fig.~\ref{fig:headless_fish_graph}).
		\begin{figure}[htbp]
				\centering
				\begin{tikzpicture}[scale=1, every node/.style={circle, fill=black, inner sep=1.5pt}]
						\inMultiFishGraph{4}
						\node[fill = white] at (0,0) {$ \cdots\cdots  $};
				\end{tikzpicture}
				\caption{The headless fish graph $ D_n $}
				\label{fig:headless_fish_graph}
		\end{figure}
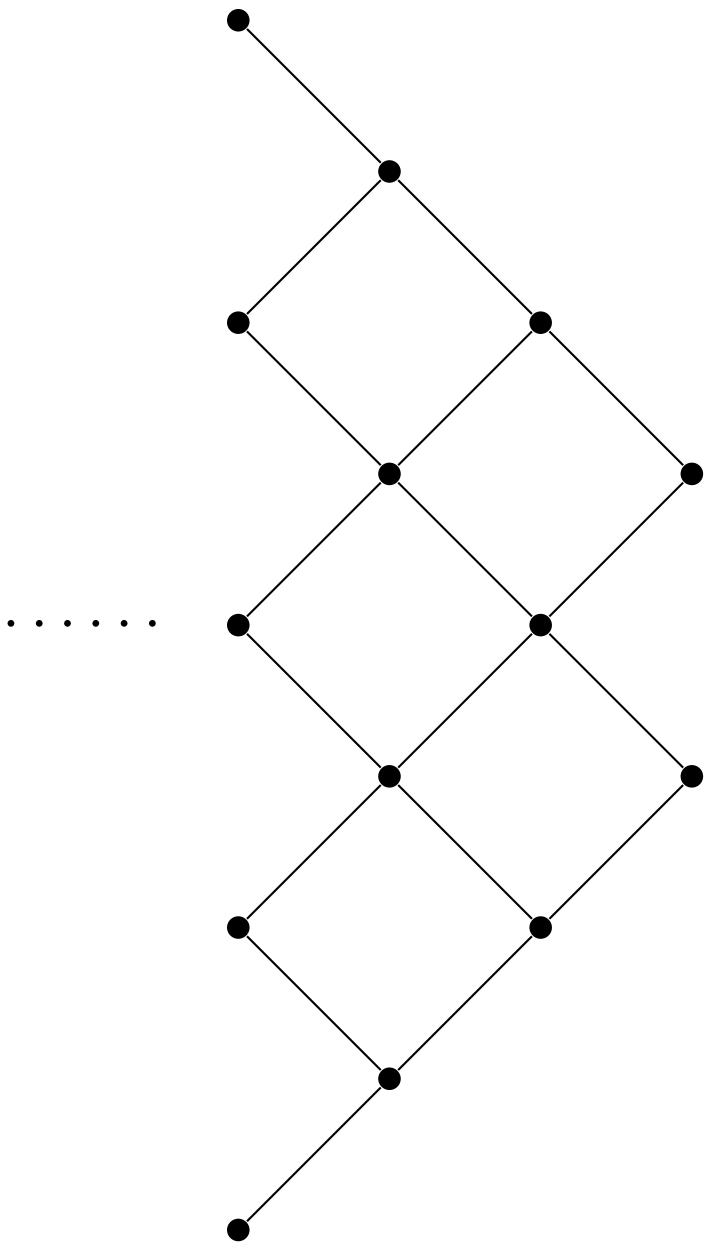
		We introduce the \textbf{Tailed Form of A Fish Graph} $ F_n $, see Fig.~\ref{fig:tailed_fish_graph} for an example. The rightmost $ n-1 $ columns comprise a fish graph $ F_{n-1} $, whereas the leftmost column contains $ 2n $ vertices, each vertex at the second column connecting 2 vertices at the first column besides two outer vertices. Merging the red vertices pairwise shows that this graph indeed yields a fish graph $F_n$.
		\begin{figure}[htbp]
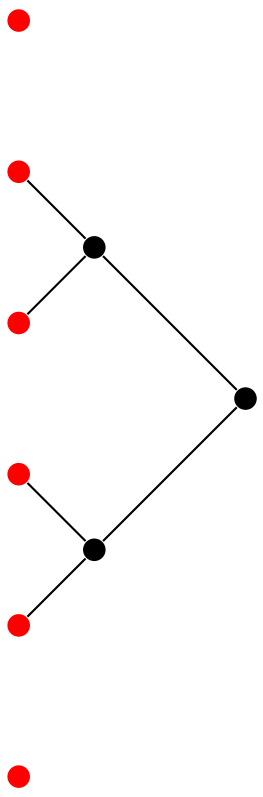

			\centering
			\DrawExtendFishGraph{2}
			\caption{The tailed form of a fish graph $ F_3 $}
			\label{fig:tailed_fish_graph}
		\end{figure}

		We prove by induction on $ n $ that $ D_{n} $ equals the tailed form of $ F_n $. When $ n=2 $, this holds by applying Yang-Baxter Equation in Theorem~\ref{thm:YBE} to $ D_n $ (see Fig.~\ref{fig:waving_process}).
		\begin{figure}[htbp]
				\centering
				\begin{tikzpicture}[scale=1, every node/.style={circle, fill=black, inner sep=1.5pt},baseline={(current bounding box.center)}]
						\inMultiFishGraph{2}
				\end{tikzpicture}
				\hspace{1em}
				$ \longrightarrow $
				\hspace{1em}
				\begin{tikzpicture}[scale=1, every node/.style={circle, fill=black, inner sep=1.5pt},baseline={(current bounding box.center)}]
						\inFishGraph{2}
						\node at (1,2) {};
						\node at (1,-2) {};
				\end{tikzpicture}
				\hspace{1em}
				$ \longrightarrow $
				\hspace{1em}
				\begin{tikzpicture}[scale=1, every node/.style={circle, fill=black, inner sep=1.5pt},baseline={(current bounding box.center)}]
						\inFishGraph{2}
				\end{tikzpicture}
				\caption{The waving process $(n=2)$}
				\label{fig:waving_process}
		\end{figure}
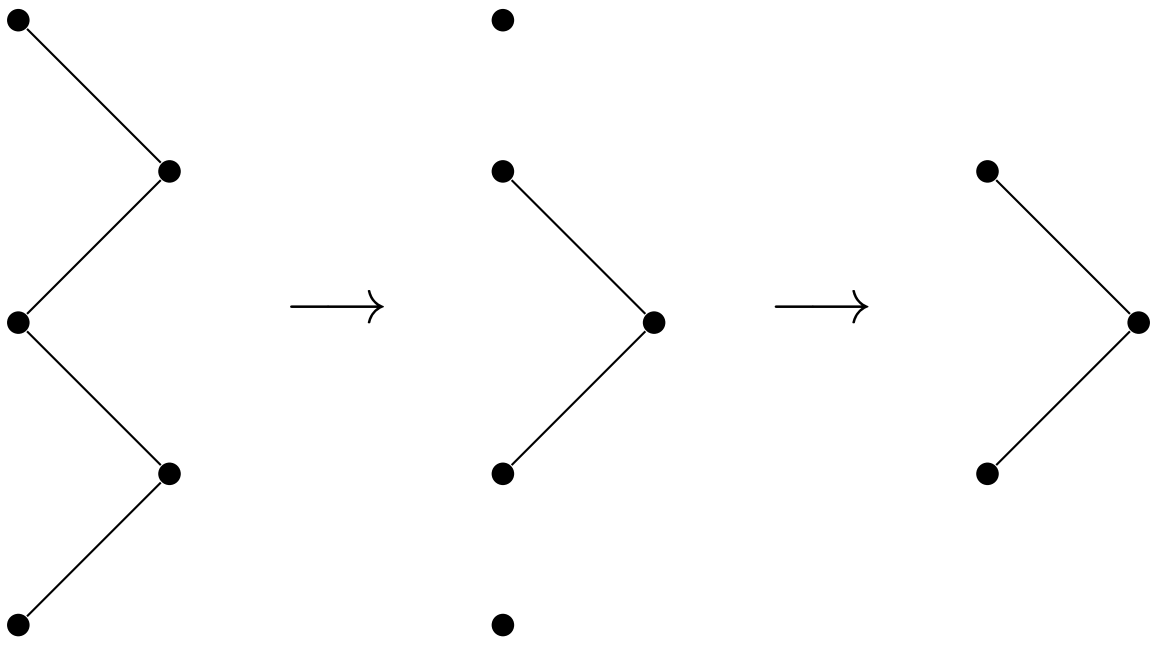
		Suppose this holds for $ n $.
		Since the rightmost $ n $ columns of $ D_{n+1} $ comprise $ D_n $, $ D_{n+1} $ can be transformed into left hand side of Fig.~\ref{fig:trans} by induction. Then we apply Yang-Baxter equations on angles between the first and second columns to obtain the right hand side of Fig.~\ref{fig:trans}. 
		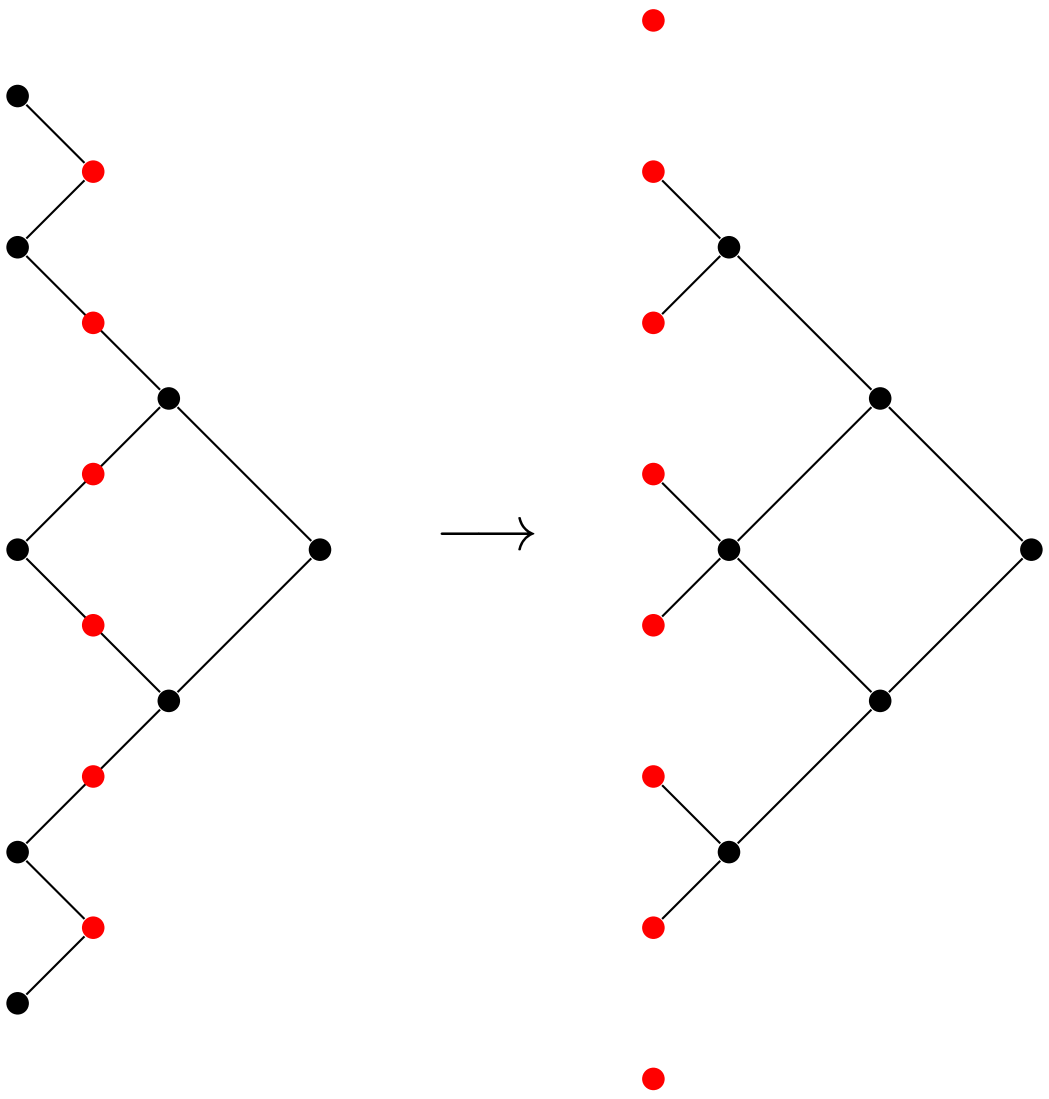
\begin{figure}[ht]
			\centering
			\begin{tikzpicture}[scale=1, every node/.style={circle, fill=black, inner sep=1.5pt},baseline={(current bounding box.center)}]
				\inExtendsFishGraph{2}
			\end{tikzpicture}
			\hspace{1em}
			$ \longrightarrow $
			\hspace{1em}
			\begin{tikzpicture}[scale=1, every node/.style={circle, fill=black, inner sep=1.5pt},baseline={(current bounding box.center)}]
				\inExtendFishGraph{3}
			\end{tikzpicture}
			\caption{The waving process from $ D_n $ to $ D_{n+1} $}
			\label{fig:trans}
		\end{figure}
		One may view this process as a horizontal reflection of red vertices along the first column, and move two boundary vertices at the first column outside and color them red. We call this process the waving process, because it is similar to a wave propagation.

		We now prove by induction on $n$ that each $F_n$ is an idempotent.
		For $n = 2$, the waving process in Fig.~\ref{fig:waving_process} gives $F_2^2 = F_2$. Suppose this holds for a given $n$. Removing the upper-right or lower-right line of $F_{n+1}$ recovers $F_n$ as a subgraph. When forming the product $F_{n+1}^2$, we can first multiply the two copies of $F_n$ inside $F_{n+1}$ to obtain a single $F_n$, which gives $F_{n+1}^2 = D_{n+1}$. Since $D_{n+1} = F_{n+1}$, it follows that $F_{n+1}$ is an idempotent. Moreover, the similar argument yields $F_n F_{n+1} = F_{n+1} F_n = F_{n+1}$. 

		When taking the trace of $F_n$, we can first take a partial trace along the head of the diagram, which yields $\delta D_{n-1}$.
		Hence,
		\begin{align}
			\operatorname{tr}(F_n) = \delta \operatorname{tr}(F_{n-1}).
		\end{align}
		Iterating this recursive formula gives $\operatorname{tr}(F_n) = \delta^{n+1}$ since $ \operatorname{tr}(p_1) = \operatorname{tr}(p_2) = \delta^2 $.

		We now prove by induction on $n$ that distinct elements $F_n$ are mutually orthogonal. For $n=1$, $p_1 p_2 = p_2 p_1 = 0$, so the claim holds. Suppose it holds for a given $n$. By the induction hypothesis, it suffices to consider two elements $F_{n+1}$ that differ only in the rightmost label $i_{n+1}$.

Let $e_n$ denote the $n$-th Jones projection. Using the relation $e_{n+1} F_n e_{n+1} = \delta F_{n-1} e_{n+1}$, we construct an idempotent
\begin{align}\label{eq:Wenzl_formula_binary_tree}
	H_{n+1} &= F_n \otimes 1 - \delta^{-1} F_n e_{n+1} F_n \\
	&= D_n \otimes 1 - \delta^{-1} F_n e_{n+1} F_n.
\end{align}
Indeed, the diagram of $F_n e_{n+1} F_n$ is given by $D_n$ together with a cap-cup on the head of the fish graph. Applying the resolution of the identity of $2$-boxes on the rightmost two columns of $D_n \otimes 1$, we obtain
\begin{align}\label{eq:branching_rule_binary_tree}
	H_{n+1} = F_{n+1}(\vec{\mathbf{i}},1) + F_{n+1}(\vec{\mathbf{i}},2),
\end{align}
where $\vec{\mathbf{i}}$ is the fixed tuple of the first $n$ labels.

The equality
\begin{align}
	\bigl(F_{n+1}(\vec{\mathbf{i}},1) + F_{n+1}(\vec{\mathbf{i}},2)\bigr)^{2} = F_{n+1}(\vec{\mathbf{i}},1) + F_{n+1}(\vec{\mathbf{i}},2)
\end{align}
implies
\begin{align}
	F_{n+1}(\vec{\mathbf{i}},1) F_{n+1}(\vec{\mathbf{i}},2) + F_{n+1}(\vec{\mathbf{i}},2) F_{n+1}(\vec{\mathbf{i}},1) = 0.
\end{align}
Both $F_{n+1}(\vec{\mathbf{i}},1) F_{n+1}(\vec{\mathbf{i}},2)$ and $F_{n+1}(\vec{\mathbf{i}},2) F_{n+1}(\vec{\mathbf{i}},1)$ reduce to a diagram similar to $D_{n+1}$, except that two vertices in the rightmost column carry different labels, and the rightmost two columns contain a subgraph corresponding to a $W_+$-vector or $W_-$-vector. By Proposition~\ref{prop:YBE_zero}, at least one of $F_{n+1}(\vec{\mathbf{i}},1) F_{n+1}(\vec{\mathbf{i}},2)$ and $F_{n+1}(\vec{\mathbf{i}},2) F_{n+1}(\vec{\mathbf{i}},1)$ vanishes, and hence the other must vanish as well.

\end{proof}

\begin{lemma}\label{lem:semisimple_binary_tree}
	$ \mathcal{P}^B $ is a semisimple planar algebra over the field $ \mathbb{K} $.
\end{lemma}
\begin{proof}
	Let $\mathcal{K}_n$ be the subspace spanned by the idempotents $F_{n-1}$. Since these idempotents are mutually orthogonal, $\dim \mathcal{K}_n = 2^{n-1}$, and $\mathcal{K}_n$ forms an abelian semisimple algebra.
Moreover, the proof of Lemma~\ref{lem:abelian} shows that $\dim(\mathcal{P}_n/\mathcal{I}_n) \le 2^{n-1}$.

We prove by induction on $n$ that:
\begin{enumerate}[label={$(\arabic*)$}]
	\item the $n$-box space $\mathcal{P}_n$ is semisimple;
	\item $\mathcal{P}_n = \mathcal{I}_n \oplus \mathcal{K}_n$;
	\item the Markov trace on $\mathcal{P}_n$ is non-degenerate.
\end{enumerate}

For the base cases $n = 1, 2$, both $\mathcal{P}_1$ and $\mathcal{P}_2$ are semisimple, the Markov trace on each is non-degenerate, and $\mathcal{P}_2 = \mathcal{I}_2 \oplus \mathcal{K}_2$.

Assume now that for a given $n \ge 2$, both $\mathcal{P}_{n-1}$ and $\mathcal{P}_n$ are semisimple and carry a non-degenerate Markov trace.
By basic properties of Jones' basic construction, the ideal $\mathcal{I}_{n+1} = \mathcal{P}_n e_n \mathcal{P}_n \cong \operatorname{End}_{\mathcal{P}_{n-1}}(\mathcal{P}_n)$ is semisimple, and the restriction of the Markov trace to $\mathcal{I}_{n+1}$ is non-degenerate.

Next, we show that $\mathcal{I}_{n+1}$ and $\mathcal{K}_{n+1}$ are mutually orthogonal. It suffices to verify that
\begin{align}
	x e_n y F_n &= 0, \\
	F_n x e_n y &= 0
\end{align}
for every idempotent $F_n$ and all $x, y \in \mathcal{P}_n$.
By the induction hypothesis, we may decompose $x = x_1 + x_2$ and $y = y_1 + y_2$ with $x_1, y_1 \in \mathcal{I}_n$ and $x_2, y_2 \in \mathcal{K}_n$. Since $F_n$ is a sub-idempotent of some $F_{n-1} \in \mathcal{K}_n$ and $\mathcal{K}_n$ is commutative, the problem reduces to showing that
\begin{align}
	e_n F_n &= 0, \\
	F_n e_n &= 0.
\end{align}
For a fixed $(n-1)$-tuple $\vec{\mathbf{i}}$, there are two corresponding idempotents $F_n(\vec{\mathbf{i}}, 1)$ and $F_n(\vec{\mathbf{i}}, 2)$. Eq.~\eqref{eq:branching_rule_binary_tree} gives
\begin{align}
	H_n = F_n(\vec{\mathbf{i}}, 1) + F_n(\vec{\mathbf{i}}, 2),
\end{align}
where $H_n$ is defined in Eq.~\eqref{eq:Wenzl_formula_binary_tree}. It follows from $H_n e_n = e_n H_n = 0$ that
\begin{align}
	F_n(\vec{\mathbf{i}}, 1) e_n + F_n(\vec{\mathbf{i}}, 2) e_n &= 0, \\
	e_n F_n(\vec{\mathbf{i}}, 1) + e_n F_n(\vec{\mathbf{i}}, 2) &= 0.
\end{align}
To evaluate these products, it suffices to consider the rightmost two columns of $F_n$.
From the graphical relations
	\begin{align}
		F_n(\vec{\mathbf{i}}, 1)e_n + F_n(\vec{\mathbf{i}}, 2)e_n &= 0, \\
		e_nF_n(\vec{\mathbf{i}}, 1) + e_nF_n(\vec{\mathbf{i}}, 2) &= 0
	\end{align}
	It suffices to consider the rightmost two columns of $ F_n $.
		We have the following relations:
		
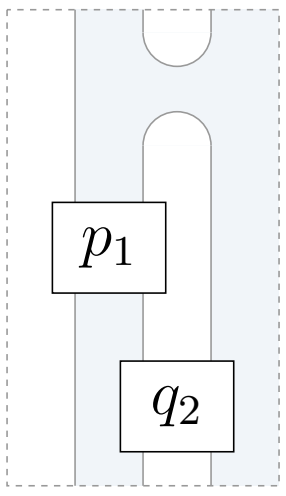
\begin{align}
			\begin{tikzpicture}[pa diagram
]
  \path[use as bounding box] (0,0) rectangle (120,210);
  \begin{scope}
    \clip (0,0) rectangle (120,210);
    \paBackground{120}{210}{30}{3}{0}{0}{4}
    \paBox{20}{85}{50}{40}{p_1}{0}{1}{1}
    \paBox{50}{155}{50}{40}{q_2}{0}{1}{1}
    \paMask{50}{10}{50}{50}{pagridgrey}
    \paCup{60}{10}{white}
    \paCap{60}{60}{white}
  \end{scope}
  \paBorder{120}{210}
\end{tikzpicture} = 0, \quad
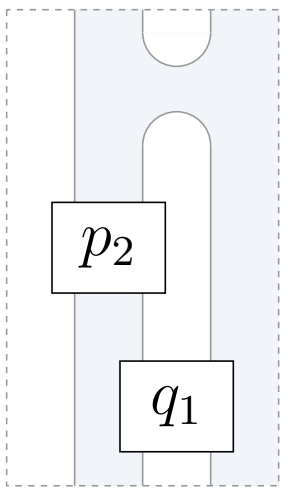
\begin{tikzpicture}[pa diagram
]
  \path[use as bounding box] (0,0) rectangle (120,210);
  \begin{scope}
    \clip (0,0) rectangle (120,210);
    \paBackground{120}{210}{30}{3}{0}{0}{4}
    \paBox{20}{85}{50}{40}{p_2}{0}{1}{1}
    \paBox{50}{155}{50}{40}{q_1}{0}{1}{1}
    \paMask{50}{10}{50}{50}{pagridgrey}
    \paCup{60}{10}{white}
    \paCap{60}{60}{white}
  \end{scope}
  \paBorder{120}{210}
\end{tikzpicture} = 0, \quad
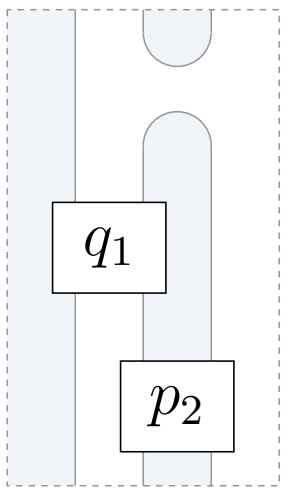
\begin{tikzpicture}[pa diagram
]
  \path[use as bounding box] (0,0) rectangle (120,210);
  \begin{scope}
    \clip (0,0) rectangle (120,210);
    \paBackground{120}{210}{30}{3}{0}{1}{4}
    \paBox{20}{85}{50}{40}{q_1}{0}{1}{1}
    \paBox{50}{155}{50}{40}{p_2}{0}{1}{1}
    \paMask{50}{10}{50}{50}{white}
    \paCup{60}{10}{pagridgrey}
    \paCap{60}{60}{pagridgrey}
  \end{scope}
  \paBorder{120}{210}
\end{tikzpicture} = 0, \quad
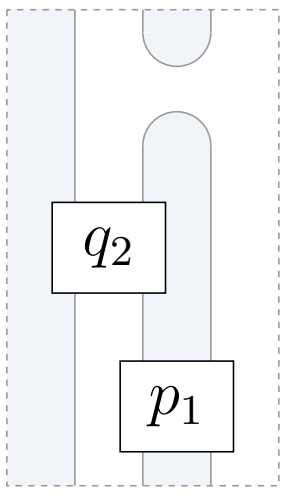
\begin{tikzpicture}[pa diagram
]
  \path[use as bounding box] (0,0) rectangle (120,210);
  \begin{scope}
    \clip (0,0) rectangle (120,210);
    \paBackground{120}{210}{30}{3}{0}{1}{4}
    \paBox{20}{85}{50}{40}{q_2}{0}{1}{1}
    \paBox{50}{155}{50}{40}{p_1}{0}{1}{1}
    \paMask{50}{10}{50}{50}{white}
    \paCup{60}{10}{pagridgrey}
    \paCap{60}{60}{pagridgrey}
  \end{scope}
  \paBorder{120}{210}
\end{tikzpicture} = 0,
		\end{align}
at least one of $F_n(\vec{\mathbf{i}}, 1) e_n$ and $F_n(\vec{\mathbf{i}}, 2) e_n$ vanishes, and hence the other must vanish as well. A similar argument shows that both $e_n F_n(\vec{\mathbf{i}}, 1)$ and $e_n F_n(\vec{\mathbf{i}}, 2)$ vanish.

Finally, combining $\mathcal{I}_{n+1} \cap \mathcal{K}_{n+1} = \{0\}$ with the upper bound $\dim(\mathcal{P}_{n+1}/\mathcal{I}_{n+1}) \le 2^n = \dim \mathcal{K}_{n+1}$ yields the direct sum decomposition $\mathcal{P}_{n+1} = \mathcal{I}_{n+1} \oplus \mathcal{K}_{n+1}$, and implies that all $F_n$ are minimal idempotents. Consequently, $\mathcal{P}_{n+1}$ is semisimple. Since $\operatorname{tr}(F_n) = \delta^{n+1} \neq 0$ by Lemma~\ref{lem:fish_diagram_idempotent_trace} and the Markov trace is non-degenerate on $\mathcal{I}_{n+1}$, it is non-degenerate on $\mathcal{P}_{n+1}$.
\end{proof}

\begin{corollary}\label{cor:minimal_idempotents_binary_tree}
		The idempotents $ F_n $ are all minimal idempotents that orthogonal to the basic construction ideal $ \mathcal{I}_{n+1} $.
\end{corollary}

\begin{proof}[Proof of Theorem~\ref{thm:binarytree}]
	Lemma~\ref{lem:semisimple_binary_tree} shows that $\mathcal{P}^B$ is a semisimple exchange relation planar algebra. Lemma~\ref{lem:fish_diagram_idempotent_trace} and Corollary~\ref{cor:minimal_idempotents_binary_tree} show that we have constructed all minimal idempotents orthogonal to the basic construction ideal, and that their trace is $\delta^n$ at depth $n$. The branching rule between $F_n$ and $F_{n+1}$ is given by Eqs.~\eqref{eq:Wenzl_formula_binary_tree} and \eqref{eq:branching_rule_binary_tree}. Hence, each $F_n \in \mathcal{P}_{n+1}$ splits into two minimal idempotents of type $F_{n+1}$ upon inclusion into $\mathcal{P}_{n+2}$. Therefore, the principal graph is an infinite binary tree.
\end{proof}

\begin{remark}
The authors would like to thank Noah Snyder for telling us the connection between the Delannoy category \cite{HarmanSnowdenSnyder2024} and this binary tree planar algebra.
\end{remark}

\section{Outlook}

In this section, we outline several open questions that pave the way for future research on our classification program for subfactor planar algebras. These questions aim to deepen our understanding of the structure and classification of these planar algebras.

\begin{question}
	Whether the binary tree planar algebra can be realized as the representation category of some Hopf algebra?
\end{question}

\begin{question}
	Is there a complete classification of abelian subfactorizable fusion bialgebras with exchange relations?
\end{question}
This question is inspired by a classical structure theorem of finite abelian groups, which states that every finite abelian group can be expressed as a direct sum of cyclic groups of prime-power order. These cyclic groups serve as the fundamental building blocks of abelian groups. In a parallel manner, we seek to identify the basic components of exchange relation planar algebras, ensuring that these components do not arise from free or tensor products. Currently, we have identified several types of planar algebras, including Temperley-Lieb-Jones planar algebras $ TL(\delta) $, group planar algebras $ \mathcal{P}^{G} $, group-subgroup planar algebras $ \mathcal{P}^{\mathbb{Z}_2\subset \mathbb{Z}_p\rtimes \mathbb{Z}_2} $ where $ p $ is an odd prime. A critical question remains: are these basic components finite? If they are, this could lead us toward a complete classification.

\begin{question}
	What is the classification of subfactorizable fusion bialgebras with exchange relations?
\end{question}

The forest fusion graph reveals a certain rigidity in exchange relation planar algebras. This case includes all finite dimensional group algebras. Hence, we can only expect a complete classification up to finite groups. However, our immediate priority is to develop efficient algorithms that can extend the classification to include more generators and discover new examples. Each new example will provide valuable insights and experience that will enhance our understanding of the underlying structures.

\begin{question}
	What is the classification of exchange relation planar algebras for $ \dim \mathcal{P}_{2,\pm} = 5 $ when $ \mathcal{P}_{2,\pm} $ are non-abelian?
\end{question}

When \( \mathcal{P}_{2,+} \) is abelian, it can be represented as a function algebra over a finite set of points, allowing for the selection of a canonical basis that simplifies the actions of planar operations, such as \( 90^{\circ} \) rotation, \( 180^{\circ} \) rotation, and vertical reflection. In contrast, if \( \mathcal{P}_{2,\pm} \) are non-abelian, they are both isomorphic to \( \mathbb{C} \oplus M_2(\mathbb{C}) \). In this case, the actions of planar operations are not uniquely defined and are instead characterized by continuous parameters. While we have made initial attempts to analyze these structures, we are still far from achieving a complete classification.

Nevertheless, the 8-dimensional Kac algebra $ K_8 $ serves as an example where both multiplication and convolution are non-abelian.
Since exchange relation planar algebras generalize finite dimensional Kac algebras, We pose the following question:
\begin{question}
	What is the smallest dimension of 2-boxes in exchange relation planar algebras such that $ \mathcal{P}_{2,\pm} $ are non-abelian?
\end{question}

\appendix

\section{Equivalence classes of fusion coefficients and group actions on them}\label{app:fusion_coefficients_and_group_actions}

\subsection{Equivalence classes of fusion coefficients in case (1)}

\begin{align*}
t_{1}  &= \{N_{1,1}^{1}\}, \\
t_{2}  &= \{N_{1,2}^{1},N_{2,1}^{1},N_{1,1}^{2}\}, \\
t_{3}  &= \{N_{1,3}^{1},N_{3,1}^{1},N_{1,1}^{3}\}, \\
t_{4}  &= \{N_{1,4}^{1},N_{4,1}^{1},N_{1,1}^{4}\}, \\
t_{5}  &= \{N_{2,2}^{1},N_{2,1}^{2},N_{1,2}^{2}\}, \\
t_{6}  &= \{N_{2,3}^{1},N_{3,1}^{2},N_{1,2}^{3},N_{3,2}^{1},N_{2,1}^{3},N_{1,3}^{2}\}, \\
t_{7}  &= \{N_{2,4}^{1},N_{4,1}^{2},N_{1,2}^{4},N_{4,2}^{1},N_{2,1}^{4},N_{1,4}^{2}\}, \\
t_{8}  &= \{N_{3,3}^{1},N_{3,1}^{3},N_{1,3}^{3}\}, \\
t_{9}  &= \{N_{3,4}^{1},N_{4,1}^{3},N_{1,3}^{4},N_{4,3}^{1},N_{3,1}^{4},N_{1,4}^{3}\}, \\
t_{10} &= \{N_{4,4}^{1},N_{4,1}^{4},N_{1,4}^{4}\}, \\
t_{11} &= \{N_{2,2}^{2}\}, \\
t_{12} &= \{N_{2,3}^{2},N_{3,2}^{2},N_{2,2}^{3}\}, \\
t_{13} &= \{N_{2,4}^{2},N_{4,2}^{2},N_{2,2}^{4}\}, \\
t_{14} &= \{N_{3,3}^{2},N_{3,2}^{3},N_{2,3}^{3}\}, \\
t_{15} &= \{N_{3,4}^{2},N_{4,2}^{3},N_{2,3}^{4},N_{4,3}^{2},N_{3,2}^{4},N_{2,4}^{3}\}, \\
t_{16} &= \{N_{4,4}^{2},N_{4,2}^{4},N_{2,4}^{4}\}, \\
t_{17} &= \{N_{3,3}^{3}\}, \\
t_{18} &= \{N_{3,4}^{3},N_{4,3}^{3},N_{3,3}^{4}\}, \\
t_{19} &= \{N_{4,4}^{3},N_{4,3}^{4},N_{3,4}^{4}\}, \\
t_{20} &= \{N_{4,4}^{4}\}.
\end{align*}

Identifying each equivalence class $t_i$ with its index $i$, the nontrivial $S_4$-action is given by the following permutations:
\begin{align*}
g_{1}  &= (3,4)(6,7)(8,10)(12,13)(14,16)(17,20)(18,19), \\
g_{2}  &= (2,3)(5,8)(7,9)(11,17)(12,14)(13,18)(16,19), \\
g_{3}  &= (2,3,4)(5,8,10)(6,9,7)(11,17,20)(12,18,16)(13,14,19), \\
g_{4}  &= (2,4,3)(5,10,8)(6,7,9)(11,20,17)(12,16,18)(13,19,14), \\
g_{5}  &= (2,4)(5,10)(6,9)(11,20)(12,19)(13,16)(14,18), \\
g_{6}  &= (1,11)(2,5)(3,12)(4,13)(8,14)(9,15)(10,16), \\
g_{7}  &= (1,11)(2,5)(3,13)(4,12)(6,7)(8,16)(9,15)(10,14)(17,20)(18,19), \\
g_{8}  &= (1,11,17)(2,12,8)(3,5,14)(4,13,18)(7,15,9)(10,16,19), \\
g_{9}  &= (1,11,17,20)(2,12,18,10)(3,13,8,16)(4,5,14,19)(6,15,9,7), \\
g_{10} &= (1,11,20,17)(2,13,19,8)(3,5,16,18)(4,12,10,14)(6,7,15,9), \\
g_{11} &= (1,11,20)(2,13,10)(3,12,19)(4,5,16)(6,15,9)(8,14,18), \\
g_{12} &= (1,17,11)(2,8,12)(3,14,5)(4,18,13)(7,9,15)(10,19,16), \\
g_{13} &= (1,17,20,11)(2,8,19,13)(3,18,16,5)(4,14,10,12)(6,9,15,7), \\
g_{14} &= (1,17)(2,14)(3,8)(4,18)(5,12)(7,15)(10,19), \\
g_{15} &= (1,17,20)(2,14,16)(3,18,10)(4,8,19)(5,12,13)(6,15,7), \\
g_{16} &= (1,17)(2,18)(3,8)(4,14)(5,19)(6,9)(7,15)(10,12)(11,20)(13,16), \\
g_{17} &= (1,17,11,20)(2,18,5,19)(3,14,13,10)(4,8,12,16)(6,15,7,9), \\
g_{18} &= (1,20,17,11)(2,10,18,12)(3,16,8,13)(4,19,14,5)(6,7,9,15), \\
g_{19} &= (1,20,11)(2,10,13)(3,19,12)(4,16,5)(6,9,15)(8,18,14), \\
g_{20} &= (1,20,17)(2,16,14)(3,10,18)(4,19,8)(5,13,12)(6,7,15), \\
g_{21} &= (1,20)(2,16)(3,19)(4,10)(5,13)(6,15)(8,18), \\
g_{22} &= (1,20,11,17)(2,19,5,18)(3,10,13,14)(4,16,12,8)(6,9,7,15), \\
g_{23} &= (1,20)(2,19)(3,16)(4,10)(5,18)(6,15)(7,9)(8,13)(11,17)(12,14).
\end{align*}

\subsection{Equivalence classes of fusion coefficients in case (2)}

\begin{align*}
t_{1}  &= \{N_{1,1}^{1}, N_{1,2}^{2}, N_{2,1}^{2}, N_{2,2}^{2}, N_{2,1}^{1}, N_{1,2}^{1}\}, \\
t_{2}  &= \{N_{1,3}^{1}, N_{3,2}^{2}, N_{2,1}^{3}\}, \\
t_{3}  &= \{N_{1,4}^{1}, N_{4,2}^{2}, N_{2,1}^{4}\}, \\
t_{4}  &= \{N_{2,2}^{1}, N_{1,1}^{2}\}, \\
t_{5}  &= \{N_{2,3}^{1}, N_{3,2}^{1}, N_{2,2}^{3}, N_{3,1}^{2}, N_{1,1}^{3}, N_{1,3}^{2}\}, \\
t_{6}  &= \{N_{2,4}^{1}, N_{4,2}^{1}, N_{2,2}^{4}, N_{4,1}^{2}, N_{1,1}^{4}, N_{1,4}^{2}\}, \\
t_{7}  &= \{N_{3,1}^{1}, N_{1,2}^{3}, N_{2,3}^{2}\}, \\
t_{8}  &= \{N_{3,3}^{1}, N_{3,2}^{3}, N_{2,3}^{3}, N_{3,3}^{2}, N_{3,1}^{3}, N_{1,3}^{3}\}, \\
t_{9}  &= \{N_{3,4}^{1}, N_{4,2}^{3}, N_{2,3}^{4}, N_{4,3}^{2}, N_{3,1}^{4}, N_{1,4}^{3}\}, \\
t_{10} &= \{N_{4,1}^{1}, N_{1,2}^{4}, N_{2,4}^{2}\}, \\
t_{11} &= \{N_{4,3}^{1}, N_{3,2}^{4}, N_{2,4}^{3}, N_{3,4}^{2}, N_{4,1}^{3}, N_{1,3}^{4}\}, \\
t_{12} &= \{N_{4,4}^{1}, N_{4,2}^{4}, N_{2,4}^{4}, N_{4,4}^{2}, N_{4,1}^{4}, N_{1,4}^{4}\}, \\
t_{13} &= \{N_{3,3}^{3}\}, \\
t_{14} &= \{N_{3,4}^{3}, N_{4,3}^{3}, N_{3,3}^{4}\}, \\
t_{15} &= \{N_{4,4}^{3}, N_{4,3}^{4}, N_{3,4}^{4}\}, \\
t_{16} &= \{N_{4,4}^{4}\}.
\end{align*}

The nontrivial $\mathbb{Z}_2 \times S_2$-action is given by the following permutations of $t_i$'s:
\begin{align*}
g_{1} &= (2,3)(5,6)(7,10)(8,12)(9,11)(13,16)(14,15), \\
g_{2} &= (2,7)(3,10)(9,11), \\
g_{3} &= (2,10)(3,7)(5,6)(8,12)(13,16)(14,15).
\end{align*}

\subsection{Equivalence classes of fusion coefficients in case (3)}

\begin{align*}
t_{1}  &= \{N_{1,1}^{1}, N_{1,2}^{2}, N_{2,1}^{2}, N_{2,2}^{2}, N_{2,1}^{1}, N_{1,2}^{1}\}, \\
t_{2}  &= \{N_{1,3}^{1}, N_{3,2}^{2}, N_{2,1}^{4}, N_{4,2}^{2}, N_{2,1}^{3}, N_{1,4}^{1}, N_{3,1}^{1}, N_{2,3}^{2}, N_{1,2}^{4}, N_{2,4}^{2}, N_{1,2}^{3}, N_{4,1}^{1}\}, \\
t_{3}  &= \{N_{2,2}^{1}, N_{1,1}^{2}\}, \\
t_{4}  &= \{N_{2,3}^{1}, N_{3,2}^{1}, N_{2,2}^{4}, N_{4,1}^{2}, N_{1,1}^{3}, N_{1,4}^{2}\}, \\
t_{5}  &= \{N_{2,4}^{1}, N_{4,2}^{1}, N_{2,2}^{3}, N_{3,1}^{2}, N_{1,1}^{4}, N_{1,3}^{2}\}, \\
t_{6}  &= \{N_{3,3}^{1}, N_{3,2}^{4}, N_{2,3}^{4}, N_{4,4}^{2}, N_{4,1}^{3}, N_{1,4}^{3}\}, \\
t_{7}  &= \{N_{3,4}^{1}, N_{4,2}^{4}, N_{2,3}^{3}, N_{3,4}^{2}, N_{4,1}^{4}, N_{1,3}^{3}, N_{4,3}^{1}, N_{2,4}^{4}, N_{3,2}^{3}, N_{4,3}^{2}, N_{1,4}^{4}, N_{3,1}^{3}\}, \\
t_{8}  &= \{N_{4,4}^{1}, N_{4,2}^{3}, N_{2,4}^{3}, N_{3,3}^{2}, N_{3,1}^{4}, N_{1,3}^{4}\}, \\
t_{9}  &= \{N_{3,3}^{3}, N_{3,4}^{4}, N_{4,3}^{4}, N_{4,4}^{4}, N_{4,3}^{3}, N_{3,4}^{3}\}, \\
t_{10} &= \{N_{4,4}^{3}, N_{3,3}^{4}\}.
\end{align*}

The nontrivial $S_2 \times \mathbb{Z}_2^{2}$-action is given by the following permutations of $t_i$'s:
\begin{align*}
g_{1} &= (4,5)(6,8), \\
g_{2} &= (1,9)(2,7)(3,10)(4,6)(5,8), \\
g_{3} &= (1,9)(2,7)(3,10)(4,8)(5,6).
\end{align*}

\section{Algorithm for generating a minimum set $S$}\label{app:algorithm}

\begin{algorithm}[H]
	\caption{Generate a minimum $S$ from $B$}\label{algorithm:genS}
	\begin{algorithmic}[1]
		\Statex \textbf{Input:} $B$ with a forest fusion graph $\Gamma$.
		\Statex \textbf{Output:} A set $S$.
		\State $n = |B| - 1$
		\State Initialize two empty sets $S$ and $R$
		\State $S.\mathrm{insert}(p_0)$ \Comment{Put $p_0$ in $S$}

		\For{$i = 1, \dots, n$}
			\State Initialize an auxiliary empty set $A_i$
		\EndFor

		\For{$i = 1, \dots, n$} \Comment{Fill $A_i$ with elements that are $\leqq p_i$}
			\For{$j = i, \dots, n$}
				\If{$p_i \leqq p_j$}
					\State $A_j.\mathrm{insert}(p_i)$
				\ElsIf{$p_j \leqq p_i$}
					\State $A_i.\mathrm{insert}(p_j)$
				\EndIf
			\EndFor
		\EndFor

		\For{$i = 1, \dots, n$} \Comment{Fill $S$ with minimal elements}
			\If{$|A_i| = 0$}
				\State $S.\mathrm{insert}(p_i)$
			\EndIf
		\EndFor

		\For{$p_k \in B \setminus (S \cup R)$} \Comment{Minimal extension for $S$}
			\If{$S \subset A_k$}
				\State $R.\mathrm{insert}(p_k)$
			\Else
				\State $S.\mathrm{insert}(p_k)$
				\For{$p_r \in R$}
					\If{$p_k \notin A_r$}
						\State $S.\mathrm{insert}(p_r)$
						\State $R.\mathrm{remove}(p_r)$
					\EndIf
				\EndFor
			\EndIf
		\EndFor
	\end{algorithmic}
\end{algorithm}

\textbf{Acknowledgements.} The authors remember Vaughan Jones with gratitude. His belief that exchange relation planar algebras would produce many new subfactors directly motivated this paper.
Zhengwei Liu acknowledges support from the Beijing Natural Science
Foundation Key Program (Grant Z220002) and the Beijing Natural Science
Foundation (Grant Z221100002722017).
Fan Lu acknowledges support from the Beijing Natural Science Foundation
(Grant Z221100002722017).

\textbf{AI-use disclosure.} The authors declare that no generative AI or AI-assisted technologies were used in the mathematical reasoning, theorem formulation, or proof construction of this paper. All mathematical work was conducted exclusively by the human authors. AI tools were employed strictly for copy-editing, grammar correction, and language refinement of the author-written text.

\bibliography{./cerpa}

\end{document}